\documentclass[10pt,leqno]{amsart}

\usepackage{amsmath,amssymb,amsthm,cite,mathrsfs}
\usepackage{xcolor}
\usepackage{bbm}
\usepackage[colorlinks=true,citecolor=blue,linkcolor=blue]{hyperref}

\usepackage[abbrev]{amsrefs}
\usepackage{graphicx}

\usepackage{mathtools}
\mathtoolsset{showonlyrefs=true}

\usepackage[top=30mm, bottom=30mm, left=25mm, right=25mm]{geometry}

\newtheorem{theo}{Theorem}[section]
\newtheorem{lemm}[theo]{Lemma}
\newtheorem{corr}[theo]{Corollary}
\newtheorem{prop}[theo]{Proposition}
\numberwithin{equation}{section}

\theoremstyle{definition}

\theoremstyle{remark}\newtheorem{rema}[theo]{Remark}
\theoremstyle{definition}

\newcommand{\BC}{\mathbb{C}}

\newcommand{\BN}{\mathbb{N}}
\newcommand{\BP}{\mathbb{P}}

\newcommand{\BR}{\mathbb{R}}
\newcommand{\BS}{\mathbb{S}}

\newcommand{\BZ}{\mathbb{Z}}

\newcommand{\CX}{\mathcal{X}}
\newcommand{\CF}{\mathcal{F}}

\newcommand{\CM}{\mathcal{M}}

\newcommand{\CP}{\mathcal{P}}

\newcommand{\CR}{\mathcal{R}}
\newcommand{\CS}{\mathcal{S}}

\newcommand{\sQ}{\mathsf{Q}}

\renewcommand{\sp}{\mathsf{p}}

\newcommand{\pd}{\partial}
\newcommand{\wt}{\widetilde}
\newcommand{\wh}{\widehat}
\newcommand{\ov}{\overline}

\newcommand{\dv}{\mathrm{div}\,}

\newcommand{\supp}{\mathrm{supp}\,}
\renewcommand{\d}{\,\mathrm{d}}

\newcommand{\ds}{\,\mathrm{d}s}
\newcommand{\dt}{\,\mathrm{d}t}
\newcommand{\RE}{\mathrm{Re}\,}

\begin{document}
\title[Stationary Navier--Stokes flows on the plane]{Stationary Navier--Stokes equations around a uniform flow on the whole plane: Existence, uniqueness, and asymptotic stability}

\author{Keiichi Watanabe}

\address{School of General and Management Studies, Suwa University of Science, 5000-1, Toyohira, Chino, Nagano 391-0292, Japan}


\email{watanabe\_keiichi@rs.sus.ac.jp}

\thanks{This research was partly supported by JSPS KAKENHI Grant Numbers JP21K13826 and JP26K17018.}


\date{\today}

\begin{abstract}
We study the existence and asymptotic stability of stationary Navier--Stokes flows on the whole plane $\mathbb{R}^2$ near a prescribed nonzero uniform flow, normalized to $V_\infty = (1,0)$. Fix $1\le q\le\infty$ and an external force $f\in\dot B^0_{1,q}(\mathbb{R}^2)^2$. For sufficiently small Reynolds numbers, we construct a stationary flow whose velocity perturbation belongs to $L_{3,q}(\mathbb{R}^2)^2$. The solution is unique among stationary solutions whose deviations from the uniform flow are sufficiently small in $L_{3, \infty} (\mathbb{R}^2)^2$. If $1\le q\le2$, the solution has a finite Dirichlet integral and satisfies the energy equality. If $q = 1$, the velocity perturbation is bounded and uniformly continuous on $\mathbb{R}^2$ and tends to zero as $\lvert x \rvert \to \infty$. In this case, we derive asymptotic expansions for the flow at large distances. If, in addition, the force is the gradient of a potential in the exterior of a disk, the velocity perturbation is square-integrable. We then determine its profile across the downstream wake. In every fixed direction except directly downstream, the perturbation decays at least as fast as the inverse square of the distance. Finally, for $1\le q\le\infty$, we prove asymptotic stability in the energy class under small divergence-free initial perturbations in unweighted $L_2(\mathbb{R}^2)^2$. At the endpoint $q=\infty$, a nonzero point force parallel to $V_\infty$ induces an asymptotically stable stationary flow with an infinite Dirichlet integral.
\end{abstract}

\maketitle

\section{Introduction}
\subsection{Description of the problem}
This paper is concerned with the long-time behavior of solutions to the nonstationary Navier--Stokes equations:
\begin{equation}
\label{eq-NS-time}
\left\{\begin{aligned}
\pd_t V + (V \cdot \nabla) V - \frac{1}{\alpha} \Delta V + \nabla \mathsf{P} & = f & \quad & \text{in $\BR^2 \times (0, \infty)$}, \\
\dv V & = 0 & \quad & \text{in $\BR^2 \times (0, \infty)$}, \\
\lim_{\lvert x \rvert \to \infty} V (x, t) & = V_\infty, \\
V (x, 0) & = V_0 & \quad & \text{in $\BR^2$}.
\end{aligned}\right.		
\end{equation}
Here $V=(V_1,V_2)$ and $\mathsf P$ denote the velocity field and pressure, respectively. The initial velocity is $V_0=(V_{0,1},V_{0,2})$, and $f$ is the prescribed time-independent force. The positive parameter $\alpha$ denotes the Reynolds number. The velocity at infinity, $V_\infty$, is a prescribed \textit{nonzero} constant vector. After a rotation and normalization of the velocity and time scales, with the corresponding rescaling of the Reynolds number, pressure, and force, we may assume $V_\infty=e_1:=(1,0)$. Setting $v(x,t)=V(x,\alpha t)-V_\infty$ and $\mathsf{Q}(x,t)=\alpha\mathsf{P}(x,\alpha t)$, we rewrite \eqref{eq-NS-time} as
\begin{equation}
\label{eq-NS-time-reduced}
\left\{\begin{aligned}
\pd_t v + \alpha (v \cdot \nabla) v - \Delta v + \alpha \pd_1 v + \nabla \mathsf{Q} & = \alpha f & \quad & \text{in $\BR^2 \times (0, \infty)$}, \\
\dv v & = 0 & \quad & \text{in $\BR^2 \times (0, \infty)$}, \\
\lim_{\lvert x \rvert \to \infty} v (x, t) & = 0, \\
v (x, 0) & = V_0 - V_\infty & \quad & \text{in $\BR^2$}.
\end{aligned}\right.				
\end{equation}
Then we see that the stationary problem associated with \eqref{eq-NS-time-reduced} is 
\begin{equation}
\label{eq-NS-original}
\left\{\begin{aligned}
\alpha (u \cdot \nabla) u - \Delta u + \alpha \pd_1 u + \nabla \sp & = \alpha f & \quad & \text{in $\BR^2$}, \\
\dv u & = 0 & \quad & \text{in $\BR^2$}, \\
\lim_{\lvert x \rvert \to \infty} u (x) & = 0.
\end{aligned}\right.				
\end{equation}
Here $u=(u_1,u_2)$ is the stationary velocity perturbation and $\mathsf p$ is the pressure. \par 
In this paper, for $f\in\dot B^0_{1,q}(\BR^2)^2$ with $1\le q\le\infty$, we construct a stationary solution of \eqref{eq-NS-original}$_{1,2}$ for sufficiently small $\alpha\lVert f\rVert_{\dot B^0_{1,q}(\BR^2)}$ and prove that its velocity perturbation is unique among stationary solutions with sufficiently small velocity perturbations in weak $L_3(\BR^2)$. We also prove asymptotic stability in the energy class for sufficiently small divergence-free perturbations in $L_2(\BR^2)$ when $1\le q\le\infty$. For $q=1$, the stationary perturbation $u$ is bounded and uniformly continuous and has a finite Dirichlet integral (cf.~\cite{Galdi}*{p.~801}). In this case, $u$ also satisfies the far-field condition \eqref{eq-NS-original}$_3$. Guillod, Korobkov, and Ren \cite{GKR23} studied equation \eqref{eq-NS-original} with a force that was compactly supported. However, our result allows forces with unbounded support. At the endpoint $q=\infty$, we will prove that a nonzero point force parallel to $V_\infty$ induces an asymptotically stable stationary flow with an infinite Dirichlet integral.   \par 

\subsection{Literature overview} 
Before describing our main results, we first recall earlier results on existence for the stationary Navier--Stokes equations. In dimensions $d\ge3$, many authors studied well-posedness. Leray \cite{Le33} initiated the existence theory for flows in three-dimensional exterior domains. In particular, he verified the pointwise condition $V(x)\to V_\infty$ as $\lvert x\rvert\to\infty$ for $V_\infty=0$ and a generalized version of that condition for $V_\infty\ne0$. This issue was subsequently studied extensively (see, e.g., \cite{Galdi}*{Sec.~I.2}). For the whole-space problem in $\BR^d$ with $d\ge3$, see Secchi \cite{S88}. Chen \cite{Ch93} studied the problem in Lebesgue spaces, Kozono and Yamazaki \cite{KY95} in Morrey spaces, and Kaneko, Kozono, and Shimizu \cite{KKS19} in Besov spaces. Tsurumi \cites{Ts19a,Ts19b} proved ill-posedness in Besov spaces for certain exponents (see also \cites{LYZpre,TTZpre}). Here ill-posedness means that the solution map $f \mapsto V$ is discontinuous. Cannone and Karch \cite{CK04} used the space of pseudomeasure type $\CP\CM^2 (\BR^3) := \{f \in \CS'(\BR^3) \,\colon\, \wh f\in L_{1,\mathrm{loc}}(\BR^3),\ \operatorname*{ess\,sup}_{\xi \in \BR^3} \lvert \xi \rvert^2 \lvert \wh f (\xi) \rvert < \infty\}$ to analyze the stability of singular stationary solutions such as the Landau solution. Here, the Fourier transform of $f \in \CS'(\BR^d)$, $d \in \BN$, has been denoted by $\wh f = \CF [f]$.\par
Leray \cite{Le33} also initiated the study of existence for the two-dimensional boundary value problem in an exterior domain $\Omega \subset \BR^2$. In contrast to the three-dimensional case, he left open the question of whether the solutions satisfy $V(x)\to V_\infty$ as $\lvert x\rvert\to\infty$ even when $V_\infty=0$. Indeed, for general vector fields in two dimensions, finiteness of the Dirichlet integral alone does not imply boundedness of the velocity field at infinity. In addition, the higher-dimensional arguments do not apply directly in two dimensions (see \cite{Galdi}*{Rem.~X.4.4}). For $V_\infty\ne0$, $f\equiv0$, and sufficiently small Reynolds numbers, Finn and Smith \cite{FS67} constructed a \textit{physically reasonable} steady flow past an obstacle and proved its uniqueness among flows sufficiently close to $V_\infty$. Their analysis relied on the Oseen linearization and required $V_\infty \ne 0$. Around the same time, Smith \cite{Sm65} studied the asymptotic behavior of $V (x)$ as $\lvert x \rvert \to \infty$. We refer to \cite{Galdi}*{Ch.~XII} for further details. Notice that the problem becomes more involved when $V_\infty = 0$ since the corresponding linearized solutions have poorer far-field behavior. 
\par 
Fewer results are available for the whole-plane problem with zero velocity at infinity than for the corresponding exterior-domain problem. Fundamental difficulties lie in the fact that the two-dimensional Stokes fundamental solution has a singularity at $x=0$ and grows logarithmically as $\lvert x\rvert\to\infty$. For sufficiently small forces given by a decaying potential with prescribed antisymmetry, Yamazaki \cite{Ya09} constructed stationary solutions tending to zero at infinity. He proved uniqueness among solutions that were sufficiently small in weak $L_2(\BR^2)$ and whose gradients belong to $L_r(\BR^2)$ for some $1<r<2$. He later showed that solutions uniformly small in weak $L_2(\BR^2)$ are stable under small divergence-free initial perturbations in that space \cite{Ya21}*{Thm.~1.4}. Decaster and Iftimie \cite{DI17} determined the asymptotic behavior at infinity of Yamazaki's solutions \cite{Ya09} under additional decay assumptions on the force. For the whole-plane problem without symmetry assumptions on the force, Fujii \cite{F24} proved ill-posedness at the zero flow for the data and solution spaces $\dot B^{\frac{2}{p}-3}_{p,1}(\BR^2)^2$ and $\dot B^{\frac{2}{p}-1}_{p,1}(\BR^2)^2$, respectively, for every $1\le p\le2$. Fujii \cite{Fpre} also proved that suitable forces admit multiple solutions in $\BP L_2(\BR^2):=\{u \in L_2(\BR^2)^2 \,\colon\, \dv u =0\}$, where the divergence equation $\dv u = 0$ is understood in the sense of distributions. Thus existence and uniqueness without symmetry assumptions are less well understood on the whole plane than in higher dimensions. For a survey of the two-dimensional exterior-domain problem, see Korobkov and Ren \cite{KR23}. For suitable smooth external forces, Maekawa and Tsurumi \cite{MT23} constructed classical stationary solutions on $\BR^2$ asymptotic to a small nonzero circular flow, without imposing a symmetry condition on the force.
\par 
As in higher dimensions, perturbations of a nonzero uniform flow can be treated without antisymmetry assumptions on the force. Indeed, the linearization about the uniform flow is the Oseen system considered in \cite{FS67}. For divergence-free $u$, applying the Helmholtz projection $\BP = \CF^{- 1}_\xi (\mathrm{Id} - \lvert \xi \rvert^{- 2} (\xi \otimes \xi)) \CF$ to the momentum equation gives
\begin{equation}
\label{eq-NS-1}
\left\{\begin{aligned}
\alpha \BP [ (u \cdot \nabla) u ] - \Delta u + \alpha \pd_1 u & = \alpha \BP f & \quad & \text{in $\BR^2$}, \\
\lim_{\lvert x \rvert \to \infty} u (x) & = 0.
\end{aligned}\right.				
\end{equation}
Here $\mathrm{Id}$ is the identity matrix, and $\CF$ and $\CF^{-1}$ are the Fourier transform and its inverse. Fujii and Tsurumi \cite{FT24} considered the case $f=\dv F$ for a tensor-valued distribution $F$. Their equation is obtained from \eqref{eq-NS-1}$_1$ by taking the velocity perturbation and the force tensor to be $\alpha u$ and $\alpha^2 F^\top$, respectively. For sufficiently small $F$, they constructed a unique small \textit{mild} solution of \eqref{eq-NS-1}$_1$ in anisotropic Besov spaces.\footnote{They took the Fourier transform in $x_2$ to write \eqref{eq-NS-1}$_1$ in integral form (``mild'' form) and then applied a fixed-point argument based on estimates for the linear solution.} As Fujii and Tsurumi noted in \cite{FT24}*{Rem.~3.2}, their solution space measured differentiability only in the $x_2$-direction. Their theorem did not include the pointwise condition \eqref{eq-NS-1}$_2$. Note that Konieczny and Mucha \cite{KM11} had previously used a similar approach. They further studied the far-field behavior in \eqref{eq-NS-1}$_2$ by comparing the nonlinear flow with the corresponding Oseen flow. They estimated the velocity perturbation in a weighted space after taking the Fourier transform in $x_2$. An earlier result in this direction is due to Galdi \cite{Galdi}*{Ex.~XII.5.1} who asked the reader to prove the existence of a strong solution satisfying the far-field condition \eqref{eq-NS-1}$_2$ (see \cite{Galdi}*{Rem.~XII.5.1}).\footnote{For the corresponding result in an exterior domain, see \cite{Galdi}*{Thm.~XII.5.1}. He discussed the scope of the uniqueness assertion in \cite{Galdi}*{Rem.~XII.5.6}.} The estimates in that exercise also implied that the solution had a finite Dirichlet integral (see \cite{Galdi}*{Rem.~XII.5.7}). Neither Konieczny and Mucha \cite{KM11} nor Fujii and Tsurumi \cite{FT24} stated this conclusion. Recently, Guillod, Korobkov, and Ren \cite{GKR23} studied \eqref{eq-NS-1} for compactly supported forces belonging to $H^{-1}$. Under their smallness condition, they proved uniqueness among all $D$-solutions (solutions with a finite Dirichlet integral) with the prescribed nonzero far-field velocity and established the energy equality. \par 
In the present paper, we construct a stationary solution for a force that need not be compactly supported. Theorem~\ref{th-nonlinear} below proves its regularity and specifies the class in which it is unique. For $1\le q\le2$, the solution obeys the energy equality; see \eqref{energy} below. If $q = 1$, the velocity perturbation is bounded and uniformly continuous on $\mathbb{R}^2$ and tends to zero as $\lvert x \rvert \to \infty$ and, in this case, we derive asymptotic expansions for the flow at large distances. See Corollary \ref{th-decay}. To the best of the author's knowledge, asymptotic stability in the \textit{energy class} has not been established for forced stationary flows on the \textit{whole plane} around a prescribed nonzero uniform flow. In fact, Theorem~\ref{th-stability} establishes convergence in $L_2(\BR^2)^2$ for divergence-free initial perturbations sufficiently small in the \textit{unweighted} $L_2$-norm. For comparison, Maekawa \cite{Ma21} proved asymptotic stability of the physically reasonable stationary flow that Finn and Smith \cite{FS67} constructed in a two-dimensional exterior domain at sufficiently small Reynolds numbers. He required the solenoidal initial perturbations to be sufficiently small in a spatially weighted $L_\infty$-norm. \par 

\subsection{Results}
Before describing our main results, let us recall the definition of homogeneous Besov spaces (see \cite{BCD}*{Ch.~2}). Let $\mathcal S (\BR^d)$ be the Schwartz space of smooth functions on $\BR^d$ that, together with all their derivatives, decrease rapidly at infinity, and let $\mathcal S' (\BR^d)$ be the space of tempered distributions on $\BR^d$. Fix a smooth nonincreasing function $\chi \colon [0, \infty) \to [0, 1]$ such that $\mathrm{supp} (\chi) \subset [0, 1)$ and $\chi = 1$ on $[0, 1 \slash 2)$. Set $\phi (\xi) := \chi (\lvert \xi \rvert \slash 2) - \chi (\lvert \xi \rvert)$. The function $\phi$ belongs to $C^\infty_c (\BR^d; [0, 1])$, has support in $\{\xi \in \BR^d \, \colon\, 1 \slash 2 \le \lvert \xi \rvert \le 2\}$, and satisfies $\sum_{j \in \BZ} \phi (2^{- j} \xi) = 1$ for all $\xi \in \BR^d \setminus \{0\}$. Here $C^\infty_c(\BR^d; O)$ denotes the space of compactly supported smooth functions with values taken in $O \subset \BC$ and $\BZ$ denotes the set of all integers. If $O \in \{\BR, \BC\}$, we simply write $C^\infty_c (\BR^d)$. Define $\varphi_j$ by $\mathcal F [\varphi_j] (\xi) = \phi (2^{- j} \xi)$ and set $\dot \Delta_j f := \varphi_j * f$. For $s \in \BR$ and $1 \le p,q \le \infty$, define the homogeneous Besov space $\dot B^s_{p, q} (\BR^d)$ by
\begin{equation}
\dot B^s_{p, q} (\BR^d) := \{f \in \mathcal S'_h (\BR^d) \, \colon \, \lVert f \rVert_{\dot B^s_{p, q} (\BR^d)} < \infty \},
\end{equation}
where
\begin{equation}
\lVert f \rVert_{\dot B^s_{p, q} (\BR^d)} := \bigg( \sum_{j \in \BZ} \Big( 2^{s j} \lVert \dot \Delta_j f \rVert_{L_p (\BR^d)} \Big)^q \bigg)^{1 \slash q}
\end{equation}
(with the standard modification if $q = \infty$). Here $*$ denotes convolution and $\mathcal S_h' (\BR^d)$ denotes the space of all tempered distributions $f$ satisfying
\begin{equation}
\lim_{\lambda \to \infty} \lVert \mathcal F^{- 1} \theta (\lambda \,\cdot\,) \mathcal F f \rVert_{L_\infty (\BR^d)} = 0 \qquad \text{for any $\theta \in C^\infty_c (\BR^d)$}.
\end{equation}
For $f \in \mathcal S'_h (\BR^d)$, this low-frequency condition ensures that $\lVert f \rVert_{\dot B^s_{p, q} (\BR^d)} = 0$ implies $f = 0$. In addition, if $f \in \mathcal S'_h (\BR^d)$, then the Littlewood--Paley decomposition $f = \sum_{j \in \BZ} \dot \Delta_j f$ holds in $\mathcal S'(\BR^d)$. The space $\dot B^s_{p, q} (\BR^d)$ is complete if either $q = 1$ and $s \le d \slash p$ or $1 < q \le \infty$ and $s < d \slash p$ (see \cite{BCD}*{Thm.~2.25}). For $1\le p\le\infty$, the H\"older conjugate of $p$ is denoted by $p'$, which is defined by $1\slash p+1 \slash p'=1$ with the convention $1\slash \infty=0$. \par
For $1<r<\infty$ and $1\le s\le\infty$, let $L_{r,s}(\BR^2)$ denote the Lorentz space equipped with the norm $\lVert \enskip\cdot \enskip \rVert_{L_{r, s} (\BR^2)}$. We also set $\BP L_{3,\infty}(\BR^2):=\{u \in L_{3, \infty}(\BR^2)^2 \,\colon\, \dv u =0\}$ with the divergence equation $\dv u = 0$ understood in the sense of distributions. For a Banach space $X$ and its continuous dual $X'$, define the duality pairing by
\begin{equation}
\langle \mathsf{x}', \mathsf{x}\rangle_{X',X} := \mathsf{x}'(\mathsf{x}),
\qquad \mathsf{x}'\in X', \quad \mathsf{x}\in X.
\end{equation}
When $X=L_2 (\BR^2)$, we identify $X'$ with $L_2 (\BR^2)$ via the Riesz representation theorem and write $\langle\,\cdot\, , \,\cdot\, \rangle_{L_2 (\BR^2)}$ for the resulting inner product. Our first main result reads as follows.

\begin{theo}
\label{th-nonlinear}
For each $1 \le q \le \infty$, there exist constants $c_0, C > 0$ such that, for every $f \in \dot B^0_{1,q}(\BR^2)^2$ and every $\alpha>0$ satisfying $\alpha\lVert f\rVert_{\dot B^0_{1,q}(\BR^2)}\le c_0$, equation \eqref{eq-NS-1}$_1$ admits a solution $u \in \CS'_h (\BR^2)^2$ satisfying the conditions\footnote{The equation and the divergence-free condition are understood in the sense of distributions with the convection term $(u \cdot \nabla) u$ interpreted as $\dv(u\otimes u)$.}
\begin{alignat}4
\alpha \pd_1 u, \alpha \nabla u_2 & \in \dot B^0_{1, q} (\BR^2)^2, & \quad \nabla^2 u & \in \dot B^0_{1, q} (\BR^2)^8, & \quad \alpha^\frac{1}{3} \nabla u & \in \dot B^0_{\frac32, q} (\BR^2)^4, \\
\alpha u_2 & \in \dot B^0_{2, q} (\BR^2), & \quad \alpha^\frac23 u & \in \dot B^0_{3, q} (\BR^2)^2, & \quad \dv u & = 0 \enskip \text{in $\BR^2$}.
\end{alignat}
This solution satisfies the estimate
\begin{equation}
\label{est-steady}
\begin{split}
\alpha \Big(\lVert \pd_1 u \rVert_{\dot B^0_{1, q} (\BR^2)} + \lVert \nabla u_2 \rVert_{\dot B^0_{1, q} (\BR^2)} \Big) + \lVert \nabla^2 u \rVert_{\dot B^0_{1, q} (\BR^2)} + \alpha^{\frac13} \lVert \nabla u \rVert_{\dot B^0_{\frac32, q} (\BR^2)} & \\
+ \alpha \lVert u_2 \rVert_{\dot B^0_{2, q} (\BR^2)} + \alpha^\frac{2}{3} \lVert u \rVert_{\dot B^0_{3, q} (\BR^2)} + \alpha^\frac{2}{3} \lVert u \rVert_{L_{3,q} (\BR^2)} & \le C \alpha \lVert f \rVert_{\dot B^0_{1, q} (\BR^2)}.
\end{split}
\end{equation}
In addition, there is an absolute constant $\varepsilon>0$ such that any solution $v\in \BP L_{3,\infty}(\BR^2)$ of \eqref{eq-NS-1}$_1$ with $\alpha^{\frac23}\lVert v\rVert_{L_{3,\infty}(\BR^2)}\le\varepsilon$ coincides with $u$. If $1\le q\le2$, the solution has a finite Dirichlet integral and satisfies the energy equality
\begin{equation}
\label{energy}
2 \lVert \mathbb D(u) \rVert_{L_2(\BR^2)}^2
= \alpha \langle f,u\rangle_{\dot H^{-1}_2(\BR^2),\dot H^1_2(\BR^2)},
\end{equation}
where $\mathbb D(u)$ is the symmetric part of the Jacobian matrix of $u$. If $q=1$, the solution satisfies \eqref{eq-NS-1}$_2$ and is bounded and uniformly continuous on $\BR^2$. In this case, the pairing $\langle f,u\rangle_{\dot H^{-1}_2(\BR^2),\dot H^1_2(\BR^2)}$ coincides with $\int_{\BR^2} f\cdot u\d x$. 
\end{theo}

\begin{rema}
\label{th-rema}
We make the following remarks on Theorem~\ref{th-nonlinear}:
\begin{enumerate}
\item The pressure $\mathsf{p}$ in \eqref{eq-NS-original} is given, up to an additive constant, by
\begin{equation}
\label{pressure}
\mathsf{p} = (- \Delta)^{- 1} \alpha \, \dv \Big( (u \cdot \nabla) u - f \Big),
\end{equation}
which implies
\begin{equation}
\lVert \nabla \mathsf{p} \rVert_{\dot B^0_{1, q} (\BR^2)} \le C \alpha \lVert f \rVert_{\dot B^0_{1, q} (\BR^2)}.
\end{equation}
\item If $(u, f)$ satisfies \eqref{eq-NS-1} for some $\alpha>0$, then for every $\lambda>0$, the pair $(u_\lambda,f_\lambda)$ defined by $u_\lambda(x):=u(\lambda x)$ and $f_\lambda(x):=\lambda f(\lambda x)$ satisfies \eqref{eq-NS-1} with $\alpha$ replaced by $\lambda\alpha$. Moreover, we have
\begin{align}
\lVert u_\lambda \rVert_{\dot B^2_{1, q} (\BR^2)} & = \lVert u \rVert_{\dot B^2_{1, q} (\BR^2)}, \\
(\lambda \alpha)^{\frac13} \lVert u_\lambda \rVert_{\dot B^1_{\frac32, q} (\BR^2)} & = \alpha^\frac13 \lVert u \rVert_{\dot B^1_{\frac32, q} (\BR^2)}, \\
(\lambda \alpha)^{\frac23} \lVert u_\lambda \rVert_{\dot B^0_{3, q} (\BR^2)} & = \alpha^\frac23 \lVert u \rVert_{\dot B^0_{3, q} (\BR^2)},
\end{align}
where each equality is understood as a two-sided estimate with constants independent of $\lambda$.\footnote{%
If $\lambda=2^m$ for some $m\in\BZ$, then $\dot\Delta_j u_\lambda=(\dot\Delta_{j-m}u)(\lambda\,\cdot\,)$, and the \textit{equalities} follow by reindexing the dyadic sum. For general $\lambda > 0$, each displayed equality has to be understood up to multiplicative constants independent of $\lambda$ (see \cite{BCD}*{Rem.~2.19}).
} Thus the solution class is invariant under this scaling.
\item For $q=\infty$, consider the point force $f=\varepsilon e_1\delta_0$, where $\varepsilon\ne0$ and $\delta_0$ is the Dirac measure at the origin in $\BR^2$. Then $f\in\dot B^0_{1,\infty}(\BR^2)^2$. If $\alpha\lvert\varepsilon\rvert$ is sufficiently small, the stationary solution $u$ has a logarithmic singularity at the origin and an infinite Dirichlet integral in every neighborhood of the origin; see Corollary~\ref{cor-point-force} below.
\end{enumerate}
\end{rema} 

If $q=1$, the solution satisfies \eqref{eq-NS-1}$_2$, but Theorem~\ref{th-nonlinear} gives no rate of convergence. Note that, if $f=\nabla F$ in the whole plane $\BR^2$ for some scalar potential $F$, then Theorem~\ref{th-nonlinear} gives the following Liouville-type conclusion. The stationary velocity perturbation vanishes identically, and $\mathsf p-\alpha F$ is constant. Indeed, $u=0$ with pressure $\alpha F$ solves the same equations, and thus the uniqueness assertion applies. In this case, the condition \eqref{eq-NS-1}$_2$ is trivially fulfilled. Assuming that forces have the form $f = \nabla F+g$ in the exterior of a ball, we provide far-field expansions of the velocity field, where, in particular, no moment condition on $f$ or $g$ is required if $\nabla F$ vanishes.

\begin{corr}
\label{th-decay}
Suppose that $f$ satisfies the assumptions of Theorem~\ref{th-nonlinear} with $q=1$ and that $f$ is written as
\begin{equation}
\label{comp-f}
f=\nabla F+g\qquad\text{in $\BR^2\setminus\overline{B_R}$}
\end{equation}
for some $R>0$, $F \in \CS_h'(\BR^2)$, and $g \in \CS_h'(\BR^2)^2$, where $B_R :=\{x\in\BR^2:|x|<R\}$. Let $u$ be the solution constructed in Theorem~\ref{th-nonlinear}. Whenever the following integrals converge absolutely, define $M=(M_{jk})_{1\le j,k\le2}$ by
\begin{equation}
M_{jk}:=\int_{\BR^2}\Big(y_j h_k(y)+u_j(y)u_k(y)\Big)\d y,\qquad j,k=1,2,
\end{equation}
where $h:=f-\nabla(\eta_R F)$ and $\eta_R$ is smooth, vanishes near $\overline{B_R}$, and equals one in the exterior of $B_{2R}$. Let $\mathcal E_\alpha$ denote the Oseen tensor defined in Section~\ref{sec-wakeproof} below. For $\mathsf{F} \in L_1(\BR^2)^2$, set
\begin{equation}
\mathcal U_{\mathsf{F}} (x):=\alpha\int_{\lvert y\rvert>\frac{\lvert x \rvert}{2}}\mathcal E_\alpha(x-y) \mathsf{F} (y) \d y, \qquad
\mathcal W_\alpha(x):=\frac{\alpha^{\frac32}x_2}{4\sqrt{\pi}\,\lvert x\rvert^{\frac32}}e^{-\frac{\alpha}{2} (\lvert x\rvert - x_1)}e_1,
\end{equation}
where the integrals defining $\mathcal U_{\mathsf F}$ and the logarithmic potential of $\mathsf F$ are understood almost everywhere. For sufficiently large $\lvert x\rvert$, the continuous representatives of $\mathcal U_{\mathsf F}$ and the logarithmic potential of $\mathsf F$ are used in $(1)$ and $(3)$ below, with $\mathsf F=g$ and $\mathsf F=f$, respectively. Then the following assertions hold.
\begin{enumerate}
\item If $g$ satisfies
\begin{equation}
\label{force-moments}
\int_{\BR^2} (1+ \lvert x_1 \rvert^{\frac14} + \lvert x_2 \rvert^{\frac12}) \lvert g(x) \rvert \d x < \infty,
\end{equation}
then $u\in L_2(\BR^2)^2$ and
\begin{equation}
u(x)=\mathcal U_g(x)+o(\lvert x\rvert^{-\frac12}).
\end{equation}
If, in addition, $g$ satisfies
\begin{equation}
\label{force-moments-2}
\int_{\BR^2} \lvert y \rvert \lvert g (y) \rvert \d y < \infty,
\end{equation}
then, with $\log_+ t:=\max\{0,\log t \}$, $u$ satisfies
\begin{equation}
\label{wake-improved-decay}
u(x)=\frac{\alpha}{4\pi}\int_{\BR^2}\log_+\bigg(\frac{1}{\lvert x-y\rvert}\bigg)g(y)\d y+M_{21}\mathcal W_\alpha(x)+o(\lvert x \rvert^{-1}).
\end{equation}
\item If $g=0$ in \eqref{comp-f}, then $u$ satisfies
\begin{equation}
\label{anisotropic-decay}
u(x)=M_{21}\mathcal W_\alpha(x)+\frac{1}{2\pi \lvert x \rvert^2}\bigg(\mathrm{Id}-\frac{2x\otimes x}{\lvert x \rvert^2}\bigg)
\begin{pmatrix} M_{11}-M_{22} \\ M_{12}+M_{21} \end{pmatrix}
+o\bigg(\frac{1}{\lvert x \rvert(1+\lvert x \rvert - x_1)}\bigg).
\end{equation}
\item Suppose that $\nabla F=0$ in $\BR^2\setminus\overline{B_R}$. Then, without any moment condition on $f$, we have
\begin{equation}
u(x)=\mathcal U_f(x)+O\Big(\lVert f\rVert_{L_1(\BR^2\setminus B_{\frac{\lvert x \rvert}2})}^2\Big)+o(\lvert x \rvert^{-\frac12}).
\end{equation}
If $\int_{\BR^2}\lvert y\rvert\lvert f(y)\rvert\d y<\infty$, then \eqref{wake-improved-decay} holds with both $g$ and $h$ replaced by $f$.
\end{enumerate}
All remainder terms are uniform in direction as $\lvert x \rvert \to\infty$. In addition, the combinations of the entries $M_{jk}$ in the expansions are independent of the cut-off function $\eta_R$.
\end{corr}

\begin{rema}
Let us make two comments on Corollary \ref{th-decay}.
\begin{enumerate}
\item Suppose that $g$ satisfies \eqref{force-moments} and \eqref{force-moments-2} and that, for some $0<\varepsilon\le 3\slash4$,
\begin{equation*}
\int_{\BR^2}\log_+\bigg(\frac{1}{\lvert x-y\rvert}\bigg)g(y)\d y
=O(\lvert x\rvert^{-\frac14-\varepsilon})\qquad\text{as $\lvert x\rvert\to\infty$}.
\end{equation*}
Since $\mathcal W_\alpha(x)=O(\lvert x\rvert^{-1})$, the expansion \eqref{wake-improved-decay} gives $u(x)=O(\lvert x\rvert^{-\frac14-\varepsilon})$. Thus $V_\infty+u$ satisfies the decay condition for a \textit{physically reasonable} flow in the sense of Smith \cite{Sm65}*{p.~350}.
In particular, if $f=\nabla F$ in $\BR^2\setminus\overline{B_R}$, we may take $g=0$ in \eqref{comp-f}, so that $u(x)=O(\lvert x\rvert^{-1})$. For $\lvert x\rvert>R$, the pair $(u,\sp-\alpha F)$ satisfies \eqref{eq-NS-original} with zero right-hand side. Hence $V_\infty+u$ is a \textit{physically reasonable} flow in $\BR^2\setminus\overline{B_R}$.
The remainder in \eqref{anisotropic-decay} is $o(W(x)^{-1})$, where $W$ is the weight in \eqref{decay-weight-kernel} for the gradient $K_\alpha=\nabla\mathcal E_\alpha$ of the Oseen tensor.
\item For $x=(X,z\sqrt{X \slash \alpha})$ with $z$ fixed, expansion \eqref{anisotropic-decay} implies $X u_1(x)\to \alpha M_{21}z e^{-z^2/4}/(4\sqrt{\pi})$ as $X\to\infty$. The transverse profile $z e^{-z^2/4}$ also occurs in the $a_4$-term of van Baalen's downstream expansion for exterior flows \cite{B07}*{eq.~(1.9)}. Our whole-plane expansion \eqref{anisotropic-decay} identifies the coefficient of $\mathcal W_\alpha$ as $M_{21}=\int_{\BR^2}(y_2h_1+u_2u_1)\d y$ and provides a remainder estimate uniform in direction.
\end{enumerate}
\end{rema}

Finally, we establish the asymptotic stability of the stationary solutions constructed in Theorem~\ref{th-nonlinear} under small perturbations.
\begin{theo}
\label{th-stability}
Let $1\le q\le\infty$. There are constants $c_*,C>0$ with $c_*\le c_0$ for which the following statement holds. Suppose that
$f\in\dot B^0_{1,q}(\BR^2)^2$ and
\begin{equation}
\label{st-data}
\alpha\lVert f\rVert_{\dot B^0_{1,q}(\BR^2)}\le c_*.
\end{equation}
Let $u$ be the stationary solution of Theorem~\ref{th-nonlinear}.
For every initial velocity $V_0$ satisfying
\begin{equation}
\label{st-initial-data}
V_0-V_\infty-u\in \BP L_2(\BR^2),\qquad
\alpha\lVert V_0-V_\infty-u\rVert_{L_2(\BR^2)}\le c_*,
\end{equation}
equations \eqref{eq-NS-time-reduced}$_{1,2,4}$ admit a global distributional solution $(v,\mathsf Q)$ with initial velocity $V_0-V_\infty$ such that
\begin{equation}
\label{st-energy-class}
v-u\in C([0,\infty);\BP L_2(\BR^2)),\qquad
\nabla(v-u)\in L_2((0,\infty)\times\BR^2).
\end{equation}
The perturbation $v - u$ satisfies
\begin{equation}
\label{st-energy-bound}
\sup_{t\ge0}\lVert v(\,\cdot\, , t) -u (\,\cdot\,) \rVert_{L_2(\BR^2)}
+\lVert\nabla(v-u)\rVert_{L_2((0,\infty)\times\BR^2)}
\le C\lVert V_0-V_\infty-u\rVert_{L_2(\BR^2)}
\end{equation}
and
\begin{equation}
\label{st-decay}
\lim_{t\to\infty}\lVert v(t)-u\rVert_{L_2(\BR^2)}=0.
\end{equation}
The velocity field $v$ is unique in the class \eqref{st-energy-class} for the given force and initial velocity.
\end{theo}

\begin{rema}
Let $q=\infty$ in Theorem \ref{th-stability}. If $\varepsilon\ne0$ and $\alpha\lvert\varepsilon\rvert$ is sufficiently small, the point force $f=\varepsilon e_1\delta_0$ gives rise to a steady solution $u$ with a logarithmic singularity at the origin (cf. \eqref{point-force-singularity} below). However, by Theorem~\ref{th-stability}, such a $u$ is asymptotically stable under sufficiently small divergence-free initial perturbations in $L_2(\BR^2)^2$ \textit{without} any spatial weights. See Corollary~\ref{cor-point-force} for details.
\end{rema}

\subsection{Strategy}
For $\alpha>0$, consider a solution $u\in\CS'_h(\BR^2)^2$ of
\begin{equation}
\label{eq-linear}
- \Delta u + \alpha \pd_1 u = \alpha \BP f \quad \text{in $\BR^2$}.
\end{equation}
Set $L_\alpha(\xi)= \lvert \xi \rvert^2+i\alpha\xi_1$ and $\Phi_\alpha(\xi)=L_\alpha(\xi)^{-1}$ for $\xi\ne0$. Then we have
\begin{equation}
\label{def-u}
\dot\Delta_j u = \CF^{-1}_\xi\Big[\Phi_\alpha(\xi) \CF_x[\alpha\BP\dot\Delta_j f](\xi)\Big], \qquad j\in\BZ.
\end{equation}
The proof of Theorem~\ref{th-nonlinear} requires estimates for $u$ in homogeneous Besov spaces. The second derivatives of the Oseen tensor lack the homogeneity of degree $-2$ required by the Calder\'on--Zygmund theorem for homogeneous kernels (see \cite{Galdi}*{pp.~445--446}). In addition, the classical multiplier theorems of Marcinkiewicz \cite{M39} and Lizorkin \cite{L63} do not directly imply the estimate needed here, since it is required to assume $p>1$ (see Arendt and Bu \cite{AB04} for a related periodic multiplier theorem on Besov spaces). To obtain the endpoint estimate, we use the representation
\begin{equation}
\Phi_\alpha (\xi) = \int_0^\infty e^{- t L_\alpha (\xi)} \d t = \int_0^\infty e^{- t \lvert \xi \rvert^2} \cdot e^{- i \alpha \xi_1 t} \d t,
\end{equation}
where the integrals converge since $L_\alpha(\xi)$ has positive real part for all $\xi \in \BR^2 \setminus \{0\}$. The factor $e^{-i\alpha\xi_1t}$ translates the localized heat kernel in the $x_1$-direction and preserves its $L_1$-norm. This yields uniform $L_1$-bounds for the localized second-derivative kernels. For the lower-order estimates, we interpolate estimates for the localized kernels and apply the Bernstein--Nikolskii inequality (see \cite{BCD}*{Lem.~2.1}). Real interpolation also gives the estimate
\begin{equation}
\alpha^{\frac23}\lVert u \rVert_{L_{3,q}(\BR^2)} \le C\Big(\lVert \nabla^2 u \rVert_{\dot B^0_{1,q}(\BR^2)} + \alpha\lVert \pd_1 u \rVert_{\dot B^0_{1,q}(\BR^2)}\Big);
\end{equation}
see \eqref{directional-weak-L3} below. To construct the stationary solution in Theorem~\ref{th-nonlinear}, we use a fixed-point argument based on these linear estimates and the bilinear estimate
\begin{equation}
\lVert fg\rVert_{\dot B^1_{1,q}(\BR^2)} \le C\Big( \lVert\pd_1 f\rVert_{\dot B^0_{1,\infty}(\BR^2)} \lVert\nabla^2g\rVert_{\dot B^0_{1,q}(\BR^2)} +\lVert\pd_1 g\rVert_{\dot B^0_{1,\infty}(\BR^2)} \lVert\nabla^2f\rVert_{\dot B^0_{1,q}(\BR^2)} \Big), \quad 1 \le q \le \infty
\end{equation}
for $f, g \in \dot B^2_{1, q} (\mathbb{R}^2)$ satisfying $\pd_1 f, \pd_1 g \in \dot B^0_{1, \infty} (\BR^2)$ (see Proposition~\ref{prop-product}). \par 
In part (1) of Corollary~\ref{th-decay}, under \eqref{force-moments}, we cut off the exterior potential using a smooth function $\eta_R$ that vanishes near $\overline{B_R}$ and equals one in the exterior of $B_{2R}$, where $R> 0$. Set $h := f - \nabla(\eta_R F) = G + g$, where $G$ is compactly supported. Since $f-h$ is a potential field, it follows that
\begin{equation}
P(\xi)\wh h(\xi)=P(\xi)\wh f(\xi), \qquad P(\xi):=\mathrm{Id}-\lvert\xi\rvert^{-2}\xi\otimes\xi, \qquad \xi\in \BR^2 \setminus \{0\}.
\end{equation}
Setting $\xi=\rho \, e_j$ and passing to the limit as $\rho\downarrow0$, we obtain $P(e_j)\wh h(0)=P(e_j)\wh f(0)$ for $j=1,2$. The assumption $f\in\dot B^0_{1,1}(\BR^2)^2$ gives $\wh f(0)=0$, as shown in the proof of Corollary~\ref{th-decay}. It follows that $\wh h(0)=0$, and hence the Fourier integral for $\wh h$ can be written with $e^{-iy\cdot\xi}-1$ in place of $e^{-iy\cdot\xi}$. We infer from $\lvert L_\alpha(\xi) \rvert^2 \ge \xi_2^4 + \alpha^2\xi_1^2$ that
\begin{equation}
\alpha \big\lVert \Phi_\alpha(\xi)(e^{-iy\cdot\xi}-1) \big\rVert_{L_2(\BR^2)} \le C \Big( \alpha^{\frac14}\lvert y_1 \rvert^{\frac14} + \alpha^{\frac12}\lvert y_2 \rvert^{\frac12} \Big).
\end{equation}
Under the moment condition \eqref{force-moments}, this estimate shows that the associated linear solution belongs to $L_2(\BR^2)^2$.
Then an estimate for the gradient of the Oseen tensor shows that the successive approximations are uniformly bounded in
$L_2(\BR^2)^2$, from which $u\in L_2(\BR^2)^2$ follows. Under \eqref{force-moments-2}, we use the formula
\begin{equation}
u_L(x) = \frac\alpha{4 \pi} \int_{\BR^2} \log_+ \bigg(\frac1{\lvert x-y \rvert} \bigg) g(y) \d y + O(\lvert x \rvert^{-1})
\end{equation}
for almost every $x$ of sufficiently large size, where $u_L$ is the associated linear solution; see also \cite{H16}*{Sec.~4}. We estimate the nonlinear term $u-u_L$ using the integral kernel of $(-\Delta+\alpha\pd_1)^{-1}\BP\dv$. If $g = 0$ in \eqref{comp-f}, replacing $\sp$ by $\sp-\alpha\eta_R F$ reduces the force to the compactly supported field $h$. Then the flow satisfies the homogeneous stationary equations in the exterior of a ball. Since $\dv u=0$, the velocity flux across each sufficiently large circle centered at the origin vanishes. Since $\wh h(0)=0$, the total momentum flux across each such circle, computed with the modified pressure, also vanishes. For flow past a fixed no-slip obstacle, the resultant force also includes the force exerted by the obstacle on the fluid (cf.~\cite{Galdi}*{Thm.~XII.8.1}), but in the present case the net-force term in the Oseen expansion vanishes (cf. \cite{B70}*{Thm.~6.1} and \cite{GW17}*{Thm.~1}). After this cancellation, the first moment of $h$ and the integral of $u\otimes u$ determine the coefficients in \eqref{anisotropic-decay}. \par 
Yamazaki \cite{Ya21}*{Thm.~1.4} measured the smallness of both the background solution and the initial perturbation in weak $L_2(\BR^2)$. In contrast, in Theorem~\ref{th-stability}, we measure the stationary perturbation in $\BP L_{3, \infty} (\BR^2)$ and take the initial perturbation in $\BP L_2(\BR^2)$. For the point force, the stationary perturbation $u$ belongs to $L_4(\BR^2)^2$ and satisfies $u\notin L_3(\BR^2)^2$. Since $L_{2,\infty}(\BR^2)\cap L_4(\BR^2)\hookrightarrow L_3(\BR^2)$ by interpolation, this $u$ does not belong to the weak $L_2$ space that Yamazaki assumed for the background solution. The construction uses a standard iteration in the energy class \eqref{st-energy-class}. To close the iteration, we use the Oseen semigroup to estimate the mixed terms in $L_2(\BR_+\times\BR^2)$, where $\BR_+ := (0, \infty)$. 

\subsection{Plan of the paper}
Section~\ref{sec-4} gives estimates for solutions of \eqref{eq-linear} and for products in homogeneous Besov spaces. We prove Theorem~\ref{th-nonlinear} in Section~\ref{sec-5} and Corollary~\ref{th-decay} in
Section~\ref{sec-wakeproof}. In Section~\ref{sec-stability}, we prove Theorem~\ref{th-stability} and treat the case of a point force. 

\section{Estimates}
\label{sec-4}
\subsection{Estimates for solutions of the linear equation}
In this section, we prove the following result.
\begin{theo}
\label{theorem-linear}
Let $\alpha>0$, $1\le p,q\le\infty$, and $s\in\BR$.
Suppose that $f\in\dot B^s_{p,q}(\BR^2)^2$ and that
$u=(u_1,u_2)\in\CS'_h(\BR^2)^2$ is divergence-free and satisfies
\begin{equation}
-\Delta u+\alpha\pd_1u+\nabla\pi=\alpha f
\quad\text{in $\CS'(\BR^2)^2$}
\end{equation}
for some $\pi\in\CS'(\BR^2)$. Then $u$ satisfies the estimate 
\begin{equation}
\label{linear-est-1}
\alpha \Big(\lVert \pd_1 u \rVert_{\dot B^s_{p, q} (\BR^2)} + \lVert \nabla u_2 \rVert_{\dot B^s_{p, q} (\BR^2)} \Big) + \lVert \nabla^2 u \rVert_{\dot B^s_{p, q} (\BR^2)} \le C \alpha \lVert f \rVert_{\dot B^s_{p, q} (\BR^2)}.
\end{equation}
Furthermore, the following assertions hold:

\begin{enumerate}
\item Set $1 \slash r_1 := 1 \slash p_1 - 1 \slash 3$, $1 \slash r_2 := 1 \slash p_2 - 1 \slash 2$, and $1 \slash r_3 := 1 \slash p_3 - 2 \slash 3$. Then there hold
\begin{equation}
\label{linear-est-2}
\begin{split}
\alpha^{\frac13} \lVert \nabla u \rVert_{\dot B^s_{r_1, q} (\BR^2)} & \le C \alpha \lVert f \rVert_{\dot B^s_{p_1, q} (\BR^2)}, \qquad 1 \le p_1 \le 3, \\
\alpha \lVert u_2 \rVert_{\dot B^s_{ r_2, q} (\BR^2)} & \le C \alpha \lVert f \rVert_{\dot B^s_{p_2, q} (\BR^2)}, \qquad 1 \le p_2 \le 2, \\
\alpha^\frac{2}{3} \lVert u \rVert_{\dot B^s_{ r_3 , q} (\BR^2)} & \le C \alpha \lVert f \rVert_{\dot B^s_{p_3, q} (\BR^2)}, \qquad 1 \le p_3 \le \frac{3}{2}
\end{split}	
\end{equation}
provided that $f \in \dot B^s_{p_k, q} (\BR^2)^2$ for $k \in \{1,2,3\}$.	
\item For every $1\le q\le\infty$ and $f\in\dot B^0_{1,q}(\BR^2)^2$, equation \eqref{eq-linear} has a unique solution $u\in L_{3,\infty}(\BR^2)^2$. This solution belongs to $L_{3,q}(\BR^2)^2$ and satisfies
\begin{equation}
\label{linear-weak-L3}
\alpha^{\frac23}\lVert u\rVert_{L_{3,q}(\BR^2)} \le C\alpha\lVert f\rVert_{\dot B^0_{1,q}(\BR^2)}.
\end{equation}
\end{enumerate} 
All constants $C$ are independent of $\alpha$.
\end{theo}

\begin{rema}
We refer to Galdi \cite{G92}*{Thm.~1.1} (cf. \cite{Galdi}*{Thm.~VII.4.1}) for the corresponding estimates in Lebesgue and homogeneous Sobolev spaces of $L_p$-type. Our estimates include the endpoint case $p=1$, which is used in the next section. 
\end{rema}

\begin{proof}
Recall that $\{\CF[\varphi_j]\}_{j \in \BZ}$ is the dyadic partition of unity in Fourier space. For each $j \in \BZ$, set $\wt \varphi_j := \varphi_{j - 1} + \varphi_j + \varphi_{j + 1}$. For all $g \in \CS' (\BR^2)$, we have
$\dot \Delta_j g = \wt \varphi_j * \dot \Delta_j g$, $j \in \BZ$. By \eqref{def-u},
\begin{align}
\dot\Delta_j u(x) & = \CF^{- 1}_\xi \Big[\Phi_\alpha (\xi) \CF_x [\wt \varphi_j] (\xi) \CF_x [\alpha\BP\dot\Delta_j f ] (\xi)\Big] (x) \\
& = \Big[\CF^{- 1}_\xi \Big[\Phi_\alpha (\xi) \CF_x [\wt \varphi_j] (\xi) \Big] * (\alpha\BP\dot\Delta_j f) \Big] (x).
\end{align}
Young's convolution inequality yields
\begin{equation}
\label{young}
\begin{split}
\lVert \nabla^{2 - k} \dot\Delta_j u \rVert_{L_{r} (\BR^2)} & \le \Big\lVert \nabla^{2 - k} \CF^{- 1}_\xi \Big[\Phi_\alpha (\xi) \CF_x [\wt \varphi_j ] (\xi) \Big] \Big\rVert_{L_\frac{3}{3 - k} (\BR^2)} \lVert \alpha\BP\dot\Delta_j f \rVert_{L_{p} (\BR^2)} \\
& \le C \alpha \Big\lVert \nabla^{2 - k} \CF^{- 1}_\xi \Big[\Phi_\alpha (\xi) \CF_x [\wt \varphi_j ] (\xi) \Big] \Big\rVert_{L_\frac{3}{3 - k} (\BR^2)} \lVert \dot\Delta_j f \rVert_{L_{p} (\BR^2)}
\end{split}
\end{equation}
for $k \in \{0,1,2\}$ and $1\le p\le\infty$ with $1\slash r = 1\slash p - k\slash3 \ge0$. Here $\nabla^0:=\mathrm{Id}$. The second inequality uses the uniform bound $\lVert \BP \dot \Delta_j f \rVert_{L_p (\BR^2)} \le C \lVert \dot \Delta_j f \rVert_{L_p (\BR^2)}$ for $1 \le p \le \infty$ (see \cite{BCD}*{Prop.~2.30}). \par 
To apply \eqref{young} with $k=0$, we first show that there is a constant $C$ independent of $j$ such that
\begin{equation}
\Big\lVert \nabla^2 \CF^{- 1}_\xi \Big[\Phi_\alpha (\xi) \CF_x [\wt \varphi_j ] (\xi) \Big] \Big\rVert_{L_1 (\BR^2)} \le C.
\end{equation}
Indeed, we write
\begin{equation}
\Phi_\alpha (\xi) \CF_x [\wt \varphi_j ] (\xi) = \sum_{\ell = -1}^1 \int_0^\infty e^{- t L_\alpha (\xi)} \phi (2^{- (j + \ell)} \xi) \d t
\end{equation}
to obtain
\begin{align}
\Big\lVert \nabla^2 \CF^{- 1}_\xi \Big[\Phi_\alpha (\xi) \CF_x [\wt \varphi_j ] (\xi) \Big] \Big\rVert_{L_1 (\BR^2)} & \le C 2^{2 j} \sum_{\ell = -1}^1 \int_0^\infty \Big\lVert \CF^{- 1}_\xi \Big[ e^{- t L_\alpha (\xi)} \phi (2^{- (j + \ell)} \xi) \Big] \Big\rVert_{L_1 (\BR^2)} \d t \\
& = C 2^{2 j} \sum_{\ell = -1}^1 \int_0^\infty \Big\lVert \CF^{- 1}_\xi \Big[ e^{- t \lvert \xi \rvert^2} \phi (2^{- (j + \ell)} \xi) \Big] (\, \cdot \, - \alpha t e_1) \Big\rVert_{L_1 (\BR^2)} \d t \\
& = C 2^{2 j} \sum_{\ell = -1}^1 \int_0^\infty \Big\lVert \CF^{- 1}_\xi \Big[ e^{- t \lvert \xi \rvert^2} \phi (2^{- (j + \ell)} \xi) \Big] \Big\rVert_{L_1 (\BR^2)} \d t,
\end{align}
where we used the Bernstein--Nikolskii inequality (see \cite{BCD}*{Lem.~2.1}) in the first step. Applying the heat kernel estimate in \cite{BCD}*{eq.~(2.3)} gives
\begin{equation}
\Big\lVert \CF^{- 1}_\xi \Big[ e^{- t \lvert \xi \rvert^2} \phi (2^{- (j + \ell)} \xi) \Big] \Big\rVert_{L_1 (\BR^2)} \le C e^{- c t 2^{2 (j + \ell - 1)}},
\end{equation}
where $C$ and $c$ are constants independent of $j$ and $\ell$. Hence we have
\begin{equation}
\label{est-1}
\Big\lVert \nabla^2 \CF^{- 1}_\xi \Big[\Phi_\alpha (\xi) \CF_x [\wt \varphi_j ] (\xi) \Big] \Big\rVert_{L_1 (\BR^2)} \le C 2^{2 j} \sum_{\ell = -1}^1 \int_0^\infty e^{- c t 2^{2 (j + \ell - 1)}} \d t \le C,
\end{equation}
which, together with \eqref{young}, yields
\begin{equation}
\lVert \nabla^2 \dot\Delta_j u \rVert_{L_p (\BR^2)} \le C \alpha \lVert \dot\Delta_j f \rVert_{L_p (\BR^2)}.
\end{equation}
Multiplying both sides by $2^{s j}$ and taking the $\ell_q(\BZ)$-norm, we obtain
\begin{equation}
\label{bound}
\lVert \nabla^2 u \rVert_{\dot B^s_{p, q} (\BR^2)} \le C \alpha \lVert f \rVert_{\dot B^s_{p, q} (\BR^2)}.
\end{equation}
Together with the preceding bound, the localized equation $\alpha\pd_1\dot\Delta_j u =\Delta\dot\Delta_j u+\alpha\BP\dot\Delta_j f$ yields
\begin{equation}
\label{bound-2}
\alpha \lVert \pd_1 u \rVert_{\dot B^s_{p, q} (\BR^2)} \le C \alpha \lVert f \rVert_{\dot B^s_{p, q} (\BR^2)}.
\end{equation}
\par 
Since $\dv u = 0$, we have $\nabla u_2 = (\pd_1 u_2, -\pd_1 u_1)$. Thus \eqref{bound-2} gives
\begin{equation}
\alpha \lVert \nabla u_2 \rVert_{\dot B^s_{p, q} (\BR^2)} \le C \alpha \lVert f \rVert_{\dot B^s_{p, q} (\BR^2)}. 
\end{equation}
By the embedding $\dot B^{s + 1}_{p_2, q} (\BR^2) \hookrightarrow \dot B^s_{r_2, q} (\BR^2)$ for $1 \le p_2 \le 2$, we also have
\begin{equation}
\alpha \lVert u_2 \rVert_{\dot B^s_{r_2, q} (\BR^2)} \le C \alpha \lVert \nabla u_2 \rVert_{\dot B^s_{p_2, q} (\BR^2)} \le C \alpha \lVert f \rVert_{\dot B^s_{p_2, q} (\BR^2)}, \qquad 1 \le p_2 \le 2. 
\end{equation}
This proves the second inequality in \eqref{linear-est-2}. \par 
It remains to prove the first and third inequalities in \eqref{linear-est-2}. Since $\wh{\wt\varphi_j}$ is supported in the annulus $2^{j-2} \le \lvert \xi \rvert \le 2^{j+2}$, the Bernstein--Nikolskii inequality (see \cite{BCD}*{Lem.~2.1}) and \eqref{est-1} yield
\begin{equation}
\label{local-1}
\Big\lVert \CF^{-1}_\xi \big[\Phi_\alpha \wh{\wt\varphi_j}\big] \Big\rVert_{L_1(\BR^2)} \le C 2^{-2j} \Big\lVert \nabla^2 \CF^{-1}_\xi \big[\Phi_\alpha \wh{\wt\varphi_j}\big] \Big\rVert_{L_1(\BR^2)} \le C 2^{-2j}.
\end{equation}
The identity $(\lvert \xi \rvert^2 + i\alpha\xi_1)\Phi_\alpha(\xi)=1$ for $\xi\ne0$ gives $\alpha \pd_1 \CF^{-1}_\xi [\Phi_\alpha \wh{\wt\varphi_j} ] = \wt\varphi_j + \Delta \CF^{-1}_\xi [\Phi_\alpha \wh{\wt\varphi_j}]$. Hence we obtain
\begin{equation}
\alpha \Big\lVert \pd_1 \CF^{-1}_\xi \big[\Phi_\alpha \wh{\wt\varphi_j}\big] \Big\rVert_{L_1(\BR^2)} \le \lVert \wt\varphi_j \rVert_{L_1(\BR^2)} + \Big\lVert \Delta \CF^{-1}_\xi \big[\Phi_\alpha \wh{\wt\varphi_j}\big] \Big\rVert_{L_1(\BR^2)} \le C
\end{equation}
by \eqref{est-1} and $\lVert \wt\varphi_j \rVert_{L_1(\BR^2)} \le 3\lVert \varphi_0 \rVert_{L_1(\BR^2)}$. Since $\Phi_\alpha \wh{\wt\varphi_j} \in C_c^\infty(\BR^2)$, its inverse Fourier transform belongs to $\CS(\BR^2)$, which enables us to write
\begin{equation}
\CF^{-1}_\xi [\Phi_\alpha \wh{\wt\varphi_j} ] (x) = \int_{- \infty}^{x_1} \int_{- \infty}^{x_2} \pd_1 \pd_2 \CF^{-1}_\xi [\Phi_\alpha \wh{\wt\varphi_j} ] (y_1, y_2) \d y_2 \d y_1.
\end{equation}
Then the Bernstein--Nikolskii inequality (see \cite{BCD}*{Lem.~2.1}) implies
\begin{align}
\label{local-2}
\Big\lVert \CF^{-1}_\xi [\Phi_\alpha \wh{\wt\varphi_j} ] \Big\rVert_{L_\infty(\BR^2)} \le \Big\lVert \pd_1\pd_2 \CF^{-1}_\xi  [\Phi_\alpha \wh{\wt\varphi_j} ] \Big\rVert_{L_1(\BR^2)} \le C 2^j \Big\lVert \pd_1 \CF^{-1}_\xi  [\Phi_\alpha \wh{\wt\varphi_j} ] \Big\rVert_{L_1(\BR^2)} \le C \alpha^{-1} 2^j.
\end{align}
By complex interpolation, we infer from \eqref{local-1} and \eqref{local-2} that 
\begin{equation}
\Big\lVert \CF^{-1}_\xi \big[\Phi_\alpha \wh{\wt\varphi_j}\big] \Big\rVert_{L_r(\BR^2)} \le C \alpha^{\frac1r-1} 2^{(1-\frac3r)j}, \qquad 1\le r\le\infty.
\end{equation}
For $r=3$, this gives an $L_3$ bound of $C\alpha^{-\frac23}$ for the kernel. For $r=3 \slash 2$, a further application of the Bernstein--Nikolskii inequality (see \cite{BCD}*{Lem.~2.1}) yields
\begin{equation}
\Big\lVert \nabla \CF^{-1}_\xi [\Phi_\alpha \wh{\wt\varphi_j} ] \Big\rVert_{L_{\frac32}(\BR^2)}
\le C 2^j \Big\lVert \CF^{-1}_\xi [\Phi_\alpha \wh{\wt\varphi_j} ] \Big\rVert_{L_{\frac32}(\BR^2)} \le C \alpha^{-\frac13}.
\end{equation}
Applying \eqref{young} with $k=1$ and $k=2$, multiplying by $2^{s j}$, and taking the $\ell_q(\BZ)$-norm, we obtain the first and third inequalities in \eqref{linear-est-2}, respectively. \par
We now turn to assertion (2). Let $\{w_j\}_{j\in\BZ}$ be a sequence such that $\wh w_j$ is supported in the annulus $2^{j-1}\le\lvert\xi\rvert\le 2^{j+1}$ for each $j\in\BZ$. Set
\begin{equation}
a_j := \lVert \nabla^2 w_j \rVert_{L_1 (\BR^2)} + \alpha\lVert \pd_1 w_j \rVert_{L_1 (\BR^2)}
\end{equation}
and suppose that $\{a_j\}_{j\in\BZ}\in\ell_q(\BZ)$. We have
\begin{equation}
\label{directional-block-bounds}
\lVert w_j \rVert_{L_1 (\BR^2)} \le C2^{- 2 j}\lVert \nabla^2w_j \rVert_{L_1 (\BR^2)},\qquad
\lVert w_j \rVert_{L_\infty (\BR^2)} \le C2^j\lVert \pd_1w_j \rVert_{L_1 (\BR^2)}.
\end{equation}
The first inequality follows from the Bernstein--Nikolskii inequality (see \cite{BCD}*{Lem.~2.1}). For the second inequality, we integrate in $x_1$ and apply the Bernstein--Nikolskii inequality in $x_2$ to obtain
\begin{equation}
\label{BNineq}
\lVert w_j \rVert_{L_\infty(\BR^2)} \le \sup_{x_2 \in \BR}\int_{\BR}\lvert\pd_1w_j(s,x_2)\rvert\d s \le \int_{\BR}\lVert \pd_1w_j(s,\,\cdot\,) \rVert_{L_\infty(\BR)}\d s \le C2^j\lVert \pd_1w_j \rVert_{L_1(\BR^2)}.
\end{equation}
By \eqref{directional-block-bounds}, the sums over $j>J$ and $j\le J$ converge in $L_1(\BR^2)$ and $L_\infty(\BR^2)$, respectively, for each $J\in\BZ$. Set $w:=\sum_{j\in\BZ} w_j$ and write $K(\tau,w)$ for the $K$-functional of the couple $(L_1(\BR^2),L_\infty(\BR^2))$. For $\tau_J:=\alpha 2^{-3J}$, we have
\begin{align}
\tau_J^{-\frac23}K(\tau_J,w)
& \le \tau_J^{-\frac23}\bigg(
\bigg\lVert \sum_{j>J}w_j \bigg\rVert_{L_1(\BR^2)}
+ \tau_J\bigg\lVert \sum_{j\le J}w_j \bigg\rVert_{L_\infty(\BR^2)}\bigg) \\
& \le C\alpha^{-\frac23}\bigg(\sum_{j>J}2^{-2(j-J)}a_j+\sum_{j\le J}2^{j-J}a_j\bigg).
\end{align}
For $\tau_{J+1}\le\tau\le\tau_J$, we have $\tau^{-\frac23}K(\tau,w)\le 4\tau_J^{-\frac23}K(\tau_J,w)$ by monotonicity of $K(\tau,w)$ in $\tau$. Since we have $\int_{\tau_{J+1}}^{\tau_J} \mathrm{d}\tau \slash \tau = \log 8$ for each $J$, the real interpolation $(L_1 (\BR^2), L_\infty (\BR^2))_{\frac23,q}=L_{3,q} (\BR^2)$ implies
\begin{equation}
\label{interpolation-estimate}
\alpha^{\frac23}\lVert w \rVert_{L_{3,q}(\BR^2)} \le C\alpha^{\frac23}\lVert \{\tau_J^{-\frac23}K(\tau_J,w) \}_{J\in\BZ} \rVert_{\ell_q(\BZ)} \le C \lVert \{a_j \}_{j\in\BZ} \rVert_{\ell_q(\BZ)},
\end{equation}
where the last step uses the discrete form of Young's convolution inequality:
\begin{equation}
\bigg\lVert \bigg(\sum_{j \in \BZ} k_{J - j} a_j \bigg)_{J \in \BZ} \bigg\rVert_{\ell_q (\BZ)} \le \lVert \{k_{j'}\}_{j' \in \BZ} \rVert_{\ell_1 (\BZ)} \lVert \{a_j\}_{j \in \BZ} \rVert_{\ell_q (\BZ)}, \qquad k_{j'} := \begin{dcases}
2^{2 j'} , & \quad j' < 0, \\
2^{- j'} , & \quad j' \ge 0.
\end{dcases}
\end{equation}
We now apply \eqref{interpolation-estimate} to $w_j=\dot\Delta_j v$ for $v\in\CS'_h(\BR^2)^2$ to obtain
\begin{equation}
\label{directional-weak-L3}
\alpha^{\frac23}\lVert v \rVert_{L_{3,q}(\BR^2)} \le C\Big(\lVert \nabla^2 v \rVert_{\dot B^0_{1,q}(\BR^2)} + \alpha\lVert \pd_1 v \rVert_{\dot B^0_{1,q}(\BR^2)}\Big).
\end{equation}
\par
For $f\in\dot B^0_{1,q}(\BR^2)^2$, let $u_j$ be the right-hand side of \eqref{def-u}. The estimates used to prove \eqref{bound} and \eqref{bound-2} give
\begin{equation}
\lVert \nabla^2 u_j \rVert_{L_1(\BR^2)} + \alpha\lVert \pd_1 u_j \rVert_{L_1(\BR^2)}
\le C\alpha\lVert \dot\Delta_j f \rVert_{L_1(\BR^2)}.
\end{equation}
Applying \eqref{interpolation-estimate} with $w_j=u_j$, we have
\begin{align}
\alpha^{\frac23}\lVert u\rVert_{L_{3,q}(\BR^2)} & \le C \Big\lVert \Big\{\lVert \nabla^2 u_j \rVert_{L_1 (\BR^2)} + \alpha\lVert \pd_1 u_j \rVert_{L_1 (\BR^2)} \Big\}_{j\in\BZ} \Big\rVert_{\ell_q(\BZ)} \\
& \le C \alpha \lVert \{ \lVert \dot \Delta_j f \rVert_{L_1 (\BR^2)} \}_{j \in \BZ} \rVert_{\ell_q (\BZ)} \\
& = C \alpha \lVert f \rVert_{\dot B^0_{1, q} (\BR^2)},
\end{align}
where $u:=\sum_{j\in\BZ}u_j$. This proves \eqref{linear-weak-L3}. By construction, $\dot\Delta_j u = u_j$ for every $j \in \BZ$ and we have
\begin{equation}
\left\{\begin{aligned}
(-\Delta + \alpha\pd_1)\dot\Delta_j u & = \alpha\dot\Delta_j\BP f & \quad & \text{in $\BR^2$}, \\
\dv(\dot\Delta_j u) & = 0 & \quad & \text{in $\BR^2$}
\end{aligned}\right.	
\end{equation}
for almost every $x \in \BR^2$. Since $u$ and $\BP f$ belong to $\CS'_h(\BR^2)^2$, we may sum these equations over $j \in \BZ$ in $\CS'(\BR^2)$ to obtain 
\begin{equation}
\left\{\begin{aligned}
(-\Delta + \alpha\pd_1) u & = \alpha \BP f & \quad & \text{in $\BR^2$}, \\
\dv u & = 0 & \quad & \text{in $\BR^2$}.
\end{aligned}\right.
\end{equation}
For uniqueness, let $\delta u$ be the difference of two solutions in $L_{3,\infty}(\BR^2)^2$. Then $(-\Delta + \alpha\pd_1)\dot\Delta_j (\delta u) = 0$ for every $j \in \BZ$. Since $\lvert \xi \rvert^2 + i\alpha\xi_1$ has positive real part on each annulus $\{\xi \in \BR^2 \,\colon\, 2^{j - 1} \le \lvert \xi \rvert \le 2^{j + 1}\}$, we obtain $\dot\Delta_j (\delta u) = 0$ for every $j \in \BZ$. Since $\delta u \in \CS'_h(\BR^2)^2$, we conclude that $\delta u = 0$. The proof is complete.
\end{proof}

\subsection{A kernel estimate for the Oseen semigroup}
\label{subsec-oseen-kernels}
For $t>0$, let
\begin{equation}
G_t(x):=(4\pi t)^{-1}e^{-\frac{\lvert x \rvert^2}{4t}}, \qquad S_\alpha(t)g:=(G_t*g)(\,\cdot-\alpha t e_1).
\end{equation}
The gradient of the kernel of $S_\alpha(t)$ satisfies
\begin{equation} 
\lvert \nabla G_t(x-\alpha t e_1)\rvert \le C (\sqrt{t}+\lvert x-\alpha t e_1\rvert )^{-3}.
\end{equation}
The following lemma gives an $L_{\frac32,\infty}$-bound for the time integral of the right-hand side.
\begin{lemm}
\label{st-kernel-lemma}
For $\alpha > 0$ and $x \in \BR^2$ define
\begin{equation}
H_\alpha(x)=\int_0^\infty(\sqrt t+|x-\alpha t e_1|)^{-3}\dt.
\end{equation}
Then there exists a constant $C$ independent of $\alpha$ such that
\begin{equation}
\label{st-kernel-bounds}
\lVert H_\alpha\rVert_{L_{\frac32,\infty}(\BR^2)} \le C\alpha^{-\frac13}.
\end{equation}
\end{lemm}
\begin{proof}
Changing variables gives $H_\alpha(x)=\alpha H_1(\alpha x)$. For $x\ne 0$, set $r:=\lvert x\rvert$. Direct computation shows that
\begin{equation}
\label{oseen-kernel-pointwise}
H_1(x) \le \int_0^\infty \bigl(t+\lvert x-t e_1\rvert^2\bigr)^{-\frac32}\d t = \frac{2}{r[1+2(r-x_1)]} \le \frac{2}{\lvert x_1\rvert+x_2^2},
\end{equation}
where the last inequality follows from $\lvert x_1\rvert\le r$ and $x_2^2=(r-x_1)(r+x_1)\le 2r(r-x_1)$. For every $\lambda>0$, we have
\begin{equation}
\label{st-level-sets}
\bigl\lvert\{x\in\BR^2 \,\colon\, (\lvert x_1\rvert+x_2^2)^{-1}>\lambda\}\bigr\rvert =4\int_0^{\frac1{\sqrt\lambda}}(\lambda^{-1}-x_2^2)\d x_2 =\frac{8}{3}\lambda^{-\frac32}.
\end{equation}
Thus $H_1\in L_{\frac32,\infty}(\BR^2)$, and scaling yields
\begin{equation}
\lVert H_\alpha\rVert_{L_{\frac32,\infty}(\BR^2)} =\alpha^{-\frac13}\lVert H_1\rVert_{L_{\frac32,\infty}(\BR^2)}.
\end{equation}
The proof is complete.
\end{proof}

\subsection{Estimates for the nonlinear terms}
The following product estimate controls the nonlinear term in the stationary equation.
\begin{prop}
\label{prop-product}
Let $1 \le q \le \infty$. For every $f, g \in \dot B^2_{1, q} (\mathbb{R}^2)$ satisfying $\pd_1 f, \pd_1 g \in \dot B^0_{1, \infty} (\BR^2)$, there holds
\begin{equation}
\lVert fg\rVert_{\dot B^1_{1,q}(\BR^2)} \le C\Big(\lVert\pd_1 f\rVert_{\dot B^0_{1,\infty}(\BR^2)}\lVert\nabla^2g\rVert_{\dot B^0_{1,q}(\BR^2)} +\lVert\pd_1 g\rVert_{\dot B^0_{1,\infty}(\BR^2)}\lVert\nabla^2f\rVert_{\dot B^0_{1,q}(\BR^2)}\Big).
\end{equation}
\end{prop}

\begin{proof}
For $h\in\{f,g\}$, it follows from the Bernstein--Nikolskii inequality (see \cite{BCD}*{Lem.~2.1}) and \eqref{BNineq} that
\begin{equation}
\label{est-blockh}
\lVert\dot\Delta_k h\rVert_{L_1(\BR^2)} \le C2^{-2k}\lVert\dot\Delta_k\nabla^2 h\rVert_{L_1(\BR^2)}, \qquad \lVert\dot\Delta_k h\rVert_{L_\infty (\BR^2)} \le C2^{k}\lVert\pd_1 \dot\Delta_k h\rVert_{L_1 (\BR^2)}.
\end{equation}
In particular, we have 
\begin{equation}
\lVert \dot S_{k - 2} h \rVert_{L_\infty (\BR^2)} \le \sum_{\ell < k - 2} \lVert \dot\Delta_\ell h \rVert_{L_\infty (\BR^2)} \le C \lVert \pd_1 h \rVert_{\dot B^0_{1, \infty} (\BR^2)} \sum_{\ell < k - 2} 2^\ell = C 2^{k - 2} \lVert \pd_1 h \rVert_{\dot B^0_{1, \infty} (\BR^2)},
\end{equation}
where we have set $\dot S_k:=\sum_{\ell<k}\dot\Delta_\ell$. We use the following form of the homogeneous Bony decomposition (see \cite{BCD}*{Sec.~2.6.1}):
\begin{equation}
\label{bony}
fg=\dot T_f g+\dot T_g f+\dot R(f,g),
\end{equation}
where
\begin{equation}
\dot T_f g:=\sum_{k\in\BZ}(\dot S_{k-2} f)(\dot\Delta_k g),\qquad
\dot R(f,g):=\sum_{k\in\BZ}\sum_{\lvert k-\ell\rvert\le2}(\dot\Delta_k f)(\dot\Delta_\ell g).
\end{equation}
To justify the decomposition \eqref{bony}, it suffices to show that the series $\sum_{k,\ell\in\BZ}(\dot\Delta_k f)(\dot\Delta_\ell g)$ converges absolutely to $fg$ in $L_2(\BR^2)$. To this end, we infer from \eqref{est-blockh} and complex interpolation that 
\begin{equation}
\lVert\dot\Delta_k h\rVert_{L_4(\BR^2)} \le C 2^{\frac{k}{4}} \lVert \pd_1 h \rVert_{\dot B^0_{1,\infty} (\BR^2)}^{\frac34} \lVert \nabla^2 h \rVert_{\dot B^0_{1,q} (\BR^2)}^{\frac14} \longrightarrow 0 \qquad \text{as $k \to - \infty$},
\end{equation}
whereas the Bernstein--Nikolskii inequality (see \cite{BCD}*{Lem.~2.1}) yields
\begin{equation}
\lVert\dot\Delta_k h\rVert_{L_4(\BR^2)}\le C2^{\frac{3k}{2}} \lVert\dot\Delta_k h\rVert_{L_1(\BR^2)} \le C 2^{- \frac{k}{2}} \lVert \nabla^2 h \rVert_{\dot B^0_{1, q} (\BR^2)} \longrightarrow 0 \qquad \text{as $k \to \infty$}.
\end{equation}
Thus, $\sum_{k\in\BZ} \dot \Delta_k h$ converges absolutely in $L_4 (\BR^2)$. Since $h\in \dot B^2_{1, q} (\BR^2) \subset \CS'_h(\BR^2)$, we have $h = \sum_{k\in\BZ} \dot \Delta_k h$ in $L_4 (\BR^2)$. It follows from H\"older's inequality that the series $\sum_{k,\ell\in\BZ}(\dot\Delta_k f)(\dot\Delta_\ell g)$ converges absolutely to $fg$ in $L_2(\BR^2)$, which justifies the rearrangement in \eqref{bony}. \par
By the definitions of $\dot \Delta_j$ and $\dot S_k$, we have
\begin{alignat}4
\dot\Delta_j ((\dot S_{k-2}f)(\dot\Delta_k g) )&=0 &\qquad&\text{if $\lvert j-k\rvert>2$},\\
\dot\Delta_j ((\dot\Delta_k f)(\dot\Delta_\ell g) )&=0 &\qquad&\text{if $\lvert k-\ell\rvert\le2$ and $k<j-4$}.
\end{alignat}
Using the first relation, we obtain
\begin{align}
2^j \lVert \dot\Delta_j (\dot T_f g) \rVert_{L_1 (\BR^2)} & \le C 2^j \sum_{\lvert j - k \rvert \le 2} \lVert (\dot S_{k - 2} f)(\dot\Delta_k g) \rVert_{L_1 (\BR^2)} \\
& \le C 2^j \sum_{\lvert j - k \rvert \le 2} \lVert \dot S_{k - 2} f \rVert_{L_\infty (\BR^2)} \lVert \dot\Delta_k g \rVert_{L_1 (\BR^2)} \\
& \le C \lVert \pd_1 f \rVert_{\dot B^0_{1, \infty} (\BR^2)} \sum_{\lvert j - k \rvert \le 2} 2^{j - k} \lVert \dot\Delta_k \nabla^2 g \rVert_{L_1 (\BR^2)} \\
& \le C \lVert \pd_1 f \rVert_{\dot B^0_{1, \infty} (\BR^2)} \sum_{\lvert j - k \rvert \le 2} \lVert \dot\Delta_k \nabla^2 g \rVert_{L_1 (\BR^2)},
\end{align}
where we have used $2^{j - k} \le 4$ for $\lvert j - k \rvert \le 2$ to obtain the last inequality. The estimate for $\dot T_g f$ follows by interchanging $f$ and $g$. For the remainder, the second support relation gives
\begin{align}
2^j\lVert\dot\Delta_j\dot R(f,g)\rVert_{L_1(\BR^2)}
&\le C \lVert\pd_1 g\rVert_{\dot B^0_{1,\infty}(\BR^2)}\sum_{k\ge j-4}2^{j-k}\lVert\dot\Delta_k\nabla^2 f\rVert_{L_1(\BR^2)}.
\end{align}
Finally, by the change of index $m := k - j$, we have
\begin{align}
\bigg\lVert \bigg(\sum_{\lvert j - k \rvert \le 2} \lVert \dot\Delta_k \nabla^2 g \rVert_{L_1 (\BR^2)}\bigg)_{j \in \BZ} \bigg\rVert_{\ell_q(\BZ)}
& \le \sum_{m = - 2}^2 \Big\lVert \Big(\lVert \dot\Delta_{j + m} \nabla^2 g \rVert_{L_1 (\BR^2)}\Big)_{j \in \BZ} \Big\rVert_{\ell_q(\BZ)} \\
& = 5 \lVert \nabla^2 g \rVert_{\dot B^0_{1, q} (\BR^2)}, \\
\bigg\lVert \bigg(\sum_{k \ge j - 4} 2^{j - k} \lVert \dot\Delta_k \nabla^2 f \rVert_{L_1 (\BR^2)}\bigg)_{j \in \BZ} \bigg\rVert_{\ell_q(\BZ)}
& \le \sum_{m = - 4}^\infty 2^{- m} \bigg\lVert \Big(\lVert \dot\Delta_{j + m} \nabla^2 f \rVert_{L_1 (\BR^2)}\Big)_{j \in \BZ} \Big\rVert_{\ell_q(\BZ)} \\
& = 32 \lVert \nabla^2 f \rVert_{\dot B^0_{1, q} (\BR^2)}.
\end{align}
Recalling \eqref{bony}, we arrive at the desired estimate. The proof is complete.
\end{proof}

We also use O'Neil's product and convolution estimates in Lorentz spaces \cite{ON63}*{Thms.~3.4 and~2.6}.
\begin{prop}
\label{prop-product-lorentz}
Let $1<p,p_0,p_1<\infty$ and $1\le q,q_1,q_2\le\infty$ and suppose that
\begin{equation}
\frac1p=\frac1{p_0}+\frac1{p_1}, \qquad \frac1q\leq\frac1{q_1}+\frac1{q_2}.
\end{equation}
For every $f\in L_{p_0,q_1}(\BR^2)$ and $g\in L_{p_1,q_2}(\BR^2)$, there holds
\begin{equation}
\label{eq-product-lorentz}
\lVert fg \rVert_{L_{p,q}(\BR^2)} \le C \lVert f \rVert_{L_{p_0,q_1}(\BR^2)} \lVert g \rVert_{L_{p_1,q_2} (\BR^2)}.
\end{equation}
\end{prop}

\begin{prop}
\label{prop-convolution-lorentz}
Let $1<p,p_0,p_1<\infty$ and $1\le q,q_1,q_2\le\infty$ and suppose that
\begin{equation}
\frac1p=\frac1{p_0}+\frac1{p_1} - 1, \qquad \frac1q\leq\frac1{q_1}+\frac1{q_2}.
\end{equation}
For every $f\in L_{p_0,q_1}(\BR^2)$ and $g\in L_{p_1,q_2}(\BR^2)$, there holds
\begin{equation}
\lVert f * g \rVert_{L_{p,q}(\BR^2)} \le C \lVert f \rVert_{L_{p_0,q_1}(\BR^2)} \lVert g \rVert_{L_{p_1,q_2} (\BR^2)}.
\end{equation}
\end{prop}

\section{Proof of Theorem \ref{th-nonlinear}}
\label{sec-5}
In this section, we prove Theorem \ref{th-nonlinear}. Let $\alpha > 0$ and $1 \le q \le \infty$. Define $X_{\alpha, q}$ by
\begin{align}
X_{\alpha, q} & := \left\{u = (u_1, u_2) \in \CS'_h (\BR^2)^2 \,\colon\, 
\begin{aligned}
\alpha \pd_1 u, \alpha \nabla u_2 & \in \dot B^0_{1, q} (\BR^2)^2, & \quad \nabla^2 u & \in \dot B^0_{1, q} (\BR^2)^8, \\ 
\alpha^\frac{1}{3} \nabla u & \in \dot B^0_{\frac32, q} (\BR^2)^4, & \quad \alpha u_2 & \in \dot B^0_{2, q} (\BR^2), \\  
\alpha^\frac23 u & \in \dot B^0_{3, q} (\BR^2)^2, & \quad \dv u & = 0 \enskip \text{in $\BR^2$}
\end{aligned} \right\},
\end{align}
where the norm $\lVert \enskip\cdot\enskip \rVert_{X_{\alpha, q}}$ is defined by
\begin{align}
\lVert u \rVert_{X_{\alpha, q}} & := \alpha \Big(\lVert \pd_1 u \rVert_{\dot B^0_{1, q} (\BR^2)} + \lVert \nabla u_2 \rVert_{\dot B^0_{1, q} (\BR^2)} \Big) + \lVert \nabla^2 u \rVert_{\dot B^0_{1, q} (\BR^2)} \\
& \ \quad + \alpha^{\frac13} \lVert \nabla u \rVert_{\dot B^0_{\frac32, q} (\BR^2)} + \alpha \lVert u_2 \rVert_{\dot B^0_{2, q} (\BR^2)} + \alpha^\frac{2}{3} \lVert u \rVert_{\dot B^0_{3, q} (\BR^2)}.
\end{align}
Clearly, $(X_{\alpha,q}, \lVert \enskip \cdot \enskip \rVert_{X_{\alpha,q}})$ is a Banach space. The following lemma shows that the distributional and integral formulations of the equation are equivalent in $L_{3,\infty}(\BR^2)^2$.
\begin{lemm}
\label{lem-steady-representation}
Let $\alpha>0$ and $F \in L_{\frac32,\infty}(\BR^2)^{2\times2}$. The integral
\begin{equation}
T_\alpha F =\int_0^\infty S_\alpha(t)\BP\dv F \dt
\end{equation}
converges absolutely for almost every $x \in \BR^2$, belongs to $L_{3,\infty}(\BR^2)^2$, and satisfies
\begin{equation}
\lVert T_\alpha F \rVert_{L_{3,\infty}(\BR^2)} \le C\alpha^{-\frac13}\lVert F \rVert_{L_{\frac32,\infty} (\BR^2)}
\end{equation}
and $(-\Delta+\alpha\pd_1) T_\alpha F=\BP\dv F$ in the sense of distributions. Furthermore, for $1\le q\le\infty$ and $f\in\dot B^0_{1,q}(\BR^2)^2$, a vector field $u\in \BP L_{3,\infty}(\BR^2)$ solves \eqref{eq-NS-1}$_1$ in the sense of distributions, with $(u\cdot\nabla)u$ understood as $\dv(u\otimes u)$, if and only if
\begin{equation}
\label{steady-integral-form}
u=\alpha(-\Delta+\alpha\pd_1)^{-1}\BP f - \alpha T_\alpha(u\otimes u).
\end{equation}
Here $\alpha(-\Delta+\alpha\pd_1)^{-1}\BP f$ denotes the unique solution of \eqref{eq-linear} in $L_{3,\infty}(\BR^2)^2$ (see Theorem~\ref{theorem-linear}).
\end{lemm}				

\begin{proof}
For $t>0$, let $K(x,t)=(K^{(j)}_{k,\ell}(x,t))$ denote the integral kernel of $e^{t\Delta}\BP\dv$. Then
\begin{align}
(e^{t\Delta}\BP\dv F)_j(x) & =\sum_{k,\ell=1,2}\int_{\BR^2} K^{(j)}_{k,\ell}(x-y,t)F_{k,\ell}(y)\d y, \qquad j=1,2, \\
K^{(j)}_{k,\ell}(x,t) & := \delta_{j,\ell} \pd_k G_t(x) + \int_t^\infty \pd_j \pd_k \pd_\ell G_s (x) \d s.
\end{align}
The Gaussian estimates imply
\begin{equation}
\label{st-stokes-kernel}
\lvert K(x, t)\rvert\le C\bigg(\lvert\nabla G_t(x)\rvert+\int_t^\infty\lvert\nabla^3G_s(x)\rvert\ds\bigg)\le C(\sqrt t+\lvert x\rvert)^{-3}.
\end{equation}
Therefore Lemma~\ref{st-kernel-lemma} and Proposition~\ref{prop-convolution-lorentz} yield
\begin{equation}
\label{est-TFa}
\lVert T_\alpha F\rVert_{L_{3,\infty}(\BR^2)} \le C \lVert H_\alpha * \lvert F\rvert\rVert_{L_{3,\infty}(\BR^2)} \le C \alpha^{- \frac13} \lVert F \rVert_{L_{\frac32, \infty} (\BR^2)},
\end{equation}
where $H_\alpha$ is as in Lemma \ref{st-kernel-lemma}. \par 
For $0<\varepsilon<T$, we have
\begin{equation}
(-\Delta+\alpha\pd_1)\int_\varepsilon^T S_\alpha(t)\BP\dv F\dt=S_\alpha(\varepsilon)\BP\dv F-S_\alpha(T)\BP\dv F.
\end{equation}
The first term on the right converges to $\BP\dv F$ in $\CS' (\BR^2)$ as $\varepsilon\to0$. For the second term, estimate \eqref{st-stokes-kernel} and Proposition \ref{prop-convolution-lorentz} yield
\begin{equation}
\lVert S_\alpha(T)\BP\dv F\rVert_{L_{3,\infty}(\BR^2)}\le CT^{-\frac56}\lVert F\rVert_{L_{\frac32,\infty}(\BR^2)}\longrightarrow0\qquad\text{as $T\to\infty$}.
\end{equation}
Passing to the limits gives $(-\Delta+\alpha\pd_1)T_\alpha F=\BP\dv F$. \par 
Using estimate \eqref{est-TFa} and Proposition~\ref{prop-product-lorentz}, we obtain
\begin{equation}
\label{steady-weak-bilinear}
\alpha^{\frac23}\lVert\alpha T_\alpha(a\otimes b)\rVert_{L_{3,\infty}(\BR^2)}\le C\Big(\alpha^{\frac23}\lVert a\rVert_{L_{3,\infty}(\BR^2)}\Big)\Big(\alpha^{\frac23}\lVert b\rVert_{L_{3,\infty}(\BR^2)}\Big)
\end{equation}
for all $a,b\in L_{3,\infty}(\BR^2)^2$. If $u$ is a solution of \eqref{eq-NS-1}$_1$ in the sense of distributions, then $u\otimes u\in L_{\frac32,\infty}(\BR^2)^{2\times2}$, and the identity $(-\Delta+\alpha\pd_1)T_\alpha F=\BP\dv F$ gives
\begin{equation}
(-\Delta+\alpha\pd_1)\Big[u-\alpha(-\Delta+\alpha\pd_1)^{-1}\BP f+\alpha T_\alpha(u\otimes u)\Big]=0.
\end{equation}
Since $\lvert\xi\rvert^2+i\alpha\xi_1\ne0$ for $\xi\ne0$, the Fourier transform shows that the expression in brackets is a polynomial. The only polynomial in $L_{3,\infty}(\BR^2)^2$ is zero, which proves equality \eqref{steady-integral-form}. Conversely, applying $(-\Delta+\alpha\pd_1)$ to \eqref{steady-integral-form} gives \eqref{eq-NS-1}$_1$ in the sense of distributions. The proof is now complete.
\end{proof}		

We construct the solution by successive approximation. Set $\delta=\alpha\lVert f\rVert_{\dot B^0_{1,q}}$. Theorem~\ref{theorem-linear}, Proposition \ref{prop-product}, and Lemma~\ref{lem-steady-representation} give constants $C_0,C_1>0$ such that
\begin{equation}
\lVert \alpha (-\Delta+\alpha\pd_1)^{-1}\BP f \rVert_{X_{\alpha,q}}\le C_0\delta, \qquad \lVert \alpha T_\alpha(a\otimes b) \rVert_{X_{\alpha,q}} \le C_1\lVert a\rVert_{X_{\alpha,q}}\lVert b\rVert_{X_{\alpha,q}}, \qquad a,b\in X_{\alpha,q},
\end{equation}
where $T_\alpha$ is the operator defined in Lemma~\ref{lem-steady-representation}. Define
\begin{equation}
\label{eq-contraction}
u^{(0)}:=\alpha (-\Delta+\alpha\pd_1)^{-1}\BP f,\qquad
u^{(n+1)}:=\alpha (-\Delta+\alpha\pd_1)^{-1}\BP f - \alpha T_\alpha(u^{(n)} \otimes u^{(n)}),\qquad n\ge0.
\end{equation}
Put $R=2C_0\delta$ and choose $c_0>0$ so that $2C_1R\le1 \slash 2$ whenever $\delta\le c_0$. Induction gives
\begin{equation}
\sup_{n\ge0}\lVert u^{(n)}\rVert_{X_{\alpha,q}}\le R,
\end{equation}
since $C_0\delta+C_1R^2\le R$. For $n\ge1$, we also have
\begin{equation}
\lVert u^{(n+1)}-u^{(n)}\rVert_{X_{\alpha,q}} \le\frac12 \lVert u^{(n)}-u^{(n-1)}\rVert_{X_{\alpha,q}}.
\end{equation}
Thus $u^{(n)}$ converges in $X_{\alpha,q}$ to a limit $u$ satisfying $u=\alpha (-\Delta+\alpha\pd_1)^{-1}\BP f- \alpha T_\alpha(u \otimes u)$. We infer from \eqref{directional-weak-L3} and the definition of the norm in $X_{\alpha,q}$ that
\begin{equation*}
\alpha^{\frac23}\lVert u \rVert_{L_{3,q}(\BR^2)} \le C\lVert u \rVert_{X_{\alpha,q}}.
\end{equation*}
Combining this inequality with $\lVert u \rVert_{X_{\alpha,q}}\le R =2C_0\alpha\lVert f \rVert_{\dot B^0_{1,q}(\BR^2)}$, we obtain \eqref{est-steady}. \par 
Next, we prove uniqueness in the larger class stated in the theorem. Let $v \in \BP L_{3,\infty}(\BR^2)$ be another solution with the same force $f$. Subtracting \eqref{steady-integral-form} for $u$ from the corresponding identity for $v$ and using \eqref{steady-weak-bilinear}, we obtain
\begin{equation}
\label{v-u}
\begin{split}
\lVert v-u \rVert_{L_{3,\infty}(\BR^2)} & = \alpha \lVert T_\alpha ((v - u) \otimes v + u \otimes (v - u)) \rVert_{L_{3,\infty}(\BR^2)} \\
& \le C_2 \alpha^{\frac23} \Big(\lVert v \rVert_{L_{3,\infty}(\BR^2)} + \lVert u \rVert_{L_{3,\infty}(\BR^2)}\Big) \lVert v-u \rVert_{L_{3,\infty}(\BR^2)}.
\end{split}
\end{equation}
Choose $\varepsilon > 0$ so that $2 C_2 \varepsilon \le 1 \slash 2$. Applying \eqref{directional-weak-L3} with $q=\infty$ and using the embedding $\dot B^0_{1,q}(\BR^2)\hookrightarrow\dot B^0_{1,\infty}(\BR^2)$, we obtain
\begin{equation}
\alpha^{\frac23} \lVert u \rVert_{L_{3, \infty} (\BR^2)} \le C_3 \Big(\lVert \nabla^2 u \rVert_{\dot B^0_{1, q} (\BR^2)} + \alpha \lVert \pd_1 u \rVert_{\dot B^0_{1, q} (\BR^2)} \Big) \le C_3 \lVert u \rVert_{X_{\alpha, q}} \le C_3 R \le 2 C_0 C_3 c_0.
\end{equation}
We may further decrease $c_0$ so that $\alpha^{\frac23} \lVert u \rVert_{L_{3,\infty}(\BR^2)} \le \varepsilon$. If $v$ satisfies $\alpha^{\frac23} \lVert v \rVert_{L_{3,\infty}(\BR^2)} \le \varepsilon$, it follows from \eqref{v-u} that $\lVert v - u \rVert_{L_{3, \infty} (\BR^2)} \le (1 \slash 2) \lVert v - u \rVert_{L_{3, \infty} (\BR^2)}$. Hence $v=u$. \par
We now prove the energy equality for $1\le q\le2$. The embedding $\dot B^0_{1,q}(\BR^2)\hookrightarrow\dot H^{-1}_2(\BR^2)$ gives $f\in\dot H^{-1}_2(\BR^2)^2$. Together with the bound for $\nabla^2u$, it also gives $\nabla u\in L_2(\BR^2)^4$. Applying the same pressure construction to $f-\dv(u\otimes u)\in\dot B^0_{1,q}(\BR^2)^2$ and using \eqref{pressure}, we may take $\mathsf p\in\dot B^1_{1,q}(\BR^2)\hookrightarrow L_2(\BR^2)$. Let $\chi_R(x)=\chi(x\slash R)$, where $\chi\in C_c^\infty(\BR^2)$ equals one on $B_1$ and vanishes on $\BR^2\setminus B_2$. Here we write
\begin{equation}
B_R := \{x \in \BR^2 \,\colon \, \lvert x \rvert < R\}, \qquad R > 0,
\end{equation}
and $A_R=B_{2R}\setminus B_R$. Then
\begin{equation}
\operatorname{supp}\nabla\chi_R\subset\overline{A_R},\qquad \lVert\nabla\chi_R\rVert_{L_\infty (\BR^2) } \le CR^{-1}, \qquad \lVert\nabla\chi_R\rVert_{L_6(\BR^2)} = R^{-\frac23}\lVert\nabla\chi\rVert_{L_6(\BR^2)}.
\end{equation}
Since $u\in H^1_{2, \mathrm{loc}}(\BR^2)^2$ and $u\otimes u\in L_{2, \mathrm{loc}}(\BR^2)^{2\times2}$, a density argument shows that $\chi_Ru$ is an admissible test function for the momentum equation \eqref{eq-NS-original}$_1$. Testing equation \eqref{eq-NS-original}$_1$ with $\chi_Ru$, integrating by parts, and using $\dv u=0$, we obtain
\begin{equation}	
\label{cutoff-identity}
\begin{aligned}
\int_{\BR^2} \chi_R|\nabla u|^2\d x & = \alpha\langle f,\chi_Ru\rangle_{\dot H^{- 1}_2 (\BR^2) , \dot H^1_2 (\BR^2)} -\sum_{i,j = 1, 2} \int_{\BR^2}(\pd_i u_j)u_j\pd_i\chi_R\d x\\
&\quad +\frac\alpha2\int_{\BR^2}\lvert u \rvert^2u\cdot\nabla\chi_R\d x +\frac\alpha2\int_{\BR^2}\lvert u \rvert^2\pd_1\chi_R\d x +\int_{\BR^2}\sp\,u\cdot\nabla\chi_R\d x.
\end{aligned}		
\end{equation}
The second and last terms on the right-hand side satisfy
\begin{equation}
\begin{aligned}
&\bigg\lvert \sum_{i,j = 1, 2} \int_{\BR^2} (\pd_i u_j)u_j\pd_i\chi_R\d x\bigg\rvert + \bigg\lvert \int_{\BR^2} \sp\,u\cdot\nabla\chi_R\d x \bigg\rvert \\
& \qquad\le CR^{-\frac23}\lVert u\rVert_{L_3(\BR^2)} \Big(\lVert\nabla u\rVert_{L_2(A_R)} + \lVert\sp \rVert_{L_2(A_R)}\Big) \longrightarrow0
\end{aligned}
\end{equation}		
as $R \to \infty$. In addition, it follows from H\"older's inequality and $\lvert A_R \rvert =3\pi R^2$ that
\begin{align}
\bigg\lvert \frac\alpha2 \int_{\BR^2} \lvert u \rvert^2u\cdot\nabla\chi_R\d x\bigg\rvert &\le C\alpha R^{-1}\lVert u\rVert_{L_3 (\BR^2)}^3\longrightarrow0,\\
\bigg\lvert \frac\alpha2\int_{\BR^2} \lvert u \rvert^2 \pd_1\chi_R\d x\bigg\rvert &\le C\alpha R^{-1} \lvert A_R \rvert^{\frac13}\lVert u\rVert_{L_3 (\BR^2)}^2 \le C\alpha R^{-\frac13}\lVert u\rVert_{L_3 (\BR^2)}^2\longrightarrow0
\end{align}
as $R \to \infty$. Here $\alpha>0$ is fixed and $C$ is independent of $R$. Moreover, $\chi_Ru\to u$ in $\dot H^1_2(\BR^2)^2$ by the dominated convergence theorem and H\"older's inequality. Passing to the limit in \eqref{cutoff-identity} yields
\begin{equation}
\label{gradient-energy}
\lVert\nabla u\rVert_{L_2 (\BR^2)}^2= \alpha\langle f,u\rangle_{\dot H^{-1}_2(\BR^2),\dot H^1_2(\BR^2)}.
\end{equation}
Expanding the square of the symmetric gradient implies
\begin{equation}
2\lVert\mathbb D(u)\rVert_{L_2 (\BR^2)}^2 = \lVert\nabla u\rVert_{L_2 (\BR^2)}^2 + \sum_{i,j = 1,2} \int_{\BR^2} \pd_i u_j\pd_j u_i\d x.
\end{equation}
Since $\nabla u\in L_2(\BR^2)^4$ and $\dv u=0$, we infer from Plancherel's theorem that
\begin{equation}
\sum_{i,j = 1, 2} \int_{\BR^2} \pd_i u_j \pd_j u_i \d x = \lVert \dv u \rVert_{L_2 (\BR^2)}^2 = 0.
\end{equation}
Thus \eqref{gradient-energy} yields \eqref{energy}.
\par 
For $q=1$, we have
\begin{equation}
\dot B^2_{1,1} (\BR^2) \hookrightarrow C_v (\BR^2) := \{g \in C (\BR^2) \,\colon\, \lvert g (x) \rvert \to 0 \enskip \text{as} \, \lvert x \rvert \to \infty \};
\end{equation}
see, e.g., \cite{OS16}*{Prop.~2.3}. It follows that $u$ satisfies \eqref{eq-NS-1}$_2$. Since $u\in C_v(\BR^2)^2$, it is bounded and uniformly continuous on $\BR^2$. To show that the pairing $\langle f,u\rangle_{\dot H^{-1}_2(\BR^2),\dot H^1_2(\BR^2)}$ coincides with $\int_{\BR^2} f\cdot u\d x$, fix $R>0$. Then $\chi_Ru$ is compactly supported and belongs to $H^1_2(\BR^2)^2\cap C(\BR^2)^2$. Let $\zeta\in C_c^\infty(B_1)$ be a nonnegative function satisfying $\int_{\BR^2}\zeta(x)\d x=1$. Set $\zeta_\varepsilon(x):=\varepsilon^{-2}\zeta(x\slash\varepsilon)$ and $u_{R, \varepsilon}:=\zeta_\varepsilon*(\chi_Ru)$ for $\varepsilon>0$. We have $u_{R, \varepsilon}\in C_c^\infty(\BR^2)^2$ and $\lVert u_{R, \varepsilon}-\chi_Ru\rVert_{H^1_2(\BR^2)}\to0$ as $\varepsilon\downarrow0$ for every $R > 0$. In addition, we have
\begin{equation}
\lVert u_{R, \varepsilon}-\chi_Ru\rVert_{L_\infty(\BR^2)}
\le \sup_{\substack{x\in\BR^2\\ \lvert y\rvert\le\varepsilon}}\lvert (\chi_Ru)(x-y)-(\chi_Ru)(x)\rvert\longrightarrow0
\end{equation}
as $\varepsilon\downarrow0$, since $\chi_Ru$ is uniformly continuous. For each $\varepsilon>0$, we have
\begin{equation}
\label{fure}
\langle f,u_{R, \varepsilon}\rangle_{\dot H^{-1}_2(\BR^2),\dot H^1_2(\BR^2)}
=\int_{\BR^2} f\cdot u_{R, \varepsilon}\d x.
\end{equation}
For the left-hand side, we have
\begin{align}
\Big\lvert \langle f, u_{R, \varepsilon} \rangle_{\dot H^{-1}_2 (\BR^2),\dot H^1_2 (\BR^2)} - \langle f,\chi_Ru\rangle_{\dot H^{-1}_2 (\BR^2), \dot H^1_2 (\BR^2)} \Big\rvert & = \Big\lvert \langle f, u_{R, \varepsilon} - \chi_Ru\rangle_{\dot H^{-1}_2 (\BR^2), \dot H^1_2 (\BR^2)} \Big\rvert \\
& \le \lVert f \rVert_{\dot H^{-1}_2 (\BR^2)} \lVert \nabla(u_{R, \varepsilon} - \chi_Ru) \rVert_{L_2 (\BR^2)}
\longrightarrow 0
\end{align}
as $\varepsilon \downarrow 0$. For the right-hand side,
\begin{align}
\bigg\lvert \int_{\BR^2} f\cdot u_{R, \varepsilon}\d x - \int_{\BR^2} \chi_R f\cdot u\d x \bigg\rvert & = \bigg\lvert \int_{\BR^2} f\cdot (u_{R, \varepsilon} - \chi_Ru)\d x \bigg\rvert \\
& \le \int_{\BR^2} \lvert f \rvert \lvert u_{R, \varepsilon} - \chi_Ru \rvert\d x \\
& \le \lVert f \rVert_{L_1 (\BR^2)} \lVert u_{R, \varepsilon} - \chi_Ru \rVert_{L_\infty (\BR^2)} \longrightarrow 0
\end{align}
as $\varepsilon \downarrow 0$. Consequently, taking the limit of $\varepsilon \downarrow 0$ in both sides of \eqref{fure} shows that
\begin{equation}
\langle f,\chi_Ru\rangle_{\dot H^{-1}_2(\BR^2),\dot H^1_2(\BR^2)}
=\int_{\BR^2}\chi_R f\cdot u\d x.
\end{equation}
Letting $R\to\infty$, we use $\chi_Ru\to u$ in $\dot H^1_2(\BR^2)^2$ on the left-hand side and the dominated convergence theorem on the right-hand side to obtain $\langle f,u\rangle_{\dot H^{-1}_2(\BR^2),\dot H^1_2(\BR^2)}=\int_{\BR^2} f\cdot u\d x$. The proof of Theorem \ref{th-nonlinear} is complete.

\section{Proof of Corollary \ref{th-decay}}
\label{sec-wakeproof}
Throughout this section, we assume that $f$ satisfies the hypotheses of Theorem~\ref{th-nonlinear} with $q=1$. Constants may depend on $\alpha$ and may change from one occurrence to the next.
\subsection*{Step 1: Square integrability in (1)}
First, assume the moment condition \eqref{force-moments}. Since $f \in \dot B^0_{1,1}(\BR^2)^2$, the series $\sum_{j \in \BZ} \dot \Delta_j f$ converges to $f$ in $L_1(\BR^2)^2$. Since the Fourier transforms of the dyadic blocks $\dot\Delta_j f$ are supported away from the origin, it follows from \cite{BCD}*{p.~76} that
\begin{equation}
\wh f(0) = \sum_{j\in\mathbb Z} \wh{\dot\Delta_j f}(0) = 0.
\end{equation}
Let $R$ be as in \eqref{comp-f} and let $\eta_R$ be a smooth function that vanishes in a neighborhood of $\overline{B_R}$ and equals one on $\BR^2 \setminus B_{2R}$. By \eqref{force-moments}, $g\in L_1(\BR^2)^2$. Since $\nabla F=f-g$ on $\BR^2\setminus\overline{B_R}$, we see from \cite{DL54}*{Cor.~2.1} that $F\in W^1_{1,\mathrm{loc}}(\BR^2\setminus\overline{B_R})$. Extend $\eta_R F$ and $F\nabla\eta_R$ by zero to $\BR^2$ and set
\begin{equation}
\label{def-G}
G := f-\nabla(\eta_R F)-g = (1-\eta_R)(f-g)-F\nabla\eta_R, \qquad h := G+g.
\end{equation}
Since $\nabla\eta_R$ has compact support in $\BR^2 \setminus \overline{B_R}$, we have $G \in L_1(\BR^2)^2$ with support in $\overline{B_{2R}}$. Thus we obtain
\begin{equation}
\label{est-h}
\begin{split}
& \int_{\BR^2} (1+\lvert x_1\rvert^{\frac14}+\lvert x_2\rvert^{\frac12}) \lvert h(x)\rvert \d x \\
&\quad \le \int_{\BR^2} (1+\lvert x_1\rvert^{\frac14}+\lvert x_2\rvert^{\frac12} ) \lvert g(x)\rvert \d x +\int_{\overline{B_{2R}}} (1+\lvert x_1\rvert^{\frac14}+\lvert x_2\rvert^{\frac12} ) \lvert G(x)\rvert \d x \\
&\quad\le \int_{\BR^2} (1+\lvert x_1\rvert^{\frac14}+\lvert x_2\rvert^{\frac12}) \lvert g(x)\rvert \d x + (1+(2R)^{\frac14}+(2R)^{\frac12} ) \lVert G\rVert_{L_1(\BR^2)}
<\infty.
\end{split}
\end{equation}
Since $f - h = \nabla (\eta_R F)$, we see that
\begin{equation}
P(\xi)\wh h(\xi)=P(\xi)\wh f(\xi), \qquad P(\xi):=\mathrm{Id}-\lvert\xi\rvert^{-2}\xi\otimes\xi, \qquad \xi\ne0.
\end{equation}
Write $\xi=\rho\,\omega$, where $\rho=\lvert\xi\rvert$ and $\omega\in\BS:=\{\omega\in\BR^2\,\colon\,\lvert\omega\rvert=1\}$. Since $f,h\in L_1(\BR^2)^2$, their Fourier transforms are continuous. Using $P(\rho\,\omega)=P(\omega)$ and letting $\rho\downarrow0$, we obtain
\begin{equation}
P(\omega) \wh h (0) = P(\omega) \wh f (0) = 0.
\end{equation}
The choices $\omega=e_1$ and $\omega=e_2$ give $\wh h(0)=0$. \par
Define the Oseen tensor $\mathcal E_\alpha$ by $\mathcal E_\alpha := \mathcal F^{-1}[\Phi_\alpha (\xi) P(\xi)]$. Since $\lvert\Phi_\alpha(\xi)\rvert^{-2} \ge \xi_2^4 + \alpha^2\xi_1^2$, we have
\begin{equation}
\{\xi \in \BR^2 : \lvert\Phi_\alpha(\xi)\rvert > \lambda\} \subset \{\xi \in \BR^2 : \lvert\xi_1\rvert < (\alpha\lambda)^{-1}, \, \lvert\xi_2\rvert < \lambda^{-\frac12}\}, \qquad \lambda > 0.
\end{equation}	
Since the set on the right-hand side has measure $4\alpha^{-1}\lambda^{-\frac32}$ and the operator norm of $P(\xi)$ is uniformly bounded, we obtain $\lVert \Phi_\alpha P \rVert_{L_{\frac32,\infty}(\BR^2)} \le C\alpha^{-\frac23}$. Combining this estimate with real interpolation of the $L_1$--$L_\infty$ and $L_2$--$L_2$ bounds for the inverse Fourier transform yields
\begin{equation}
\label{est-E-alpha}
\lVert\mathcal E_\alpha\rVert_{L_{3,\infty}(\BR^2)} \le C\lVert\Phi_\alpha P\rVert_{L_{\frac32,\infty}(\BR^2)} \le C\alpha^{-\frac23}.
\end{equation}
Let $u_L \in L_3(\BR^2)^2$ be the linear solution of the linear Oseen equation \eqref{eq-linear} and let $\sp_L$ be a pressure associated with $u_L$ for the force $\alpha f$. Since $f-h=\nabla(\eta_R F)$, we have
\begin{equation}
\left\{\begin{aligned}
-\Delta u_L + \alpha\pd_1 u_L + \nabla (\sp_L - \alpha \eta_R F) & = \alpha h & \quad & \text{in $\BR^2$}, \\
\dv u_L & = 0 & \quad & \text{in $\BR^2$}.
\end{aligned}\right.
\end{equation}		
The Fourier transforms of $u_L$ and $\mathcal E_\alpha*(\alpha h)$ agree on $\BR^2\setminus\{0\}$, and thus $u_L-\mathcal E_\alpha*(\alpha h)$ is a polynomial. Both velocity fields belong to $L_{3,\infty}(\BR^2)^2$. For $u_L$, this follows from the embedding $L_3 (\BR^2) \hookrightarrow L_{3,\infty} (\BR^2)$. For the convolution, it follows from \eqref{est-E-alpha}, Young's inequality, and $h\in L_1(\BR^2)^2$. Hence $u_L-\mathcal E_\alpha*(\alpha h) = 0$ since polynomials in $L_{3, \infty} (\BR^2)$ have to vanish. It follows from \cite{H16}*{(4.2)--(4.4)}\footnote{In Hishida's notation \cite{H16}, we have $\mathcal E_\alpha(x) :=E_0^{\alpha\slash2}(-x)$.} that
\begin{equation}
\mathcal E_\alpha(x)
= \int_0^\infty \bigg( G_t(x-\alpha t e_1)\mathrm{Id} + \int_t^\infty \nabla^2 G_s(x-\alpha t e_1) \d s \bigg) \d t, \qquad x \ne 0,
\end{equation}
where $G_t$ is the heat kernel. Set $K_\alpha := \nabla\mathcal E_\alpha$. It follows from \eqref{st-kernel-bounds}, \eqref{oseen-kernel-pointwise}, and \eqref{st-stokes-kernel} that
\begin{equation}
\label{decay-gradient-kernel}
\lvert K_\alpha(x)\rvert \le CH_\alpha(x)\le C\lvert x\rvert^{-1}, \qquad \lVert K_\alpha\rVert_{L_{\frac32,\infty}(\BR^2)}\le C\alpha^{-\frac13}.
\end{equation}
Since $\wh h(0)=0$, we can write
\begin{equation}
\wh h(\xi) = \wh h(\xi)-\wh h(0) = \int_{\BR^2}(e^{-iy\cdot\xi}-1)h(y)\,\d y.
\end{equation}
To bound $\Phi_\alpha (\xi) P (\xi) (\alpha \wh h (\xi))$ in $L_2 (\BR^2)$, we first estimate the $L_2$-norm of $\Phi_\alpha(\xi)(e^{-iy\cdot\xi}-1)$
for each fixed $y$. Direct calculation gives
\begin{alignat}4
\int_\BR \frac{\mathrm{d}\xi_1}{\xi_2^4+\alpha^2\xi_1^2} &= \frac{\pi}{\alpha\lvert\xi_2\rvert^2}, &\qquad \xi_2&\ne0 , \\
\int_\BR \frac{\mathrm{d}\xi_2}{\xi_2^4+\alpha^2\xi_1^2} &= \frac{\pi}{\sqrt2} \cdot \frac1{(\alpha\lvert\xi_1\rvert)^{\frac32}}, &\qquad \xi_1&\ne0.
\end{alignat}
Since $\lvert\Phi_\alpha(\xi)\rvert^{-2} \ge \xi_2^4 + \alpha^2\xi_1^2$ and
\begin{equation}
e^{-iy\cdot\xi}-1 = e^{- i y_2 \xi_2} (e^{- i y_1 \xi_1} - 1) + (e^{- i y_2 \xi_2} - 1),
\end{equation}
the substitutions $t_j=y_j\xi_j$ for $j=1,2$ give
\begin{align}
\lVert\Phi_\alpha(\xi)e^{- i y_2 \xi_2} (e^{- i y_1 \xi_1} - 1) \rVert_{L_2(\BR^2)}^2 & \le \int_{\BR} \lvert e^{- i y_1 \xi_1} - 1 \rvert^2 \bigg(\int_{\BR} \frac{\mathrm{d}\xi_2}{\xi_2^4+\alpha^2\xi_1^2} \bigg) \d \xi_1 \\
& = \frac{\pi \alpha^{- \frac32}}{\sqrt2} \lvert y_1 \rvert^{\frac12} \int_{\BR} \frac{\lvert e^{- i t_1} - 1 \rvert^2}{\lvert t_1 \rvert^{\frac32}} \d t_1 \\
& = 4 \pi^{\frac32} \alpha^{- \frac32} \lvert y_1 \rvert^{\frac12}
\end{align}
and 
\begin{align}
\lVert\Phi_\alpha(\xi) (e^{- i y_2 \xi_2} - 1) \rVert_{L_2(\BR^2)}^2 & \le \int_{\BR} \lvert e^{- i y_2 \xi_2} - 1 \rvert^2 \bigg(\int_{\BR} \frac{\mathrm{d}\xi_1}{\xi_2^4+\alpha^2\xi_1^2} \bigg) \d \xi_2 \\
& = \pi \alpha^{- 1} \lvert y_2 \rvert \int_{\BR} \frac{\lvert e^{- it_2} - 1 \rvert^2}{\lvert t_2 \rvert^2} \d t_2 \\
& = 2 \pi^2 \alpha^{- 1} \lvert y_2 \rvert.
\end{align}
Set $(\beta_1,\beta_2)=(3 \slash 2,2)$. We have $\lvert e^{- it_j} - 1 \rvert^2 = 2 (1 - \cos t_j)$ and
\begin{equation}
t_j^{- \beta_j} = \frac{1}{\Gamma (\beta_j)} \int_0^\infty s^{\beta_j - 1} e^{- s t_j} \d s, \qquad t_j > 0, \quad j = 1,2,
\end{equation}
where $\Gamma$ denotes the gamma function. Then Tonelli's theorem gives
\begin{align}
\int_{\BR} \frac{\lvert e^{- i t_j} - 1 \rvert^2}{\lvert t_j \rvert^{\beta_j}} \d t_j & = \frac{4}{\Gamma (\beta_j)} \int_0^\infty s^{\beta_j - 1} \bigg(\int_0^\infty e^{- s t_j} (1 - \cos t_j) \d t_j \bigg) \d s = \frac{4}{\Gamma (\beta_j)} \int_0^\infty \frac{s^{\beta_j - 2}}{1 + s^2} \d s,
\end{align}
where we have used
\begin{equation}
\int_0^\infty e^{- s t_j} (1 - \cos t_j) \d t_j = \frac{1}{s} - \RE \frac{1}{s - i} = \frac{1}{s(1 + s^2)}.
\end{equation}
Hence it follows that
\begin{align}
\int_{\BR} \frac{\lvert e^{- i t_1} - 1 \rvert^2}{\lvert t_1 \rvert^{\frac32}} \d t_1 & = \frac{4}{\Gamma (\frac32)} \int_0^\infty \frac{s^{-\frac12}}{1 + s^2} \d s = \frac{8}{\Gamma (\frac32)} \int_0^\infty \frac{\mathrm{d}r}{1 + r^4} = 4 \sqrt{2 \pi}, \\
\int_{\BR} \frac{\lvert e^{- i t_2} - 1 \rvert^2}{\lvert t_2 \rvert^2} \d t_2 & = \frac{4}{\Gamma (2)} \int_0^\infty \frac{\mathrm{d} s}{1 + s^2} = 2 \pi.
\end{align}
Combining these estimates gives
\begin{equation}
\alpha \lVert\Phi_\alpha(\xi)(e^{-iy\cdot\xi}-1) \rVert_{L_2(\BR^2)} \le C\Big(\alpha^{\frac14}\lvert y_1\rvert^{\frac14}+\alpha^{\frac12}\lvert y_2\rvert^{\frac12}\Big).
\end{equation}
Note that this estimate is true even when $y_1 = 0$ or $y_2 = 0$.
By Minkowski's integral inequality, we obtain
\begin{align}
\lVert \wh{u_L} \rVert_{L_2 (\BR^2)} & = \bigg\lVert \int_{\BR^2} \alpha \Phi_\alpha (\xi) (e^{- i y \cdot \xi} - 1) P (\xi) h (y) \d y \bigg\rVert_{L_2 (\BR^2)} \\
& \le \int_{\BR^2} \alpha \lVert \Phi_\alpha(\xi)(e^{-iy\cdot\xi}-1) \rVert_{L_2 (\BR^2)} \lvert h(y)\rvert \d y \\
& \le C \int_{\BR^2} \Big(\alpha^{\frac14}\lvert y_1\rvert^{\frac14}+\alpha^{\frac12}\lvert y_2\rvert^{\frac12}\Big) \lvert h(y)\rvert \d y < \infty,
\end{align}
where the last inequality follows from \eqref{est-h}. Thus Plancherel's theorem yields $u_L \in L_2(\BR^2)^2$. \par
By \eqref{decay-gradient-kernel} and Propositions \ref{prop-product-lorentz} and \ref{prop-convolution-lorentz}, we infer from \eqref{eq-contraction} that
\begin{equation}
\lVert u^{(n+1)}\rVert_{L_2(\BR^2)} \le \lVert u_L\rVert_{L_2(\BR^2)} + \frac12 \lVert u^{(n)}\rVert_{L_2(\BR^2)}
\end{equation}
provided that $c_0$ is sufficiently small. Since $u^{(0)}=u_L\in L_2(\BR^2)^2$, induction implies
\begin{equation}
\sup_{n \ge 0}\lVert u^{(n)}\rVert_{L_2(\BR^2)} \le 2\lVert u_L\rVert_{L_2(\BR^2)}.
\end{equation}
As shown in Section~\ref{sec-5}, we have $u^{(n)} \to u$ in $X_{\alpha,1}$ and hence in $\CS'(\BR^2)^2$. By the uniform $L_2$-bound and weak compactness, a subsequence converges weakly in $L_2(\BR^2)^2$. Its weak limit is $u$ by distributional convergence, and thus $u \in L_2(\BR^2)^2$. \par 

\subsection*{Step 2: First expansions in (1) and (3)}
Set $r:=\lvert x\rvert$. In (1), we retain $h=G+g$ from \eqref{def-G}. In (3), we may take $F=0$ and $g=h=f$ in \eqref{comp-f}. In parts (1) and (3), we have $h\in L_1(\BR^2)^2$, $\wh h(0)=0$, and $u_L=\alpha\mathcal E_\alpha*h$. For the first expansion in (3), we use no moment condition on $f$ and do not assume that $u\in L_2(\BR^2)^2$. \par
We use equations (4.8), (4.19), (4.20), (4.29), and (4.30) in \cite{H16} and the scaling relation $\mathcal E_\alpha(x)=\mathcal E_\beta((\alpha\slash\beta)x)$ for $\beta>0$ to write
\begin{equation}
\label{exp-Ealpha}
\mathcal E_\alpha(x)=\frac{1}{4\pi}\log_+\bigg(\frac{1}{\lvert x\rvert}\bigg)\mathrm{Id}+R_\alpha(x), \qquad R_\alpha\in L_\infty(\BR^2)^{2\times2},
\end{equation}
where $\lvert\nabla R_\alpha(x)\rvert\le C\lvert x\rvert^{-1}$ for $\lvert x\rvert>1$. Since $u_L$ and $R_\alpha*h$ are continuous, the logarithmic potential of $h$ has a continuous representative.
Note that, by \eqref{decay-gradient-kernel} and \cite{H16}*{eq.~(4.30)}, we have 
\begin{equation}
\label{regularity-K}
K_\alpha\in L_{\frac32}(B_1)^8 \qquad \text{and} \qquad K_\alpha\in L_2(\BR^2\setminus B_1)^8.
\end{equation}
 By \eqref{steady-integral-form}, for almost every $x\in\BR^2$ we have
\begin{equation}
\label{integral-formula-u}
u(x) = u_L(x) - \alpha T_\alpha (u \otimes u)(x) = u_L(x) - \alpha \int_{\BR^2} K_\alpha (x - y) (u \otimes u) (y) \d y.
\end{equation}
Since $u\in L_3(\BR^2)^2\cap L_\infty(\BR^2)^2$, we have $\lvert u\rvert^2\in L_2(\BR^2)\cap L_3(\BR^2)$. Thus, by \eqref{regularity-K}, the convolution $K_\alpha*(u\otimes u)$ is continuous on $\BR^2$. Since $u$ and $u_L$ are also continuous, \eqref{integral-formula-u} holds for every $x\in\BR^2$. \par
We first estimate $u-\mathcal U_h$ in terms of the $L_1$-norm of $h$ in the exterior of $B_{r\slash2}$.
For $\rho\ge4$, set
\begin{equation}
\begin{split}
m_\rho&:=\int_{\lvert y\rvert>\frac{\rho}{2}}\lvert h(y)\rvert\d y,\qquad
\mathcal U_{h,\rho}(x):=\alpha\int_{\lvert y\rvert>\frac{\rho}{2}}\mathcal E_\alpha(x-y)h(y)\d y,\\
\delta_\rho&:=\sup_{\lvert x\rvert\ge\frac{3\rho}{4}}
\lvert u_L(x)-\mathcal U_{h,\rho}(x)\rvert.
\end{split}
\end{equation}
By definition, we have
\begin{equation}
\mathcal U_{h,\rho}(x) =u_L(x)-\alpha\int_{\lvert y\rvert\le\rho\slash2} \mathcal E_\alpha(x-y)h(y)\d y
\end{equation}
for every $x\in\BR^2\setminus Z$ and every $\rho\ge4$, where $Z$ is a set of measure zero independent of $\rho$. Indeed, for every $x\in\BR^2\setminus Z$, the integral defining $(\mathcal E_\alpha*h)(x)$ converges absolutely and $u_L(x)=\alpha(\mathcal E_\alpha*h)(x)$. Hence we may split the integral into the regions $\lvert y\rvert\le\rho\slash2$ and $\lvert y\rvert>\rho\slash2$ for any $\rho\ge4$. Since $\lvert x-y\rvert\ge\lvert x\rvert-\rho\slash2>0$ whenever $\lvert y\rvert\le\rho\slash2<\lvert x\rvert$, the dominated convergence theorem and the continuity of $u_L$ imply that the right-hand side is jointly continuous in $(x,\rho)$ for $\lvert x\rvert>\rho\slash2$ by the standard argument. Henceforth, we use the continuous representative of $\mathcal U_{h,\rho}$ for $\lvert x\rvert>\rho\slash2$, in particular in the definition of $\delta_\rho$. Thus $\mathcal U_{h,\lvert x\rvert}(x)$ is a continuous representative of $\mathcal U_h(x)$ for $\lvert x\rvert\ge4$. By \cite{H16}*{eq.~(4.29)}, we have $\lvert\mathcal E_\alpha(x)\rvert\le C\lvert x\rvert^{-\frac12}$ for $\lvert x\rvert\ge1$. Since $\wh h(0)=0$, we have
\begin{align} 
u_L(x)-\mathcal U_{h,\rho}(x) = \alpha\int_{\lvert y\rvert\le\frac{\rho}{2}}\Big(\mathcal E_\alpha(x-y)-\mathcal E_\alpha(x)\Big)h(y)\d y -\alpha\mathcal E_\alpha(x) \int_{\lvert y\rvert>\frac{\rho}{2}}h(y)\d y.
\end{align}
For $\lvert x\rvert\ge3\rho\slash4$, $\lvert y\rvert\le\rho\slash2$, and $0\le t\le1$, we have $\lvert x-ty\rvert\ge\rho\slash4$. Hence \eqref{decay-gradient-kernel} gives
\begin{equation}
\lvert\mathcal E_\alpha(x-y)-\mathcal E_\alpha(x)\rvert \le\lvert y\rvert\int_0^1\lvert K_\alpha(x-ty)\rvert\d t \le C\frac{\lvert y\rvert}{\rho}.
\end{equation}
On the other hand, we have
\begin{equation}
\lvert\mathcal E_\alpha(x-y)-\mathcal E_\alpha(x)\rvert \le\lvert\mathcal E_\alpha(x-y)\rvert+\lvert\mathcal E_\alpha(x)\rvert \le C\rho^{-\frac12}.
\end{equation}
Combining these two estimates, we obtain
\begin{equation}
\label{est-delta-rho}
\delta_\rho\le C\int_{\lvert y\rvert\le\frac{\rho}{2}}\min\bigg\{\rho^{-\frac12},\frac{\lvert y\rvert}{\rho}\bigg\}\lvert h(y)\rvert\d y+C\rho^{-\frac12}m_\rho=o(\rho^{-\frac12})
\end{equation}
by the dominated convergence theorem. In addition, $\mathcal E_\alpha\in L_4(\BR^2)^{2\times2}\cap L_6(\BR^2)^{2\times2}$ by \eqref{est-E-alpha} and \eqref{exp-Ealpha}. Thus Young's inequality and \eqref{regularity-K} give
\begin{equation}
\label{est-K-U-rho}
\big\lVert\lvert K_\alpha\rvert*\lvert \mathcal U_{h,\rho}\rvert^2\big\rVert_{L_\infty(\BR^2)}
\le C\Big(\lVert \mathcal U_{h,\rho} \rVert_{L_4(\BR^2)}^2+\lVert \mathcal U_{h,\rho} \rVert_{L_6(\BR^2)}^2\Big)\le C m_\rho^2.
\end{equation}
Set $v:=u-u_L$ and $\psi_\rho(x):=\psi(x\slash\rho)$, where $0\le\psi\le1$ is smooth, vanishes on $B_{3\slash4}$, and equals one in the exterior of $B_1$. Define
\begin{equation}
J_\rho(z):=\min\{1,\lvert z\rvert\slash\rho\}\lvert K_\alpha(z)\rvert
\qquad\text{for $z\ne0$}, \qquad J_\rho(0):=0.
\end{equation}
By \eqref{integral-formula-u} and the bound
$\lvert\psi_\rho(x)-\psi_\rho(y)\rvert\le C\min\{1,\lvert x-y\rvert\slash\rho\}$, we have
\begin{equation}
\lvert\psi_\rho v\rvert
\le\alpha\lvert K_\alpha\rvert*(\psi_\rho\lvert u\rvert^2)
+C J_\rho*\lvert u\rvert^2.
\end{equation}
It follows from \eqref{decay-gradient-kernel} that
\begin{equation}
J_\rho(z)\le\frac{\lvert z\rvert}{\rho}
\lvert K_\alpha(z)\rvert\le\frac{C}{\rho}, \qquad
\lVert J_\rho\rVert_{L_{\frac32,\infty}(\BR^2)}
\le\lVert K_\alpha\rVert_{L_{\frac32,\infty}(\BR^2)}
\le C_\alpha.
\end{equation}
Thus, by interpolation, we have
\begin{equation}
\lVert J_\rho\rVert_{L_3(\BR^2)}
\le C\lVert J_\rho\rVert_{L_{\frac32,\infty}(\BR^2)}^{\frac12}
\lVert J_\rho\rVert_{L_\infty(\BR^2)}^{\frac12}
\le C_\alpha\rho^{-\frac12}.
\end{equation}	
For each $L>0$, applying H\"older's inequality, we obtain
\begin{equation}
\begin{split}
\lVert J_\rho*\lvert u\rvert^2 \rVert_{L_\infty(\BR^2)} & \le\sup_{x\in\BR^2}\bigg( \int_{B_L}J_\rho(x-y)\lvert u(y)\rvert^2\d y +\int_{\BR^2\setminus B_L}J_\rho(x-y)\lvert u(y)\rvert^2\d y \bigg) \\
& \le\lVert J_\rho\rVert_{L_\infty(\BR^2)} \lVert u\rVert_{L_2(B_L)}^2 +\lVert J_\rho\rVert_{L_3(\BR^2)} \lVert u\rVert_{L_3(\BR^2\setminus B_L)}^2 \\
& \le C_\alpha\rho^{-1}\lVert u\rVert_{L_2(B_L)}^2 + C_\alpha\rho^{-\frac12} \lVert u\rVert_{L_3(\BR^2\setminus B_L)}^2.
\end{split}
\end{equation}
Multiplying both sides by $\rho^{\frac12}$ and letting
first $\rho\to\infty$ and then $L\to\infty$, we deduce
from $u\in L_3(\BR^2)^2$ that
\begin{equation}
\label{est-J-rho}
\big\lVert J_\rho*\lvert u\rvert^2\big\rVert_{L_\infty(\BR^2)}
=o(\rho^{-\frac12})\qquad\text{as $\rho\to\infty$}.
\end{equation}
\par 
We further set
\begin{equation}
V_\rho:=\lVert\psi_\rho v\rVert_{L_\infty(\BR^2)}, \qquad
I_\rho:=\big\lVert\lvert K_\alpha\rvert*
(\psi_\rho\lvert u\rvert^2)\big\rVert_{L_\infty(\BR^2)}.
\end{equation}
On $\supp\psi_\rho$, we have
$\lvert u\rvert\le\lvert v\rvert+\delta_\rho
+\lvert\mathcal U_{h,\rho}\rvert$.
Multiplying this inequality by $\lvert u\rvert$ and using
$2\lvert\mathcal U_{h,\rho}\rvert\lvert u\rvert
\le\lvert\mathcal U_{h,\rho}\rvert^2+\lvert u\rvert^2$,
we obtain
\begin{equation}
\lvert u\rvert^2\le2(\lvert v\rvert+\delta_\rho)
\lvert u\rvert+\lvert\mathcal U_{h,\rho}\rvert^2.
\end{equation}
Since $\supp\psi_\rho\subset\BR^2\setminus B_{3\rho\slash4}$, H\"older's inequality in Lorentz spaces and \eqref{est-K-U-rho} yield
\begin{equation}
\label{est-psi-u}
\begin{split}
I_\rho
& \le2(V_\rho+\delta_\rho)
\sup_{x\in\BR^2}\int_{\BR^2\setminus B_{3\rho\slash4}}
\lvert K_\alpha(x-y)\rvert\lvert u(y)\rvert\d y
+C_\alpha m_\rho^2 \\
& \le C_\alpha(V_\rho+\delta_\rho)
\lVert u\rVert_{L_{3,1}(\BR^2\setminus B_{3\rho\slash4})}
+C_\alpha m_\rho^2,
\end{split}	
\end{equation}
where we have used \eqref{decay-gradient-kernel}.
Since $u\in L_{3,1}(\BR^2)^2$ by \eqref{est-steady},
we may take $\rho$ so large that
\begin{equation}
\alpha C_\alpha
\lVert u\rVert_{L_{3,1}(\BR^2\setminus B_{3\rho\slash4})}
\le\frac12
\end{equation}
is fulfilled. Consequently, we have
\begin{equation}
\label{est-psi-v}
\begin{split}
V_\rho
& \le\alpha I_\rho
+C\big\lVert J_\rho*\lvert u\rvert^2\big\rVert_{L_\infty(\BR^2)} \\
& \le\frac12(V_\rho+\delta_\rho)+C_\alpha m_\rho^2
+C\big\lVert J_\rho*\lvert u\rvert^2\big\rVert_{L_\infty(\BR^2)}.
\end{split}		
\end{equation}
Absorbing $V_\rho\slash2$ into the left-hand side and using $\delta_\rho=o(\rho^{-\frac12})$ and \eqref{est-J-rho}, we deduce that
\begin{equation}
V_\rho\le C_\alpha m_\rho^2+o(\rho^{-\frac12}).
\end{equation}
\par 
Taking $\rho=r=\lvert x\rvert$ and noting that
$\psi_r(x)=1$ and $\mathcal U_{h,r}(x)=\mathcal U_h(x)$,
we deduce from the continuity of $v$ that
\begin{equation}
\begin{split}
\lvert u(x)-\mathcal U_h(x)\rvert \le\lvert v(x)\rvert +\lvert u_L(x)-\mathcal U_h(x)\rvert  \le V_r+\delta_r \le C_\alpha m_r^2+o(r^{-\frac12}).
\end{split}
\end{equation}
This proves the first assertion of (3) with $h=f$.
Under \eqref{force-moments}, it follows from
\eqref{est-h} that
\begin{equation}
r^{\frac14}m_r
\le2^{\frac14}\int_{\lvert y\rvert>\frac r2}
\lvert y\rvert^{\frac14}\lvert h(y)\rvert\d y
\longrightarrow0\qquad\text{as $r\to\infty$}.
\end{equation}
Thus $m_r^2=o(r^{-\frac12})$. Moreover, since
$\supp G\subset\overline{B_{2R}}$ in \eqref{def-G},
we have $\mathcal U_h(x)=\mathcal U_g(x)$ for $r>4R$.
Substituting $m_r^2=o(r^{-\frac12})$ and $\mathcal U_h(x)=\mathcal U_g(x)$ into the estimate for $\lvert u(x)-\mathcal U_h(x)\rvert$ implies the first expansion in (1). \par

\subsection*{Step 3: Expansion under the first moment condition}
We now prove \eqref{wake-improved-decay} under \eqref{force-moments} and \eqref{force-moments-2}. The second assertion of (3) follows from \eqref{wake-improved-decay} with $g=h=f$, since $f\in L_1(\BR^2)^2$ and $\int_{\BR^2}\lvert y\rvert\lvert f(y)\rvert\d y<\infty$ imply \eqref{force-moments} with $g=f$. Since $h=G+g$ and $G \in L_1(\BR^2)^2$ is compactly supported in $\ov{B_{2R}}$, we infer from \eqref{force-moments-2} that
\begin{equation}
\int_{\BR^2} \lvert y\rvert\lvert h(y)\rvert \d y \le \int_{\BR^2} \lvert y\rvert\lvert G (y)\rvert \d y + \int_{\BR^2} \lvert y\rvert\lvert g (y)\rvert \d y \le 2 R \lVert G \rVert_{L_1 (\BR^2)} + \int_{\BR^2} \lvert y\rvert\lvert g (y)\rvert \d y < \infty.
\end{equation}
Then
\begin{equation}
\rho m_\rho\le2\int_{\lvert y\rvert>\frac{\rho}{2}}
\lvert y\rvert\lvert h (y)\rvert\d y\longrightarrow0
\qquad\text{as $\rho\to\infty$},	
\end{equation}
and it follows from \eqref{est-delta-rho} that
\begin{equation}
\delta_\rho\le\frac{C_\alpha}{\rho}
\int_{\BR^2}\lvert y\rvert\lvert h (y)\rvert\d y
+C_\alpha\rho^{-\frac12}m_\rho=O(\rho^{-1}).
\end{equation}
Under \eqref{force-moments}, weak compactness gives $u\in L_2(\BR^2)^2$ since the iterates $u^{(n)}$ are uniformly bounded in $L_2(\BR^2)^2$ and converge to $u$ in $\CS'(\BR^2)^2$. Hence we see that
\begin{equation}
\big\lVert J_\rho*\lvert u\rvert^2\big\rVert_{L_\infty(\BR^2)}
\le\lVert J_\rho\rVert_{L_\infty(\BR^2)}
\lVert u\rVert_{L_2(\BR^2)}^2
=O(\rho^{-1}).
\end{equation}
Substituting these estimates into \eqref{est-psi-v},
we obtain $V_\rho=O(\rho^{-1})$. Returning to
\eqref{est-psi-u}, we thus have
\begin{equation}
I_\rho\le C_\alpha\rho^{-1}
\lVert u\rVert_{L_{3,1}(\BR^2\setminus B_{3\rho\slash4})}
+C_\alpha m_\rho^2=o(\rho^{-1}).
\end{equation}
The estimate $I_\rho=o(\rho^{-1})$ follows from $\rho m_\rho\to0$ and the absolute continuity of the $L_{3,1}$-norm of $u$. By \eqref{regularity-K}, the convolution defining
$I_\rho$ is continuous, since $\psi_\rho\lvert u\rvert^2\in L_2(\BR^2)\cap L_3(\BR^2)$. Taking $\rho=r\slash2$, we have $\psi_{r\slash2}(y)=1$ whenever $\lvert x-y\rvert<r\slash2$, since $\lvert y\rvert\ge r-\lvert x-y\rvert>r\slash2$. Consequently, we have
\begin{equation}
\int_{\lvert x-y\rvert<\frac r2}
\lvert K_\alpha(x-y)\rvert\lvert u(y)\rvert^2\d y
\le I_{r\slash2}=o(r^{-1}).
\end{equation}
\par
We next estimate $\nabla K_\alpha$ to expand $R_\alpha*h$ and the contribution of $\lvert x-y\rvert\ge r\slash2$ to $T_\alpha(u\otimes u)(x)$. To identify the terms of order $r^{-1}$, set $D_t:=\sqrt t+\lvert x-\alpha t e_1\rvert$. For $r \ge 1$, we have
\begin{equation}
D_t^2 \ge t + \lvert x - \alpha t e_1 \rvert^2 =(r -\alpha t)^2+t(1+2\alpha (r - x_1)).
\end{equation}
For $\alpha t \le r \slash 2$, it follows from $r - \alpha t \ge r \slash 2$ and $r - x_1 \le 2 r$ that
\begin{equation}
D_t^2 \ge (r - \alpha t)^2 \ge \frac{r^2}{4} \ge \frac{1}{12} r (1 + r - x_1).
\end{equation}
For $\alpha t > r \slash 2$, we infer from $t > r \slash (2 \alpha)$ that
\begin{align}
D_t^2 & \ge t (1 + 2 \alpha (r - x_1)) \\
& > \frac{r}{2 \alpha} (1 + 2 \alpha (r - x_1)) \\
& = \frac{r}{2 \alpha} + r (r - x_1) \\
& \ge \min \bigg\{\frac{1}{12}, \, \frac{1}{2 \alpha} \bigg\} r (1 + r - x_1).
\end{align}
Thus, by taking $c_\alpha := \min \{1 \slash 12, 1 \slash (2\alpha)\}$, we deduce that
\begin{equation}
D_t^2 \ge c_\alpha r (1+ r - x_1).
\end{equation}
Applying the Gaussian estimates in \eqref{st-stokes-kernel} with one more derivative and using \eqref{oseen-kernel-pointwise} by scaling, we obtain
\begin{equation}
\label{gradient-K}
\lvert\nabla K_\alpha(x)\rvert\le C\int_0^\infty D_t^{-4}\d t\le\frac{C_\alpha H_\alpha(x)}{\sqrt{r (1+ r - x_1)}}\le\frac{C_\alpha}{[r (1+ r - x_1)]^{\frac32}}.
\end{equation}
In particular, for each fixed $y\in\BR^2$ and $r\ge2(1+\lvert y\rvert)$, the fundamental theorem of calculus implies
\begin{equation}
\label{xK}
\begin{split}
r \sup_{0\le t\le1} \lvert K_\alpha(x-ty)-K_\alpha(x)\rvert & = r \sup_{0\le t\le1} \bigg\lvert \int_0^t (y \cdot \nabla) K_\alpha (x - \theta y) \d \theta \bigg\rvert \\
& \le C_\alpha r \lvert y \rvert \int_0^1 \lvert x - \theta y \rvert^{- \frac32} \d \theta \\
& \le 2^{\frac32} C_\alpha r^{- \frac12} \lvert y \rvert,
\end{split}
\end{equation}
since we have $\lvert x - \theta y \rvert \ge r - \lvert y \rvert \ge r \slash 2$ for all $0 \le \theta  \le 1$. Set 
\begin{equation}
M^h:=\int_{\BR^2}y\otimes h(y)\d y \qquad \text{and} \qquad M^u:=\int_{\BR^2}(u\otimes u)(y)\d y
\end{equation}
so that $M=M^h+M^u$. For $A=(A_{jk})\in\BR^{2\times2}$, we write \begin{equation} K_\alpha(x)A:=\sum_{j,k=1}^2 A_{jk}(\pd_j\mathcal E_\alpha)(x)e_k. \end{equation} Then it holds
\begin{equation}
\label{def-KM}
\int_{\BR^2} [(y \cdot \nabla) \mathcal{E}_\alpha (x)] h (y) \d y = K_\alpha (x) M^h.
\end{equation}
Since $\wh h (0) = 0$, we have $\int_{\BR^2} h (y) \d y = 0$, and hence we obtain
\begin{equation}
(R_\alpha * h) (x) = \int_{\BR^2} (R_\alpha(x-y) - R_\alpha(x) ) \, h(y)\d y .
\end{equation}
For $r>2$ and $\lvert y\rvert \le r\slash2$, we have $\lvert x-ty\rvert \ge r\slash2 > 1$ for $0 \le t \le 1$. It follows from the fundamental theorem of calculus that
\begin{equation}
\lvert R_\alpha (x-y) - R_\alpha(x)\rvert \le \lvert y\rvert \int_0^1 \lvert \nabla R_\alpha (x-ty) \rvert \d t \le \frac{2C}{r}\lvert y\rvert.
\end{equation}
For $\lvert y\rvert > r\slash2$, we use $\lvert R_\alpha(x-y)-R_\alpha(x)\rvert \le 2\lVert R_\alpha\rVert_{L_\infty(\BR^2)}$ and $1 \le 2\lvert y\rvert\slash r$.
The bounds for $R_\alpha(x-y)-R_\alpha(x)$ above give
\begin{equation}
\label{xR-bound}
r \lvert R_\alpha(x-y)-R_\alpha(x)+(y\cdot\nabla)\mathcal E_\alpha(x)\rvert\le C_\alpha\lvert y\rvert.
\end{equation}
Here, the left-hand side tends to zero for each fixed $y$ by the fundamental theorem of calculus and \eqref{xK}, since
\begin{align}
r \lvert R_\alpha(x-y)-R_\alpha(x)+(y\cdot\nabla)\mathcal E_\alpha(x)\rvert & = r \bigg\lvert \int_0^1 (y \cdot \nabla) (\mathcal{E}_\alpha (x - t y) - \mathcal{E}_\alpha (x)) \d t \bigg\rvert \\
& \le r \lvert y \rvert \sup_{0\le t\le1} \lvert K_\alpha (x - t y) - K_\alpha (x) \rvert \longrightarrow 0
\end{align}
as $r\to\infty$. Here we used $R_\alpha(x-ty)=\mathcal E_\alpha(x-ty)$ for $0\le t\le1$ and sufficiently large $r$. By \eqref{def-KM}, we have
\begin{equation}
r \lvert (R_\alpha *h) (x) + K_\alpha (x) M^h \rvert \le \int_{\BR^2} r \lvert R_\alpha(x-y)-R_\alpha(x)+(y\cdot\nabla)\mathcal E_\alpha(x) \rvert \lvert h (y) \rvert \d y.
\end{equation}
Since $\lvert y\rvert\lvert h(y)\rvert\in L_1(\BR^2)$, we see from \eqref{xR-bound} and the dominated convergence theorem that
\begin{equation}
r [(R_\alpha *h) (x) + K_\alpha (x) M^h] \longrightarrow 0 \qquad \text{as $r \to \infty$}.
\end{equation}
Namely, we have
\begin{equation}
\label{exp-Rh}
(R_\alpha*h)(x) = -K_\alpha(x)M^h+o(r^{-1}) \qquad \text{as $r \to \infty$}.
\end{equation}
On $\lvert x-y\rvert\ge r\slash2$, \eqref{decay-gradient-kernel} gives $r\lvert K_\alpha(x-y)-K_\alpha(x)\rvert\le C_\alpha$.
For each fixed $y$, \eqref{xK} implies that $r\lvert K_\alpha(x-y)-K_\alpha(x)\rvert\to0$ as $r\to\infty$, uniformly in $x/r$.
Moreover, $r\lvert K_\alpha(x)\rvert\int_{\lvert x-y\rvert<r/2}\lvert u(y)\rvert^2\d y\le C_\alpha\int_{\lvert y\rvert>r/2}\lvert u(y)\rvert^2\d y=o(1)$. Since $u\in L_2(\BR^2)^2$, the dominated convergence theorem therefore yields
\begin{equation}
\label{exp-far-K}
\int_{\lvert x-y\rvert\ge\frac{r}{2}}K_\alpha(x-y)(u\otimes u)(y)\d y=K_\alpha(x)M^u+o(r^{-1}) \qquad \text{as $r \to \infty$}.
\end{equation}
Using \eqref{exp-far-K} and the bound $I_{r\slash2}=o(r^{-1})$ for the part of $T_\alpha(u\otimes u)(x)$ with $\lvert x-y\rvert<r\slash2$, we obtain
\begin{equation}
T_\alpha(u\otimes u)(x)=K_\alpha(x)M^u+o(r^{-1}).
\end{equation} 
For $\lvert x\rvert>2R+1$, the logarithmic potentials of $h$ and $g$ coincide since $h-g=G$ is supported in $\overline{B_{2R}}$ and $\log_+(1/\lvert\enskip\cdot\enskip\rvert)$ vanishes in the exterior of  $B_1$. Thus, by \eqref{exp-Ealpha}, \eqref{exp-Rh}, and
\eqref{integral-formula-u} with $u_L=\alpha\mathcal E_\alpha*h$, we have
\begin{equation}
u(x)=\frac{\alpha}{4\pi}\int_{\BR^2}
\log_+\bigg(\frac{1}{\lvert x-y\rvert}\bigg) g (y)\d y
-\alpha K_\alpha(x)M+o(r^{-1}).
\end{equation}
By integration by parts, replacing $\eta_R$ by $\wt\eta_R$ changes $M_{jk}$ by $\delta_{jk}\int_{\BR^2}(\wt\eta_R-\eta_R)F\d y$. Thus $M_{21}$, $M_{11}-M_{22}$, and $M_{12}+M_{21}$ are independent of the cut-off function. \par
We next evaluate $K_\alpha(x)M$. Set $N(x):=-(2\pi)^{-1}\log r$. Since the pressure associated with the Oseen tensor $\mathcal E_\alpha$ is $-\nabla N$, we have
\begin{equation}
\alpha\pd_1\mathcal E_\alpha=\nabla^2N+\Delta\mathcal E_\alpha,\qquad \alpha\pd_1 (\operatorname{tr}\mathcal E_\alpha) =\Delta (\operatorname{tr}\mathcal E_\alpha) \qquad\text{for $x\ne0$},
\end{equation}
where the second identity follows by taking the trace of the first equation and using $\Delta N=0$ for $x\ne0$. Using the symmetry of $\mathcal E_\alpha$ and the divergence-free condition on its columns, we obtain
\begin{equation}
\label{K-M}
K_\alpha(x)M=(\pd_1\mathcal E_\alpha)(x)
\begin{pmatrix} M_{11}-M_{22} \\ M_{12}+M_{21} \end{pmatrix}
+M_{21}\begin{pmatrix} \pd_2 (\operatorname{tr}\mathcal E_\alpha) \\ -\pd_1 (\operatorname{tr}\mathcal E_\alpha) \end{pmatrix}.
\end{equation}
Taking the trace in the heat kernel representation, using $\int_t^\infty\Delta G_\tau\d\tau=-G_t$ and setting $z=(\alpha t-r)\slash(2\sqrt t)$, we obtain
\begin{equation}
\operatorname{tr}\mathcal E_\alpha (x) =\int_0^\infty G_t(x-\alpha t e_1)\d t
=\frac{e^{-\frac{\alpha}{2} (r - x_1)}}{2\pi}\int_\BR\frac{e^{-z^2}}{\sqrt{z^2+\alpha r}}\d z 
=: \frac{e^{-\frac{\alpha}{2} (r - x_1)}}{2\pi} I_\alpha (r).
\end{equation}
Then we obtain
\begin{equation}
\begin{split}
0\le \frac{\sqrt{\pi}}{\sqrt{\alpha r}}-I_\alpha(r) =\int_\BR e^{-z^2}\bigg(\frac{1}{\sqrt{\alpha r}}-\frac{1}{\sqrt{z^2+\alpha r}}\bigg)\d z \le \frac{1}{2(\alpha r)^{\frac32}}\int_\BR z^2 e^{-z^2}\d z =\frac{\sqrt{\pi}}{4(\alpha r)^{\frac32}},
\end{split}
\end{equation}
where we have applied the mean value theorem to obtain the second inequality. For $r\ge1$, the derivative of the integrand defining $I_\alpha(r)$ with respect to $r$ is bounded in absolute value by $e^{-z^2}\slash(2\sqrt{\alpha})$. Thus differentiation under the integral sign gives
\begin{equation}
\lvert I_\alpha'(r)\rvert
=\frac{\alpha}{2}\int_\BR\frac{e^{-z^2}}{(z^2+\alpha r)^{\frac32}}\d z
\le \frac{\alpha}{2 (\alpha r)^{\frac32}} \int_{\BR} e^{- z^2} \d z
= \frac{\sqrt{\pi}}{2 \sqrt{\alpha}} r^{- \frac32}.
\end{equation}
Since $\pd_2 (r - x_1) =\pd_2 r=x_2\slash r$ and $\lvert x_2\rvert\le r$, it follows that
\begin{equation}
\label{exp-2ee}
-\alpha\pd_2 (\operatorname{tr}\mathcal E_\alpha) e_1 =\frac{\alpha x_2}{2\pi r}e^{-\frac{\alpha}{2}(r - x_1)}
\bigg(\frac{\alpha}{2}I_\alpha(r)-I_\alpha'(r)\bigg)e_1 =\mathcal W_\alpha(x)+O \Big(r^{-\frac32}e^{-\frac{\alpha}{2}(r - x_1)} \Big).
\end{equation}
Substituting $\alpha\pd_1\mathcal E_\alpha=\nabla^2 N+\Delta\mathcal E_\alpha$ and $\alpha\pd_1 (\operatorname{tr}\mathcal E_\alpha) =\Delta (\operatorname{tr}\mathcal E_\alpha)$ into the expression \eqref{K-M} for $K_\alpha(x)M$, we obtain
\begin{equation}
\begin{split}
-\alpha K_\alpha(x)M
&=-\Big(\nabla^2 N(x)+\Delta\mathcal E_\alpha(x)\Big)
\begin{pmatrix} M_{11}-M_{22} \\ M_{12}+M_{21} \end{pmatrix} -\alpha M_{21}\pd_2 (\operatorname{tr}\mathcal E_\alpha) (x)e_1 +M_{21}\Delta (\operatorname{tr}\mathcal E_\alpha) (x)e_2.
\end{split}
\end{equation}
Since $K_\alpha=\nabla\mathcal E_\alpha$, the estimate for $\nabla K_\alpha$ gives
\begin{equation}
\lvert\Delta\mathcal E_\alpha(x)\rvert+\lvert\Delta(\operatorname{tr}\mathcal E_\alpha)(x)\rvert \le C\lvert\nabla K_\alpha(x)\rvert \le\frac{C_\alpha}{[r(1+r - x_1)]^{\frac32}}.
\end{equation}
Combining these estimates with the expansion \eqref{exp-2ee} and noting that
\begin{equation}
-\nabla^2 N(x)=\frac{1}{2\pi r^2}\bigg(\mathrm{Id}-\frac{2x\otimes x}{r^2}\bigg), \qquad e^{-\frac{\alpha}{2}(r - x_1)}\le C_\alpha(1+r - x_1)^{-\frac32},
\end{equation}
we conclude that
\begin{equation}
\label{expansion-KM}
-\alpha K_\alpha(x)M=M_{21}\mathcal W_\alpha(x)+\frac{1}{2\pi r^2}\bigg(\mathrm{Id}-\frac{2x\otimes x}{r^2}\bigg) \begin{pmatrix} M_{11}-M_{22} \\ M_{12}+M_{21} \end{pmatrix} +O\Big([r(1+r - x_1)]^{-\frac32}\Big).
\end{equation}
Since $r-x_1\ge0$, the $r^{-2}$-term and the remainder in \eqref{expansion-KM} are both $o(r^{-1})$ uniformly in direction. Substituting \eqref{expansion-KM} into the expansion of $u(x)$ yields \eqref{wake-improved-decay} and completes the proofs of (1) and (3).

\subsection*{Step 4: Proof of (2)}
Suppose that $f=\nabla F$ in $\BR^2\setminus\overline{B_R}$. We may take $g\equiv0$ on $\BR^2$ in \eqref{comp-f}. Then $h=G$ by \eqref{def-G}, so $h$ has compact support. Part (1) gives $u\in L_2(\BR^2)^2$. It follows from \eqref{oseen-kernel-pointwise} and \eqref{decay-gradient-kernel} that
\begin{equation}
\label{decay-gradient-kernel-2}
\lvert K_\alpha(x)\rvert \le \frac{C}{r [1+2\alpha(r -x_1)]} \le \frac{C}{\lvert x_1 \rvert+\alpha x_2^2}.
\end{equation}
Set $r:=\lvert x\rvert$, $s:=r-x_1$, and
\begin{equation}
W(x):=1+\lvert x_1\rvert+x_2^2+(x_1^{(-)})^2,\qquad x_1^{(-)}:=\max\{0,-x_1\}.
\end{equation}
We have
\begin{equation}
\label{decay-weight-comparison}
\frac{W(x)}{2}\le (1+r)(1+s)\le 4W(x),\qquad x\in\BR^2.
\end{equation}
Indeed, if $x_1\ge0$ and $r>0$, then $0\le s\le r$ and
\begin{equation}
\frac{x_2^2}{2}\le rs=\frac{r x_2^2}{r+x_1}\le x_2^2.
\end{equation}
Since $x_1\le r\le x_1+\lvert x_2\rvert$ and $2\lvert x_2\rvert\le1+x_2^2$, we obtain
\begin{equation}
1+x_1+\frac{x_2^2}{2}\le 1+r+s+rs\le 2+2x_1+2x_2^2.
\end{equation}
If $x_1<0$, then $r\le s\le 2r$ and $W(x)=1+\lvert x_1\rvert+r^2$. Hence
\begin{equation}
W(x)\le 1+r+s+rs\le 1+3r+2r^2\le 4W(x).
\end{equation}
This proves \eqref{decay-weight-comparison} for $x\ne0$. The case $x=0$ is immediate since $W(0)=1$ and $r=s=0$. We also have
\begin{equation}
\label{decay-weight-sum}
W(x)\le 2[W(x-y)+W(y)],\qquad x,y\in\BR^2.
\end{equation}
Indeed, we see that
\begin{align}
(x_1^{(-)})^2 & \le [(x_1-y_1)^{(-)}+y_1^{(-)} ]^2 \le 2 [((x_1-y_1)^{(-)})^2+(y_1^{(-)})^2 ], \\
x_2^2 &= [(x_2-y_2)+y_2 ]^2 \le 2 [(x_2-y_2)^2+y_2^2 ].
\end{align}
By the definition of $W$, we obtain
\begin{align}
W(x) &\le 1+\lvert x_1-y_1\rvert+\lvert y_1\rvert + 2 [((x_1-y_1)^{(-)})^2+(y_1^{(-)})^2 +(x_2-y_2)^2+y_2^2 ]\\
&\le 2 [1+\lvert x_1-y_1\rvert + ((x_1-y_1)^{(-)})^2+(x_2-y_2)^2 ] +2 [1+\lvert y_1\rvert+(y_1^{(-)})^2+y_2^2]\\
&=2[W(x-y)+W(y)],
\end{align}
which proves \eqref{decay-weight-sum}. \par 
By \eqref{decay-gradient-kernel-2} and \eqref{decay-weight-comparison}, there is a constant $C_\alpha$ depending only on $\alpha$ such that
\begin{equation}
\label{decay-weight-kernel}
W(x) \lvert K_\alpha(x)\rvert\le \frac{C_\alpha W(x)}{ r (1 + r - x_1)} \le C_\alpha, \qquad \lvert x\rvert\ge1.
\end{equation}
Let $R_h\ge1$ be such that $\supp h\subset B_{R_h}$. It follows from $\int_{\BR^2}h(y)\d y=0$ that, for $\lvert x\rvert>2R_h$,
\begin{equation}
u_L(x) =\alpha\int_{\BR^2}\bigl(\mathcal E_\alpha(x-y)-\mathcal E_\alpha(x)\bigr)h(y)\d y =-\alpha\int_{\BR^2}\int_0^1 ((y\cdot\nabla)\mathcal E_\alpha)(x-ty)h(y)\d t\d y.
\end{equation}
For $\lvert y\rvert\le R_h$ and $0\le t\le1$, inequality \eqref{decay-weight-sum} yields
\begin{equation}
\label{decay-weight-shift}
W(x-ty)\ge \frac{W(x)}{2}-W(ty)\ge \frac{W(x)}{4}
\end{equation}
for all sufficiently large $\lvert x\rvert$, since $W$ is bounded on $B_{R_h}$ and $W(x)\to\infty$ as $\lvert x\rvert\to\infty$. Since $\lvert x-ty\rvert>1$, the kernel bound \eqref{decay-weight-kernel} yields
\begin{equation}
\label{decay-weight-linear}
\lvert u_L(x)\rvert\le \frac{C}{W(x)}\int_{\BR^2}\lvert y\rvert\lvert h(y)\rvert\d y\le \frac{C}{W(x)}
\end{equation}
for sufficiently large $\lvert x\rvert$. \par
For $N\ge1$, set $W_N(x):=\min\{W(x),N\}$. For each $x\in\BR^2$, set
\begin{equation}
D(x):=\{y\in\BR^2\,\colon\, W(x-y)\ge W(x)\slash4\}.
\end{equation}
For sufficiently large $\lvert x\rvert$, we have $\lvert x-y\rvert\ge1$ on $D(x)$, since the weight $W$ is bounded on $B_1$. By \eqref{decay-weight-kernel} and the definition of $D(x)$, we have
\begin{equation} \label{decay-weight-nonlinear-D}
W_N(x)\int_{D(x)}\lvert K_\alpha(x-y)\rvert\lvert u(y)\rvert^2\d y \le C\int_{D(x)}\lvert u(y)\rvert^2\d y \le C\lVert u\rVert_{L_2(\BR^2)}^2,
\end{equation}
where the constant $C$ is independent of $x$ and $N$. For $y\notin D(x)$, it follows from \eqref{decay-weight-sum} that $W(y)>W(x)\slash4$. Consequently, we have $W_N(x)\le4W_N(y)$ and
\begin{equation}
W_N(x)\lvert u(y)\rvert^2\le4 \lVert W_N u\rVert_{L_\infty(\BR^2)} \lvert u(y)\rvert
\end{equation}
for almost every $y\notin D(x)$. For $L\ge1$, the condition
\begin{equation}
\label{decay-weight-tail-region}
W(x)>4\sup_{z\in B_L}W(z)
\end{equation}
implies $\BR^2\setminus D(x)\subset\BR^2\setminus B_L$, since $W(y)>W(x)\slash4$ for $y\notin D(x)$. Using H\"older's inequality, we obtain
\begin{equation}\label{decay-weight-holder}\begin{split}
& W_N(x)\int_{\BR^2\setminus D(x)} \lvert K_\alpha(x-y)\rvert\lvert u(y)\rvert^2\d y \\
& \quad\le 4 \lVert W_N u\rVert_{L_\infty(\BR^2)} \bigg( \int_{\substack{\lvert y\rvert\ge L \\ \lvert x-y\rvert<1}} \lvert K_\alpha(x-y)\rvert\lvert u(y)\rvert\d y +\int_{\substack{\lvert y\rvert\ge L \\ \lvert x-y\rvert\ge1}} \lvert K_\alpha(x-y)\rvert\lvert u(y)\rvert\d y \bigg) \\
& \quad\le 4 \lVert W_N u\rVert_{L_\infty(\BR^2)} \Big( \lVert K_\alpha\rVert_{L_{\frac32}(B_1)} \lVert u\rVert_{L_3(\BR^2\setminus B_L)} +\lVert K_\alpha\rVert_{L_2(\BR^2\setminus B_1)} \lVert u\rVert_{L_2(\BR^2\setminus B_L)} \Big).
\end{split}\end{equation}
Choose $L$ so large that 
\begin{equation}\label{decay-weight-tail-small}
4\alpha\Big( \lVert K_\alpha\rVert_{L_{\frac32}(B_1)} \lVert u\rVert_{L_3(\BR^2\setminus B_L)} + \lVert K_\alpha\rVert_{L_2(\BR^2\setminus B_1)} \lVert u\rVert_{L_2(\BR^2\setminus B_L)} \Big) \le \frac{1}{2},
\end{equation}
which is possible since $u\in L_2(\BR^2)^2\cap L_3(\BR^2)^2$ implies $\lVert u \rVert_{L_p (\BR^2 \setminus B_L)} \to 0$ as $L \to \infty$ for $p \in \{2, 3\}$. With $L$ fixed, choose $R_*\ge L$, independently of $N$, such that \eqref{decay-weight-tail-region}, \eqref{decay-weight-linear}, and \eqref{decay-weight-nonlinear-D} hold whenever $\lvert x\rvert\ge R_*$. Then, multiplying \eqref{decay-weight-holder} by $\alpha$ and using \eqref{decay-weight-tail-small}, we obtain
\begin{equation}
\label{decay-weight-nonlinear-complement}
\alpha W_N(x)\int_{\BR^2\setminus D(x)} \lvert K_\alpha(x-y)\rvert\lvert u(y)\rvert^2\d y \le \frac12\lVert W_Nu\rVert_{L_\infty(\BR^2)}.
\end{equation}
Splitting the integral in \eqref{integral-formula-u} over $D(x)$ and its complement and applying \eqref{decay-weight-linear}, \eqref{decay-weight-nonlinear-D}, and \eqref{decay-weight-nonlinear-complement}, we obtain
\begin{equation}
W_N(x)\lvert u(x)\rvert \le C+\frac12\lVert W_Nu\rVert_{L_\infty(\BR^2)}
\end{equation}
for almost every $x\in \BR^2 \setminus \ov{B_{R_*}}$. In addition, we have
\begin{equation}
W_N(x)\lvert u(x)\rvert \le \Big(\sup_{z\in B_{R_*}}W(z)\Big) \lVert u\rVert_{L_\infty(\BR^2)}
\end{equation}
for almost every $x \in B_{R_*}$. Taking the essential supremum over $\BR^2$, we obtain $\lVert W_Nu\rVert_{L_\infty(\BR^2)}\le C$ with $C$ independent of $N$. By continuity, we obtain $W_N(x)\lvert u(x)\rvert\le C$ for every $x\in\BR^2$. Letting $N\to\infty$, we obtain $W(x)\lvert u(x)\rvert\le C$. \par
It follows from \eqref{gradient-K} and
\eqref{decay-weight-comparison} that
\begin{equation}
\lvert\nabla K_\alpha(x)\rvert \le\frac{C_\alpha}{[r(1+s)]^{\frac32}} \le\frac{C_\alpha}{W(x)^{\frac32}}, \qquad \lvert x\rvert\ge1.
\end{equation}
Recall from \eqref{decay-weight-shift} that $W(x-ty)\ge W(x)\slash4$ for $\lvert y\rvert\le R_h$ and $0\le t\le1$, provided that $\lvert x\rvert$ is sufficiently large. Since $K_\alpha=\nabla\mathcal E_\alpha$, Taylor's formula yields
\begin{equation}
\begin{split}
\lvert\mathcal E_\alpha(x-y)-\mathcal E_\alpha(x) +(y\cdot\nabla)\mathcal E_\alpha(x)\rvert \le C\lvert y\rvert^2\int_0^1(1-t) \lvert\nabla K_\alpha(x-ty)\rvert\d t \le C\lvert y\rvert^2 W(x)^{-\frac32}.
\end{split}
\end{equation}
Recalling that $\supp h\subset B_{R_h}$ and $\int_{\BR^2}h(y)\d y=0$, we infer from \eqref{def-KM} that
\begin{equation}
\lvert u_L(x)+\alpha K_\alpha(x)M^h\rvert
\le C W(x)^{-\frac32}\int_{\BR^2}\lvert y\rvert^2
\lvert h(y)\rvert\d y
\le C W(x)^{-\frac32}.
\end{equation}
Consequently, we obtain
\begin{equation}
u_L(x)=-\alpha K_\alpha(x)M^h+O\Big(W(x)^{-\frac32}\Big).
\end{equation}
For sufficiently large $\lvert x\rvert$ and all $y\in D(x)$, we have
\begin{align}
W (x) \lvert K_\alpha (x - y) - K_\alpha (x) \rvert & \le W (x) \lvert K_\alpha (x - y) \rvert + W (x) \lvert K_\alpha (x) \rvert \\
& \le 4 W (x - y) \lvert K_\alpha (x - y) \rvert + C_\alpha \\
& \le 5 C_\alpha. 
\end{align}
For each fixed $y\in\BR^2$ and all sufficiently large $\lvert x\rvert$, the argument used in \eqref{decay-weight-shift} gives
\begin{align}
W (x) \lvert K_\alpha (x - y) - K_\alpha (x) \rvert & \le W (x) \lvert y \rvert \int_0^1 \lvert \nabla K_\alpha (x - t y) \rvert \d t \\
& \le C_\alpha W (x) \lvert y \rvert W (x)^{- \frac32} \\
& \le C_\alpha \lvert y \rvert W (x)^{- \frac12} \longrightarrow 0 
\end{align}
as $\lvert x\rvert\to\infty$. Each fixed $y\in\BR^2$ belongs to $D(x)$ for all sufficiently large $\lvert x\rvert$. Moreover, for sufficiently large $\lvert x\rvert$, we have
\begin{equation}
W(x)\big\lvert\mathbbm{1}_{D(x)}(y)K_\alpha(x-y)-K_\alpha(x)\big\rvert \le
\begin{cases}
5C_\alpha & \text{if $y\in D(x)$}, \\
C_\alpha & \text{if $y\notin D(x)$},
\end{cases}
\end{equation}
where the second inequality follows from \eqref{decay-weight-kernel}. Here and in the following, $\mathbbm{1}_\mathsf{E}$ denotes the characteristic function of the set $\mathsf{E}\subset\BR^2$. Since $5C_\alpha\lvert u\rvert^2\in L_1(\BR^2)$, the dominated convergence theorem yields
\begin{align}
& W (x) \bigg\lvert \int_{D (x)} K_\alpha (x - y) (u \otimes u) (y) \d y - K_\alpha (x) M^u \bigg\rvert \\
& \quad \le \int_{\BR^2} W (x) \lvert\mathbbm{1}_{D(x)}(y) K_\alpha (x - y) - K_\alpha (x) \rvert \lvert u (y) \rvert^2 \d y \longrightarrow 0 \qquad \text{as $\lvert x \rvert \to \infty$}.
\end{align}
Namely, we have
\begin{equation}
\int_{D(x)}K_\alpha(x-y)(u\otimes u)(y)\d y=K_\alpha(x)M^u+o\Big(W(x)^{-1}\Big).
\end{equation}
On $\BR^2 \setminus D(x)$, we let $N\to\infty$ in \eqref{decay-weight-holder} and then let $\lvert x\rvert\to\infty$ with $L$ fixed. Then we have 
\begin{equation}
\limsup_{\lvert x \rvert \to \infty} W (x) \int_{\BR^2 \setminus D (x)} \lvert K_\alpha (x - y) \rvert \lvert u (y) \rvert^2 \d y \le C \Big(\lVert u \rVert_{L_3 (\BR^2 \setminus B_L)} + \lVert u \rVert_{L_2 (\BR^2 \setminus B_L)} \Big).
\end{equation}
Finally, letting $L\to \infty$, we see that the right-hand side vanishes. Consequently, we have
\begin{equation}
u(x)=-\alpha K_\alpha(x)M+o\Big(W(x)^{-1}\Big) \qquad \text{as $\lvert x \rvert \to \infty$}.
\end{equation}
Combining this with \eqref{expansion-KM} and
\eqref{decay-weight-comparison}, we obtain \eqref{anisotropic-decay}.

\section{Asymptotic stability of the stationary solution}
\label{sec-stability}
In this section, we prove Theorem \ref{th-stability}. Let $\CX$ be the space of functions $f$ in $C([0, \infty);\BP L_2(\BR^2))$ with
\begin{equation}
\lVert f \rVert_{\CX}:=\sup_{t\in [0, \infty)}\lVert f(\,\cdot\, , t)\rVert_{L_2(\BR^2)}+\lVert\nabla f \rVert_{L_2(\BR_+ \times\BR^2)} < \infty.
\end{equation}
The standard energy estimate for the inhomogeneous Oseen equations shows that
\begin{equation}
\label{st-forced-energy}
\bigg\lVert\int_0^tS_\alpha(t-s)\BP\dv F(s)\ds\bigg\rVert_\CX\le C\lVert F\rVert_{L_2(\BR_+\times\BR^2)}
\end{equation}
for $F\in L_2(\BR_+\times\BR^2)^{2\times2}$. Using this estimate, we can prove the following result.

\begin{lemm}
\label{st-weighted-lemma}
Let $\alpha>0$, $f\in L_{3,\infty}(\BR^2)^2$, $F\in L_2(\BR_+\times\BR^2)^{2\times2}$, and $g\in L_2(\BR^2)^2$. Then there hold
\begin{equation}
\label{st}
\begin{split}
\bigg\lVert f\otimes\bigg(\int_0^tS_\alpha(t-s)\BP\dv F(s)\ds\bigg) \bigg\rVert_{L_2(\BR_+\times\BR^2)} & \le C\alpha^{-\frac13}\lVert f\rVert_{L_{3,\infty}(\BR^2)} \lVert F\rVert_{L_2(\BR_+\times\BR^2)}, \\
\lVert f\otimes S_\alpha(\,\cdot\,)g\rVert_{L_2(\BR_+\times\BR^2)} & \le C\alpha^{-\frac13}\lVert f\rVert_{L_{3,\infty}(\BR^2)} \lVert g\rVert_{L_2(\BR^2)}
\end{split}
\end{equation}
with a constant $C>0$ independent of $\alpha$, $f$, $F$, and $g$.
\end{lemm}			
\begin{proof}
First, let $F$ be smooth and compactly supported.
With $\tau=t-s$, Minkowski's inequality and \eqref{st-stokes-kernel} yield
\begin{equation}
\label{similar}
\begin{split}
&\bigg(\int_0^\infty \bigg\lvert\int_0^t [S_\alpha(t-s)\BP\dv F(s)](x)\ds\bigg\rvert^2\dt \bigg)^{\frac12} \\
&\quad\le \int_{\BR^2}\int_0^\infty \lvert K(x-y-\alpha\tau e_1,\tau)\rvert \bigg(\int_\tau^\infty \lvert F(t-\tau,y)\rvert^2\dt\bigg)^{\frac12} \d\tau\d y \\
&\quad\le C\int_{\BR^2}H_\alpha(x-y) \bigg(\int_0^\infty\lvert F(s,y)\rvert^2\ds\bigg)^{\frac12} \d y.
\end{split}
\end{equation}
Propositions \ref{prop-product-lorentz} and \ref{prop-convolution-lorentz}, together with Lemma \ref{st-kernel-lemma}, imply
\begin{align}
&\bigg\lVert f \otimes \int_0^tS_\alpha(t-s)\BP\dv F(s)\ds \bigg\rVert_{L_2(\BR_+\times\BR^2)} \\ &\quad= \bigg(\int_{\BR^2}\lvert f(x)\rvert^2 \int_0^\infty \bigg\lvert\int_0^t [S_\alpha(t-s)\BP\dv F(s)](x)\ds\bigg\rvert^2 \dt\d x\bigg)^{\frac12} \\
&\quad\le C\lVert f\rVert_{L_{3,\infty}(\BR^2)} \bigg\lVert\int_{\BR^2}H_\alpha(\,\cdot-y) \bigg(\int_0^\infty\lvert F(s,y)\rvert^2\ds\bigg)^{\frac12} \d y\bigg\rVert_{L_{6,2}(\BR^2)} \\
&\quad\le C\alpha^{-\frac13} \lVert f\rVert_{L_{3,\infty}(\BR^2)}  \lVert F\rVert_{L_2(\BR_+\times\BR^2)},
\end{align}
where we have used Fubini's theorem to obtain the last estimate. This proves the first inequality for compactly supported smooth $F$. For general $F$, the estimate follows by approximation in $L_2(\BR_+\times\BR^2)$ using \eqref{st-forced-energy}.
\par
To prove \eqref{st}$_2$, let $g \in L_2(\BR^2)^2$ and fix $t > 0$. By the definition of $S_\alpha$, we have
\begin{alignat}4
S_\alpha(s)S_{-\alpha}(s-t)g & = S_\alpha(t)e^{2(s-t)\Delta}g, &\qquad s &\ge t, \\
\frac{\pd}{\pd s}\Big(S_\alpha(t)e^{2(s-t)\Delta}g\Big) & = 2\Delta S_\alpha(t)e^{2(s-t)\Delta}g = 2 S_\alpha(s)\Delta S_{-\alpha}(s-t)g, &\qquad s&>t.
\end{alignat}
At $s=t$, we have $S_\alpha(t)e^{2(s-t)\Delta}g=S_\alpha(t)g$. Moreover, $\lVert S_\alpha(t)e^{2(s-t)\Delta}g\rVert_{L_\infty(\BR^2)}\le C(2s-t)^{-\frac12}\lVert g\rVert_{L_2(\BR^2)}\to0$ as $s\to\infty$. Integrating the second identity from $t$ to $\infty$, we obtain
\begin{equation}
\label{double}
\begin{split}
[S_\alpha(t)g](x) & = -2 \int_t^\infty [S_\alpha(s)\Delta S_{-\alpha}(s-t)g](x)\ds \\
& = -2 \sum_{k=1}^2 \int_t^\infty \int_{\BR^2} (\pd_k G_s)(x-y-\alpha s e_1)[\pd_k S_{-\alpha}(s-t)g](y)\d y\ds.
\end{split}
\end{equation}
Note that translation invariance and the energy identity for the heat equation yield
\begin{equation}
\int_0^\infty \lVert \nabla S_{-\alpha}(s)g \rVert_{L_2(\BR^2)}^2 \ds = \int_0^\infty \lVert \nabla e^{s\Delta}g \rVert_{L_2(\BR^2)}^2 \ds = \frac12 \lVert g \rVert_{L_2(\BR^2)}^2.
\end{equation}
Since $\lVert \nabla G_s\rVert_{L_2(\BR^2)}\le C s^{-1}$, we infer from H\"older's inequality that
\begin{align}
\int_{\BR^2}\Big\lvert (\pd_k G_s)(x-y-\alpha s e_1) [\pd_k S_{-\alpha}(s-t)g](y)\Big\rvert \d y & \le \lVert \pd_k G_s\rVert_{L_2 (\BR^2)} \lVert\pd_k S_{-\alpha}(s-t)g\rVert_{L_2 (\BR^2)} \\
& \le C s^{-1}(s-t)^{-\frac12}\lVert g \rVert_{L_2 (\BR^2)}.
\end{align}
Since $\int_t^\infty s^{-1}(s-t)^{-\frac12}\ds = \pi t^{-\frac12}$, the double integral in \eqref{double} converges absolutely. Applying Minkowski's integral inequality, we obtain
\begin{align}
& \bigg(\int_0^\infty \lvert [S_\alpha(t)g](x) \rvert^2 \d t \bigg)^{\frac12} \\
& \quad \le 2\sum_{k = 1}^2 \bigg( \int_0^\infty \bigg\lvert \int_t^\infty \int_{\BR^2} (\pd_k G_s)(x-y-\alpha s e_1)\, [\pd_k S_{-\alpha}(s-t)g](y) \d y \d s \bigg\rvert^2 \d t \bigg)^\frac12 \\
& \quad \le 2\sum_{k = 1}^2 \int_0^\infty\!\int_{\BR^2} \lvert (\pd_k G_s)(x-y-\alpha s e_1) \rvert \bigg( \int_0^s \lvert [\pd_k S_{-\alpha}(s-t)g](y) \rvert^2 \d t \bigg)^{\frac12} \d y \d s \\
& \quad \le 2 \int_{\BR^2}\int_0^\infty \lvert \nabla G_s(x-y-\alpha s e_1) \rvert \bigg(\int_0^s \lvert [\nabla S_{-\alpha}(s-t)g](y) \rvert^2 \dt\bigg)^{\frac12}\ds\d y \\
& \quad \le C \int_{\BR^2} H_\alpha(x-y) \bigg(\int_0^\infty \lvert [\nabla S_{-\alpha}(t)g](y) \rvert^2 \dt\bigg)^{\frac12}\d y,
\end{align}
where we have used $\lvert\nabla G_s(x)\rvert\le C(\sqrt{s}+\lvert x\rvert)^{-3}$ and the definition of $H_\alpha$. Applying Propositions \ref{prop-product-lorentz} and \ref{prop-convolution-lorentz} as in the proof of the first estimate in \eqref{st}, we obtain
\begin{align}
\lVert f \otimes S_\alpha(\,\cdot\,)g \rVert_{L_2(\BR_+\times\BR^2)} & \le C \lVert f \rVert_{L_{3, \infty} (\BR^2)} \bigg\lVert \bigg(\int_0^\infty \lvert [S_\alpha(t)g](\,\cdot\,) \rvert^2 \dt\bigg)^{\frac12} \bigg\rVert_{L_{6,2}(\BR^2)} \\
& \le C\lVert f\rVert_{L_{3,\infty}(\BR^2)} \bigg\lVert \int_{\BR^2} H_\alpha(\,\cdot-y) \bigg(\int_0^\infty \lvert [\nabla S_{-\alpha}(t)g](y) \rvert^2 \dt\bigg)^{\frac12}\d y \bigg\rVert_{L_{6,2}(\BR^2)} \\
& \le C\lVert f\rVert_{L_{3,\infty}(\BR^2)}\lVert H_\alpha\rVert_{L_{\frac32,\infty}(\BR^2)} \bigg(\int_0^\infty \lVert \nabla S_{-\alpha}(t)g\rVert_{L_2(\BR^2)}^2 \dt\bigg)^{\frac12} \\
& \le C\alpha^{-\frac13} \lVert f\rVert_{L_{3,\infty}(\BR^2)} \lVert g\rVert_{L_2(\BR^2)},
\end{align}
where the last inequality follows from \eqref{st-kernel-bounds} and the energy identity above. This proves \eqref{st}$_2$.
\end{proof}

\subsection*{Step 1: Construction of the solution}
Let $u$ be the solution to \eqref{eq-NS-1}$_1$ constructed in Theorem \ref{th-nonlinear} and let $\sp$ be the associated pressure. From \eqref{est-steady} and the embedding $L_{3,q}(\BR^2)\hookrightarrow L_{3,\infty}(\BR^2)$, we obtain
\begin{equation}
\label{st-background-smallness}
\alpha^{\frac23}\lVert u\rVert_{L_{3,\infty} (\BR^2)} \le C\alpha\lVert f\rVert_{\dot B^0_{1, q} (\BR^2)}.
\end{equation}
Set 
\begin{equation}
\label{st-picard-integral}
\begin{aligned}
v^{(0)}(t) & :=u+S_\alpha(t)(V_0-V_\infty-u), \\
v^{(n+1)}(t) & :=u+S_\alpha(t)(V_0-V_\infty-u) -\alpha\int_0^t S_\alpha(t-s)\BP\dv\bigl(v^{(n)}(s)\otimes v^{(n)}(s)-u\otimes u\bigr)\d s
\end{aligned}
\end{equation}
for nonnegative integers $n$. Whenever $v^{(n)}\otimes v^{(n)}-u\otimes u \in L_2(\BR_+\times\BR^2)^{2\times2}$, we see that $v^{(n+1)}$ is well-defined and solves the linear problem
\begin{equation}
\label{st-picard-original}
\left\{\begin{aligned}
\pd_t v^{(n+1)}-\Delta v^{(n+1)}+\alpha\pd_1v^{(n+1)}+\nabla\mathsf Q^{(n+1)} & =\alpha f-\alpha\dv(v^{(n)}\otimes v^{(n)}) & \qquad & \text{in $\BR^2 \times (0, \infty)$}, \\
\dv v^{(n+1)} & =0 & \qquad & \text{in $\BR^2 \times (0, \infty)$}, \\
v^{(n+1)}(0) & =V_0-V_\infty & \qquad & \text{in $\BR^2$}
\end{aligned}\right.
\end{equation}
with an associated pressure $\sQ^{(n+1)}$. The energy estimate for the homogeneous Oseen equation, estimate \eqref{st-forced-energy}, and Lemma~\ref{st-weighted-lemma} yield
\begin{align}
\lVert v^{(0)}-u\rVert_\CX & \le C\lVert V_0-V_\infty-u\rVert_{L_2 (\BR^2)}, \\
\lVert v^{(n+1)}-u\rVert_\CX & \le C\lVert V_0-V_\infty-u\rVert_{L_2 (\BR^2)}+C\alpha\lVert v^{(n)}\otimes v^{(n)}-u\otimes u\rVert_{L_2 (\BR_+\times\BR^2)}, \\
\alpha\lVert u \otimes (v^{(0)}-u)\rVert_{L_2 (\BR_+\times\BR^2)} & \le C\alpha^{\frac23}\lVert u\rVert_{L_{3,\infty} (\BR^2)} \lVert V_0-V_\infty-u\rVert_{L_2 (\BR^2)}, \\
\alpha\lVert u \otimes (v^{(n+1)}-u)\rVert_{L_2 (\BR_+\times\BR^2)} & \le C\alpha^{\frac23}\lVert u\rVert_{L_{3,\infty} (\BR^2)} \\
& \quad\times\Big(\lVert V_0-V_\infty-u\rVert_{L_2 (\BR^2)}+\alpha\lVert v^{(n)}\otimes v^{(n)}-u\otimes u\rVert_{L_2 (\BR_+\times\BR^2)}\Big).
\end{align}
In addition, Ladyzhenskaya's inequality gives
\begin{align}
\lVert v^{(n)}-u\rVert_{L_4 (\BR_+\times\BR^2)}^4 & \le C \int_0^\infty \lVert v^{(n)}(t)-u\rVert_{L_2 (\BR^2)}^2 \lVert \nabla(v^{(n)}(t)-u)\rVert_{L_2 (\BR^2)}^2 \d t \\
& \le C \sup_{t\ge0}\lVert v^{(n)}(t)-u\rVert_{L_2 (\BR^2)}^2 \lVert \nabla(v^{(n)}-u)\rVert_{L_2 (\BR_+\times\BR^2)}^2 \\
& \le C\lVert v^{(n)}-u\rVert_\CX^4.
\end{align}
Since we have
\begin{equation}
v^{(n)}\otimes v^{(n)}-u\otimes u=u\otimes(v^{(n)}-u)+(v^{(n)}-u)\otimes u+(v^{(n)}-u)\otimes(v^{(n)}-u), \qquad n \ge 0,
\end{equation}
we deduce that
\begin{equation}
\label{st-quadratic}
\begin{split}
\alpha\lVert v^{(n)}\otimes v^{(n)}-u\otimes u \rVert_{L_2 (\BR_+\times\BR^2)} & \le 2\alpha\lVert u \otimes (v^{(n)}-u) \rVert_{L_2 (\BR_+\times\BR^2)} +\alpha\lVert v^{(n)}-u\rVert_{L_4 (\BR_+\times\BR^2)}^2 \\
&\quad \le 2\alpha\lVert u \otimes (v^{(n)}-u) \rVert_{L_2 (\BR_+\times\BR^2)} + C\alpha\lVert v^{(n)}-u\rVert_\CX^2.
\end{split}		
\end{equation}
We claim that, for every $n\ge0$, there hold
\begin{equation}
\label{st-iterate-uniform}
\begin{split}
\alpha\lVert v^{(n)}\otimes v^{(n)}-u\otimes u\rVert_{L_2 (\BR_+\times\BR^2)} & \le \lVert V_0-V_\infty-u\rVert_{L_2 (\BR^2)}, \\
\lVert v^{(n)}-u\rVert_\CX & \le C\lVert V_0-V_\infty-u\rVert_{L_2 (\BR^2)}, \\
\alpha\lVert u\otimes(v^{(n)}-u)\rVert_{L_2 (\BR_+\times\BR^2)} & \le C\alpha^{\frac23}\lVert u\rVert_{L_{3,\infty} (\BR^2)} \lVert V_0-V_\infty-u\rVert_{L_2 (\BR^2)}.
\end{split}		
\end{equation}
Indeed, we see that \eqref{st-data}, \eqref{st-initial-data}, and \eqref{st-background-smallness} ensure
\begin{equation}
\label{st-small}
C\Big(\alpha^{\frac23}\lVert u\rVert_{L_{3,\infty} (\BR^2)} +\alpha\lVert V_0-V_\infty-u\rVert_{L_2 (\BR^2)}\Big)\le 1
\end{equation}
provided that $c_*$ is sufficiently small. For $n=0$, the energy estimate for the homogeneous Oseen equation gives the second bound in \eqref{st-iterate-uniform}. The second inequality in \eqref{st}, applied with $f=u$ and $g=V_0-V_\infty-u$, gives the third bound. Substituting these two bounds into \eqref{st-quadratic} and using \eqref{st-data}, \eqref{st-initial-data}, \eqref{st-background-smallness}, and \eqref{st-small}, we obtain the first estimate in \eqref{st-iterate-uniform} for $n=0$. Now suppose that the first bound in \eqref{st-iterate-uniform} holds for $n$. Then $v^{(n+1)}$ is defined by \eqref{st-picard-integral}. Using the first bound at index $n$, we obtain the second bound at index $n+1$ from the homogeneous Oseen equation and \eqref{st-forced-energy}. Both inequalities in \eqref{st}, applied with $f=u$, give the third bound at index $n+1$ under the same induction hypothesis. Substituting these two bounds into \eqref{st-quadratic} and using \eqref{st-small}, we obtain the first bound in \eqref{st-iterate-uniform} for $n+1$. This completes the induction.
\par
For $n\ge1$, it follows from \eqref{st-picard-integral} that
\begin{equation}
v^{(n+1)}(t)-v^{(n)}(t)=-\alpha\int_0^t S_\alpha(t-s)\BP\dv\bigl(v^{(n)}(s)\otimes v^{(n)}(s)-v^{(n-1)}(s)\otimes v^{(n-1)}(s)\bigr)\d s.
\end{equation}
As in the proof of \eqref{st-quadratic}, we use \eqref{st-forced-energy}, the first inequality in \eqref{st} with $f=u$,
and \eqref{st-iterate-uniform} to obtain 
\begin{equation}
\label{st-picard-contraction}
\begin{aligned}
&\alpha\lVert v^{(n+1)}\otimes v^{(n+1)}-v^{(n)}\otimes v^{(n)}\rVert_{L_2 (\BR_+\times\BR^2)} \\
&\quad\le C\Big(\alpha^{\frac23}\lVert u\rVert_{L_{3,\infty} (\BR^2)}+\alpha\lVert V_0-V_\infty-u\rVert_{L_2 (\BR^2)}\Big) \cdot \alpha\lVert v^{(n)}\otimes v^{(n)}-v^{(n-1)}\otimes v^{(n-1)}\rVert_{L_2 (\BR_+\times\BR^2)}.
\end{aligned}
\end{equation}
Take $c_*$ sufficiently small that
\begin{equation}
C\Big(\alpha^{\frac23}\lVert u\rVert_{L_{3,\infty} (\BR^2)} +\alpha\lVert V_0-V_\infty-u\rVert_{L_2 (\BR^2)}\Big)\le \frac12,
\end{equation}
where $C$ is the constant in \eqref{st-picard-contraction}. Iterating \eqref{st-picard-contraction}, we obtain
\begin{equation}
\label{bbound}
\alpha\lVert v^{(n)}\otimes v^{(n)} -v^{(n-1)}\otimes v^{(n-1)}\rVert_{L_2 (\BR_+\times\BR^2)} \le 2^{-(n-1)}\alpha \lVert v^{(1)}\otimes v^{(1)}-v^{(0)}\otimes v^{(0)} \rVert_{L_2 (\BR_+\times\BR^2)}
\end{equation}
for every $n\ge1$. For $m>n\ge1$, applying \eqref{st-forced-energy} to the differences of successive iterates in \eqref{st-picard-integral} and using \eqref{bbound}, we obtain
\begin{align}
\lVert (v^{(m)}-u)-(v^{(n)}-u)\rVert_\CX & \le \sum_{k=n}^{m-1}\lVert v^{(k+1)}-v^{(k)}\rVert_\CX \\
& \le C\alpha\sum_{k=n}^{m-1}\lVert v^{(k)}\otimes v^{(k)}-v^{(k-1)}\otimes v^{(k-1)}\rVert_{L_2 (\BR_+\times\BR^2)} \\
& \le C 2^{2-n}\alpha\lVert v^{(1)}\otimes v^{(1)}-v^{(0)}\otimes v^{(0)}\rVert_{L_2 (\BR_+\times\BR^2)} \longrightarrow 0
\end{align}
as $n \to \infty$, where we have used $\sum_{k=n}^{m-1}2^{-(k-1)}\le 2^{2-n}$. Hence $\{v^{(n)}-u\}$ is a Cauchy sequence in $\CX$. \par
Since $\CX$ is complete, we may define $v$ by
\begin{equation}
v-u :=\lim_{n\to\infty}(v^{(n)}-u)\qquad\text{in }\CX.
\end{equation}
The convergence is uniform in time in $L_2(\BR^2)$. Since $v^{(n)}(0)-u=V_0-V_\infty-u$ for every $n$, we also have
\begin{equation}
v(0)-u = \lim_{n\to\infty}(v^{(n)}(0)-u)=V_0-V_\infty-u \qquad\text{in }L_2(\BR^2).
\end{equation}
Thus $v(0)=V_0-V_\infty$. Moreover, for every $T > 0$, we have
\begin{equation}
\label{L2-convergence}
\lVert v^{(n)}-v\rVert_{L_2((0,T)\times \BR^2)} \le T^{\frac12}\lVert(v^{(n)}-u)-(v-u)\rVert_\CX \longrightarrow 0 \qquad \text{as $n \to \infty$}.
\end{equation}
Estimate \eqref{bbound} shows that $\{v^{(n)}\otimes v^{(n)}-u\otimes u\}$ is a Cauchy sequence in $L_2(\BR_+\times\BR^2)$. To identify the limit, let $\varphi\in C_c^\infty(\BR_+\times\BR^2)^{2\times2}$ and take $T>0$ such that $\operatorname{supp}\varphi\subset(0,T)\times\BR^2$. By Hölder's inequality and \eqref{L2-convergence}, we see that 
\begin{align} 
&\bigg\lvert\int_0^T\int_{\BR^2} \Big(v^{(n)}\otimes v^{(n)}-v\otimes v \Big) \colon \varphi \d x \d t \bigg\rvert \\ 
&\quad\le \lVert\varphi\rVert_{L_\infty ((0,T)\times\BR^2)} \Big(\lVert v^{(n)}\rVert_{L_2(\operatorname{supp}\varphi)} + \lVert v\rVert_{L_2(\operatorname{supp}\varphi)}\Big) \lVert v^{(n)}-v\rVert_{L_2((0,T)\times\BR^2)} \longrightarrow 0
\end{align}
as $n \to \infty$. Since convergence in $L_2(\BR_+\times\BR^2)$ implies convergence in distributions, uniqueness of the distributional limit yields
\begin{equation}
v^{(n)}\otimes v^{(n)}-u\otimes u \longrightarrow v\otimes v-u\otimes u \qquad\text{in }L_2(\BR_+\times\BR^2).
\end{equation}
Using \eqref{st-forced-energy}, we pass to the limit in \eqref{st-picard-integral} to obtain
\begin{equation}
\label{st-velocity-original}
v(t) =u+S_\alpha(t)(V_0-V_\infty-u) -\alpha\int_0^t S_\alpha(t-s)\BP\dv \Big(v(s)\otimes v(s)-u\otimes u \Big)\d s.
\end{equation}
In addition, strong convergence in $\CX$ and the second bound in \eqref{st-iterate-uniform} imply \eqref{st-energy-bound}. \par 
Finally, the pressure is recovered by the formula
\begin{equation}
\label{st-pressure-original}
\mathsf Q-\mathsf p=\alpha\sum_{i,j=1,2}\CR_i\CR_j(v_iv_j-u_iu_j)\in L_2 (\BR_+\times\BR^2),
\end{equation}
where, for $j=1,2$, $\CR_j$ denotes the Riesz transform with Fourier symbol $i\xi_j\slash\lvert\xi\rvert$. In particular, we have
\begin{equation}
\nabla(\sQ-\sp)=-\alpha(\mathrm{Id}-\BP)\dv(v\otimes v-u\otimes u).
\end{equation}
Accordingly, $(v,\sQ)$ solves \eqref{eq-NS-time-reduced}$_{1,2,4}$.

\subsection*{Step 2: Uniqueness and asymptotic stability}
To prove uniqueness of the velocity field, we combine real interpolation between $L_4(\BR^2)$ and $L_8(\BR^2)$ with the Gagliardo--Nirenberg inequality to obtain
\begin{equation}
\label{st-lorentz-gn}
\lVert h \rVert_{L_{6,2}(\BR^2)} \le C \lVert h \rVert_{L_4(\BR^2)}^{\frac13} \lVert h \rVert_{L_8(\BR^2)}^{\frac23} \le C \lVert h \rVert_{L_2(\BR^2)}^{\frac13} \lVert \nabla h \rVert_{L_2(\BR^2)}^{\frac23}
\end{equation}
for $h \in H^1_2 (\BR^2)$. Fix $T>0$. For the uniqueness argument, let $v^{(1)}$ and $v^{(2)}$ denote the velocity fields of two arbitrary solutions of \eqref{eq-NS-time-reduced}$_{1,2,4}$ in the class \eqref{st-energy-class} with the same force $\alpha f$ and the same initial data $V_0-V_\infty$. Set $\delta v :=v^{(1)}-v^{(2)}$. Subtracting the momentum equations and testing the difference against divergence-free fields, we obtain
\begin{equation}
\label{equation-v-u}
\pd_t(\delta v) =\Delta(\delta v)-\alpha\pd_1(\delta v) -\alpha\BP\dv(v^{(1)} \otimes v^{(1)} - v^{(2)} \otimes v^{(2)}).
\end{equation}
We show that the right-hand side of \eqref{equation-v-u} belongs to $L_2(0,T;H^{-1}(\BR^2)^2)$. Fix $j \in \{1,2\}$. For almost every $t\in(0,T)$, Proposition \ref{prop-product-lorentz} and \eqref{st-lorentz-gn} yield
\begin{align}
\lVert u\otimes(v^{(j)} (t)-u)\rVert_{L_2(\BR^2)} &\le C\lVert u\rVert_{L_{3,\infty}(\BR^2)} \lVert v^{(j)}(t)-u\rVert_{L_{6,2}(\BR^2)} \\
&\le C\lVert u\rVert_{L_{3,\infty}(\BR^2)} \lVert v^{(j)}(t)-u\rVert_{L_2(\BR^2)}^{\frac13} \lVert\nabla(v^{(j)}(t)-u)\rVert_{L_2(\BR^2)}^{\frac23}.
\end{align}
Thus
\begin{align}
\lVert u\otimes(v^{(j)}-u)\rVert_{L_2((0,T)\times\BR^2)}^2 & \le C\lVert u\rVert_{L_{3,\infty}(\BR^2)}^2 \lVert v^{(j)}-u\rVert_{L_\infty(0,T;L_2(\BR^2))}^{\frac23} \int_0^T\lVert\nabla(v^{(j)}(t)-u)\rVert_{L_2(\BR^2)}^{\frac43}\d t \\
& \le C T^{\frac13} \lVert u\rVert_{L_{3,\infty}(\BR^2)}^2 \lVert v^{(j)}-u\rVert_{L_\infty(0,T;L_2(\BR^2))}^{\frac23}\lVert\nabla(v^{(j)}-u) \rVert_{L_2((0,T)\times\BR^2)}^{\frac43},
\end{align}
which is finite by \eqref{st-energy-class}. The same estimate holds for $(v^{(j)}-u)\otimes u$. In addition, Ladyzhenskaya's inequality yields
\begin{align}
\lVert(v^{(j)}-u)\otimes(v^{(j)}-u)\rVert_{L_2((0,T)\times\BR^2)}^2 &=\int_0^T\lVert v^{(j)}(t)-u\rVert_{L_4(\BR^2)}^4\d t \\
& \le C\int_0^T\lVert v^{(j)}(t)-u\rVert_{L_2(\BR^2)}^2 \lVert\nabla(v^{(j)}(t)-u)\rVert_{L_2(\BR^2)}^2\d t \\
& \le C\lVert v^{(j)}-u\rVert_{L_\infty(0,T;L_2(\BR^2))}^2 \lVert\nabla(v^{(j)}-u)\rVert_{L_2((0,T)\times\BR^2)}^2.
\end{align}
Together with the expansion
\begin{equation}
v^{(j)}\otimes v^{(j)}-u\otimes u =u\otimes(v^{(j)}-u)+(v^{(j)}-u)\otimes u+(v^{(j)}-u)\otimes(v^{(j)}-u),
\end{equation}
these product estimates give $v^{(j)}\otimes v^{(j)}-u\otimes u\in L_2((0,T)\times\BR^2)$ for $j=1,2$. Hence $v^{(1)}\otimes v^{(1)}-v^{(2)}\otimes v^{(2)}\in L_2((0,T)\times\BR^2)$. Since $\BP\dv$ maps $L_2(\BR^2)^{2 \times 2}$ continuously into $H^{-1}(\BR^2)^2$ and $\delta v\in L_2(0,T;H^1_2(\BR^2)^2)$, the right-hand side of \eqref{equation-v-u} belongs to $L_2(0,T;H^{-1}(\BR^2)^2)$. Smooth, compactly supported solenoidal fields are dense in the solenoidal subspace of $H^1_2(\BR^2)^2$. Since both sides of \eqref{equation-v-u} are solenoidal, the equality holds in $\mathcal D'(0,T;H^{-1})$. Thus $\pd_t(\delta v)\in L_2(0,T;H^{-1}(\BR^2)^2)$, and the energy identity
\begin{equation}
\frac12\frac{\mathrm{d}}{\d t}\lVert \delta v(t)\rVert_{L_2(\BR^2)}^2 =\langle\pd_t(\delta v),\delta v \rangle_{H^{-1}(\BR^2)^2,H^1_2(\BR^2)^2}
\end{equation}
holds for almost every $t\in(0,T)$.
\par
Testing \eqref{equation-v-u} with $\delta v$ and integrating by parts, we obtain
\begin{equation}
\frac12\frac{\mathrm{d}}{\d t}\lVert \delta v \rVert_{L_2(\BR^2)}^2+\lVert \nabla\delta v \rVert_{L_2(\BR^2)}^2 =\alpha\int_{\BR^2}u\cdot((\delta v\cdot\nabla)\delta v)\d x -\alpha\int_{\BR^2}((\delta v\cdot\nabla)(v^{(2)}-u))\cdot\delta v\d x.
\end{equation}
By Proposition \ref{prop-product-lorentz}, \eqref{st-lorentz-gn}, and Ladyzhenskaya's inequality, we bound the absolute values of the two terms on the right-hand side as follows:
\begin{align}
\alpha\bigg\lvert\int_{\BR^2}u\cdot((\delta v\cdot\nabla)\delta v)\d x\bigg\rvert & \le C\alpha\lVert u\rVert_{L_{3,\infty}(\BR^2)}\lVert\delta v\rVert_{L_2(\BR^2)}^{\frac13}\lVert\nabla(\delta v)\rVert_{L_2(\BR^2)}^{\frac53}, \\
\alpha\bigg\lvert\int_{\BR^2}((\delta v\cdot\nabla)(v^{(2)}-u))\cdot\delta v\d x\bigg\rvert & \le C\alpha\lVert\nabla(v^{(2)}-u)\rVert_{L_2(\BR^2)}\lVert\delta v\rVert_{L_2(\BR^2)}\lVert\nabla(\delta v)\rVert_{L_2(\BR^2)}.
\end{align}
Then Young's inequality yields
\begin{equation}	
\label{st-uniqueness}
\frac{\mathrm{d}}{\d t}\lVert \delta v \rVert_{L_2(\BR^2)}^2+\lVert \nabla(\delta v) \rVert_{L_2(\BR^2)}^2 \le C\Big(\alpha^6\lVert u \rVert_{L_{3,\infty}(\BR^2)}^6+\alpha^2\lVert \nabla(v^{(2)}-u) \rVert_{L_2(\BR^2)}^2\Big)\lVert \delta v \rVert_{L_2(\BR^2)}^2.
\end{equation}
The coefficient on the right belongs to $L_1(0,T)$. Since $\delta v(0)=0$, Gr\"onwall's inequality gives $\delta v=0$ on $[0,T]$. Since $T>0$ is arbitrary, uniqueness holds on $[0,\infty)$ in the energy class \eqref{st-energy-class}. \par
It remains to prove the convergence in \eqref{st-decay}. Set $F=v\otimes v-u\otimes u\in L_2(\BR_+\times\BR^2)$. By \eqref{st-velocity-original} and the semigroup property, for $t\ge T\ge0$ we have
\begin{equation}
v(t)-u =S_\alpha(t-T)(v(T)-u) -\alpha\int_T^t S_\alpha(t-s)\BP\dv F(s)\ds.
\end{equation}
For fixed $T$, the first term on the right tends to zero in $L_2(\BR^2)$ as $t\to\infty$ by Plancherel's theorem and the dominated convergence theorem. Applying \eqref{st-forced-energy} with the time origin shifted to $T$ yields
\begin{equation}
\limsup_{t\to\infty}\lVert v(t)-u\rVert_{L_2(\BR^2)} \le C\alpha\lVert F\rVert_{L_2((T,\infty)\times\BR^2)}.
\end{equation}
The right-hand side tends to zero as $T\to\infty$. This proves \eqref{st-decay} and completes the proof of Theorem~\ref{th-stability}.

\subsection*{A point force parallel to the uniform flow}
Finally, we focus on the endpoint case $q = \infty$.

\begin{corr}
\label{cor-point-force}
Let $f=\varepsilon e_1\delta_0$, where $\delta_0$ is the Dirac measure at the origin and $\varepsilon\in\BR\setminus\{0\}$. If $\alpha\lvert\varepsilon\rvert$ is sufficiently small, the stationary solution $u$ of Theorem~\ref{th-nonlinear} is unique among the solutions satisfying the $\BP L_{3,\infty}(\BR^2)$ smallness condition in that theorem and satisfies $u\notin L_{3,q}(\BR^2)^2$ for every $1\le q<\infty$. Moreover, $\lvert u(x) \rvert \to 0$ as $\lvert x\rvert\to\infty$, and there is a constant vector $U_*\in\BR^2$ such that
\begin{equation}
\label{point-force-singularity}
u(x)=\frac{\alpha\varepsilon}{4\pi} \bigg(e_1\log\frac{1}{\lvert x\rvert} + \frac{x_1x}{\lvert x\rvert^2}\bigg)+U_* +O(\lvert x\rvert^{\frac12}) \qquad\text{as $\lvert x\rvert\to0$},
\end{equation}		
uniformly in direction. In particular, $u$ is unbounded and its Dirichlet integral is also infinite. However, for every $V_0$ satisfying \eqref{st-initial-data}, the velocity field $v$ in Theorem~\ref{th-stability} satisfies $\lVert v(t)-u\rVert_{L_2(\BR^2)}\to0$ as $t\to\infty$.
\end{corr}

\begin{proof}
Let $\varphi_0=\CF^{-1}[\phi]$ be the convolution kernel of $\dot\Delta_0$. Since $\lVert f \rVert_{\dot B^0_{1, \infty} (\BR^2)} = \lvert \varepsilon \rvert \lVert \varphi_0 \rVert_{L_1 (\BR^2)}$, Theorem \ref{th-nonlinear} gives existence and uniqueness in the stated class whenever $\alpha\lvert\varepsilon\rvert$ is sufficiently small. For every $V_0$ satisfying \eqref{st-initial-data}, Theorem~\ref{th-stability} implies that $v$ exists in the class \eqref{st-energy-class} and satisfies $\lVert v(t)-u \rVert_{L_2 (\BR^2)} \to 0$ as $t \to \infty$. It remains to establish the expansion \eqref{point-force-singularity}, to show that the Dirichlet integral diverges and that $\lvert u(x)\rvert\to0$ as $\lvert x\rvert\to\infty$, and to prove that $u\notin L_{3,q}(\BR^2)^2$ for every $1\le q<\infty$. \par
As in the proof of Proposition \ref{prop-product}, we have $u = \sum_{k\in\BZ} \dot \Delta_k u$ in $L_p (\BR^2)$ for every $3 < p < \infty$ by virtue of \eqref{est-steady}. Let $S$ be the two-dimensional Stokes tensor given by
\begin{equation}
S(x) = \frac{1}{4\pi}\bigg(\log\frac{1}{\lvert x\rvert}\mathrm{Id} + \frac{x\otimes x}{\lvert x\rvert^2}\bigg), \qquad x \ne 0;
\end{equation}
see, e.g., \cite{H16}*{eq.~(4.8)} (cf. \cite{Galdi}*{eq.~(IV.2.4)}). Let $\Pi_1$ be the pressure associated with $S e_1$, so that 
\begin{equation}
\left\{\begin{aligned}
-\Delta(S e_1)+\nabla\Pi_1 & =e_1\delta_0 & \quad & \text{in $\BR^2$}, \\
\dv (Se_1) & = 0 & \quad & \text{in $\BR^2$}.
\end{aligned}\right.
\end{equation}
Setting $\ov u =u-\alpha\varepsilon S e_1$ and $\ov \sp = \mathsf{p}-\alpha\varepsilon\Pi_1$, we obtain
\begin{equation}
\left\{\begin{aligned}
-\Delta \ov u +\nabla \ov\sp & =-\alpha\dv(u\otimes u + e_1\otimes u) & \quad & \text{in $\BR^2$}, \\
\dv \ov u & = 0 & \quad & \text{in $\BR^2$},
\end{aligned}\right.
\end{equation}		
since $\dv(e_1\otimes u)=\pd_1u$. Because $u\in L_4(\BR^2)^2\cap L_8(\BR^2)^2$, we have $u\otimes u + e_1\otimes u \in L_4(\BR^2)^{2\times2}$. Moreover, since $S e_1$ is smooth away from the origin and 
\begin{equation}
\int_{\mathsf{K} \cap B_1} \lvert S(x) e_1 \rvert^4 \d x \le C \int_0^1 (1+\lvert\log r\rvert)^4 r\d r < \infty \qquad \text{for any compact set $\mathsf{K} \subset \BR^2$},
\end{equation}
we have $S e_1\in L_{4,\mathrm{loc}}(\BR^2)^2$. Thus $\ov u \in L_{4,\mathrm{loc}}(\BR^2)^2$. Interior regularity for the Stokes system (see \cite{Galdi}*{Rem.~IV.4.2}) now gives $\ov u \in W^1_{4,\mathrm{loc}}(\BR^2)^2$. By Morrey's inequality, $\ov u$ is locally H\"older continuous with exponent $1 \slash 2$, and thus $\ov u$ has a representative satisfying $\ov u (x)= \ov u (0) + O(\lvert x\rvert^{\frac12})$ as $\lvert x\rvert\to0$. Since $u =\ov u + \alpha\varepsilon S e_1$, substitution of the formula for $S e_1$ gives \eqref{point-force-singularity} with $U_*=\ov u(0)$. The remainder estimate is uniform in direction. In particular, $u$ is unbounded since $\varepsilon\ne0$. \par
Introducing polar coordinates $x=(r \cos\theta, r\sin\theta)$, we have $4\pi S(x)e_1=e_1\log(1\slash r)+(\cos^2\theta,\sin\theta\cos\theta)$. By a direct computation, we obtain
\begin{equation}
\lvert\nabla(S(x)e_1)\rvert^2 = \lvert\pd_r(S(x)e_1)\rvert^2 + r^{-2}\lvert\pd_\theta(S(x)e_1)\rvert^2 = \frac{1}{8\pi^2 r^2}.
\end{equation}
For every $0 < r_* \le 1$, this identity implies that $\nabla(S e_1) \notin L_2(B_{r_*})^4$. Since $\ov u \in W^1_{4, \mathrm{loc}} (\BR^2)^2$, we have $\nabla \ov u \in L_2(B_{r_*})^4$. Since $u = \ov u + \alpha\varepsilon S e_1$ and $\alpha\varepsilon \ne 0$, it follows that $\nabla u \notin L_2(B_{r_*})^4$. Thus the Dirichlet integral of $u$ is infinite over every neighborhood of the origin. \par
Let $u_L$ denote the linear term in \eqref{steady-integral-form}. By the definition of $\mathcal E_\alpha$, the estimate \eqref{est-E-alpha}, and the uniqueness assertion in Theorem~\ref{theorem-linear}, we have $u_L=\alpha\varepsilon\mathcal E_\alpha e_1$. Since $u\in L_4(\BR^2)^2\cap L_6(\BR^2)^2$, we obtain $u\otimes u\in L_2(\BR^2)^{2\times2}\cap L_3(\BR^2)^{2\times2}$. As in \eqref{integral-formula-u}, we write
\begin{equation}
T_\alpha (u \otimes u) =(\mathbbm{1}_{B_1}K_\alpha)* (u \otimes u) +(\mathbbm{1}_{\BR^2\setminus B_1}K_\alpha)* (u \otimes u).
\end{equation}
For $1<p,p'<\infty$, we have $L_p (\BR^2) * L_{p'} (\BR^2) \subset C_v (\BR^2)$.\footnote{Given $f\in L_p(\BR^2)$ and $g\in L_{p'}(\BR^2)$, choose $\{f_n\}_{n \in \BN}, \, \{g_n\}_{n \in \BN} \subset C_c^\infty(\BR^2)$ such that $f_n\to f$ in $L_p(\BR^2)$ and $g_n\to g$ in $L_{p'}(\BR^2)$. By H\"older's inequality, we see that
\begin{equation}
\lVert f_n*g_n-f*g\rVert_{L_\infty} \le \lVert f_n-f\rVert_{L_p}\lVert g_n\rVert_{L_{p'}} + \lVert f\rVert_{L_p}\lVert g_n-g\rVert_{L_{p'}} \longrightarrow 0
\end{equation}
as $n \to \infty$. Thus $f_n*g_n$ converges uniformly to $f*g$ on $\BR^2$. Since each $f_n*g_n$ is continuous and compactly supported, we have $f*g\in C_v(\BR^2)$.} By \eqref{regularity-K} and the fact that $u\otimes u\in L_3(\BR^2)^{2\times2}\cap L_2(\BR^2)^{2\times2}$, this inclusion applies to both convolutions. Thus $T_\alpha(u\otimes u)\in C_v(\BR^2)^2$. In particular, $T_\alpha(u\otimes u)(x)\to0$ as $\lvert x\rvert\to\infty$. The expansion in \cite{GW17}*{eq.~(6)} also gives $u_L(x)\to0$ as $\lvert x\rvert\to\infty$. The far-field condition for $u$ now follows from \eqref{steady-integral-form}. \par
Finally, we prove that $u\notin L_{3,q}(\BR^2)^2$ for every $1\le q<\infty$. We first consider the linear term $u_L$. For $R\ge1$, set
\begin{equation}
D_R=\{x\in\BR^2\,\colon\, R<x_1<2R, \enskip \lvert x_2\rvert<\sqrt R\}.
\end{equation}
For $x\in D_R$, writing $r=\lvert x\rvert$, we have
\begin{equation}
R<x_1\le r<\sqrt{5}R, \qquad 0\le r-x_1=\frac{x_2^2}{r+x_1}\le\frac12.
\end{equation}
In particular, $1+x_1\slash r=2-(r-x_1)\slash r=2+O(R^{-1})$ uniformly on $D_R$. Then, recalling $u_L = \alpha\varepsilon\mathcal E_\alpha e_1$, we infer from the expansion in \cite{GW17}*{eq.~(6)} that
\begin{equation}
(u_L)_1(x)=\frac{\varepsilon\sqrt{\alpha}}{2\sqrt{\pi r}} e^{- \frac{\alpha}{2} (r-x_1)} +O (\lvert\varepsilon\rvert R^{-1})
\end{equation}
uniformly for $x\in D_R$ as $R\to\infty$. Since $e^{-\frac{\alpha}{2}(r-x_1)}\ge e^{-\alpha\slash4}$ on $D_R$, we have, for all sufficiently large $R$ and every $x\in D_R$,
\begin{equation}
\lvert u_L(x)\rvert \ge \lvert(u_L)_1(x)\rvert \ge \frac{\sqrt{\alpha}\,e^{-\frac\alpha4}}{2\sqrt{\pi}\,5^{\frac14}} \lvert\varepsilon\rvert R^{-\frac12}-C_\alpha\lvert\varepsilon\rvert R^{-1} \ge c_\alpha\lvert\varepsilon\rvert R^{-\frac12}.
\end{equation}
Here the constants $C_\alpha$ and $c_\alpha$ may depend on $\alpha$. The last inequality uses $R^{-1}=o(R^{-\frac12})$ as $R\to\infty$. Taking $R=t^{\frac23}$ gives $\lvert D_R\rvert=2t$, and hence the decreasing rearrangement $u_L^*$ of $\lvert u_L\rvert$ satisfies $t^{\frac13}u_L^*(t)\ge c_\alpha\lvert\varepsilon\rvert$ for all sufficiently large $t$. Since $\int_1^\infty \d t\slash t=\infty$, it follows that $u_L\notin L_{3,q}(\BR^2)^2$ for every $1\le q<\infty$. \par
Suppose to the contrary that $u\in L_{3, q}(\BR^2)^2$ for some $1\le q<\infty$. By \eqref{decay-gradient-kernel} and Propositions~\ref{prop-product-lorentz} and~\ref{prop-convolution-lorentz}, we have
\begin{equation}
\lVert T_\alpha(u\otimes u)\rVert_{L_{3,q}(\BR^2)} \le C \lVert K_\alpha \rVert_{L_{\frac32, \infty} (\BR^2)} \lVert u \otimes u \rVert_{L_{\frac32, q} (\BR^2)} \le C \alpha^{-\frac13}\lVert u\rVert_{L_{3,\infty}(\BR^2)}\lVert u\rVert_{L_{3, q}(\BR^2)}.
\end{equation}
Then \eqref{steady-integral-form} gives $u_L=u+\alpha T_\alpha(u\otimes u)\in L_{3,q}(\BR^2)^2$, which leads to a contradiction. The proof is complete.
\end{proof}

\section*{Conflict of interest}
The author declares no conflict of interest.

\section*{Data availability}
No datasets were generated or analyzed in this study.

\section*{Use of artificial intelligence}
During the development and preparation of this work, the author used OpenAI's ChatGPT for exploratory mathematical discussions. The author independently verified all mathematical arguments, reviewed and edited any material prepared with the aid of artificial intelligence and incorporated into the manuscript, and takes full responsibility for all content.

\end{document}